\documentclass[11pt]{amsart}

\usepackage{amsmath,amsthm,amssymb,amsfonts}
\usepackage{tikz}
\usepackage{enumitem}
\usepackage{array}
\usepackage[all]{xy}
\usepackage{hyperref}
\usepackage{xcolor}
\usepackage{xurl}

\newtheorem{mainthm}{Theorem}

\usepackage[linesnumbered,ruled,vlined]{algorithm2e}

\newcommand{\kk}{\Bbbk}
\newcommand{\N}{\mathbb{N}}

\newcommand{\G}{\mathbb{G}}
\newcommand{\I}{\mathbb{I}}
\newcommand{\cJ}{\mathcal{J}}
\newcommand{\cL}{\mathcal{L}}
\newcommand{\cP}{\mathcal{P}}
\newcommand{\cR}{\boldsymbol{\Lambda}}
\newcommand{\cG}{\mathcal{G}}
\newcommand{\cE}{\mathcal{E}}
\newcommand{\cA}{\mathcal{A}}
\newcommand{\cF}{\mathcal{F}}
\newcommand{\cH}{\mathcal{H}}
\newcommand{\cT}{\mathcal{T}}
\newcommand{\bsl}{\boldsymbol{\lambda}}

\newcommand{\gt}{\mathtt{g}}
\newcommand{\qt}{\mathtt{q}}

\newcommand{\ot}{\otimes}

\newcommand{\id}{\operatorname{id}}
\newcommand{\supp}{\operatorname{supp}}
\newcommand{\ad}{\operatorname{ad}}
\newcommand{\co}{\operatorname{co}}
\newcommand{\End}{\operatorname{End}}

\newcommand{\ydh}{{}^{H}_{H}\mathcal{YD}}
\newcommand{\ydg}{{}^{G}_{G}\mathcal{YD}}
\newcommand\Alg{\operatorname{Alg}}
\newcommand{\toba}{\mathcal{B}}

\newcommand{\HV}{\mathtt{HV}_3}
\newcommand{\HVdos}{\mathtt{HV}_2}
\newcommand{\HVc}{\mathtt{HV}_4}

\newcommand{\wtoba}{\widetilde{\mathcal{B}}}
\newcommand{\Ss}{\mathcal{S}}
\newcommand{\bq}{\mathfrak{q}}

\newcommand{\mO}{\mathcal{O}}

\newcommand{\FK}{\mathrm{FK}}
\newcommand{\runow}{V_{12}}
\newcommand{\rdosw}{V_{1^22}}
\newcommand{\runowc}{V'_{12}}
\newcommand{\rdoswc}{V'_{1^22}}

\newcommand{\accion}[2]{%
\ifcase#1\relax
\or 
\ifcase#2\relax\or -1 x_1\or -1 x_3\or -1 x_2\or x_5\or q_2 x_4\fi
\or 
\ifcase#2\relax\or -1 x_3\or -1 x_2\or -1 x_1\or \omega x_5\or \omega^2 q_2 x_4\fi
\or 
\ifcase#2\relax\or -1 x_2\or -1 x_1\or -1 x_3\or \omega^2 x_5\or \omega q_2 x_4\fi
\or 
\ifcase#2\relax\or q_1 x_1\or q_1 x_2\or q_1 x_3\or -1 x_4\or -1 x_5\fi
\fi
}

\newcommand{\acciong}[2]{%
\ifcase#1\relax
\or 
\ifcase#2\relax\or q_1q_2x_{14}\or \omega q_1q_2x_{34}\or \omega^2 q_1q_2x_{24}\fi
\or 
\ifcase#2\relax\or \omega^2 q_1q_2x_{34}\or q_1q_2x_{24}\or \omega q_1q_2x_{14}\fi
\or 
\ifcase#2\relax\or \omega q_1q_2x_{24}\or \omega^2 q_1q_2x_{14}\or q_1q_2x_{34}\fi
\or 
\ifcase#2\relax\or -q_1x_{14}\or -q_1x_{24}\or -q_1x_{34}\fi
\fi
}

\newcommand{\mD}{\mathcal{D}}

\newcommand{\wx}{\widetilde{x}}

\newtheorem{step}{Step}

\numberwithin{equation}{section}

\theoremstyle{plain}
\newtheorem{theorem}{Theorem}[section]
\newtheorem{lemma}[theorem]{Lemma}

\newtheorem{corollary}[theorem]{Corollary}

\theoremstyle{definition}
\newtheorem{definition}[theorem]{Definition}

\newtheorem{remark}[theorem]{Remark}

\theoremstyle{remark}
\newtheorem{claim}[theorem]{Claim}

\title[Pointed Hopf algebras over non-abelian groups, II]{Pointed Hopf algebras over non-abelian groups with decomposable braidings, II}

\author[Angiono, Guti\'errez]{Iv\'an Angiono and Omar Steven Guti\'errez}

\address{FaMAF-CIEM (CONICET), Universidad Nacional de C\'ordoba,
Medina Allende s/n, Ciudad Universitaria, 5000 C\'ordoba, Rep\'ublica Argentina}
\email{ivan.angiono@unc.edu.ar}
\email{osgutierrezro@mi.unc.edu.ar}


\thanks{The work of I. A. and O. S. G. was partially supported by CONICET and Secyt (UNC)}

\begin{document}

\begin{abstract}
We describe all finite-dimensional pointed Hopf algebras over non-abelian groups whose infinitesimal braiding is one of two Yetter-Drinfeld modules related by the Weyl groupoid; each of them decomposes as the sum of two simple objects, the one attached to the transpositions of $\mathbb{S}_3$ and a two-dimensional one, and its Nichols algebra has dimension $2304$. We give a minimal presentation by generators and relations of the corresponding Nichols algebras and show that the Andruskiewitsch-Schneider Conjecture holds for these pointed Hopf algebras. Finally, we compute all the liftings, and prove that all of them are cocycle deformations of the
corresponding bosonizations.
\end{abstract}

\maketitle

\allowdisplaybreaks

\section{Introduction}

The classification of finite-dimensional Hopf algebras over an algebraically
closed field of characteristic zero is one of the main problems in the theory
of Hopf algebras. A natural approach is to organize them according to
invariants of the underlying coalgebra, the first one being the coradical.
When the coradical $H_0$ of a Hopf algebra $H$ is a Hopf subalgebra, the
coradical filtration is a Hopf algebra filtration, and the associated graded
Hopf algebra decomposes as $\operatorname{gr}H\simeq R\#H_0$, where $R$ is a
graded Hopf algebra in the braided category ${}^{H_0}_{H_0}\mathcal{YD}$. The
Yetter-Drinfeld module $V:=R^1$ is the \emph{infinitesimal braiding} of $H$,
and the subalgebra of $R$ generated by $V$ is the Nichols algebra
$\toba(V)$. This is the case of \emph{pointed} Hopf algebras, i.e.\ those whose
coradical is the group algebra of the group $G(H)$ of group-like elements.

This picture is the starting point of the Lifting Method introduced by
Andruskiewitsch and Schneider \cite{AS-adv,AS-MSRI}. Fix a finite group $G$.
The method proposes the following steps:
\begin{enumerate}[leftmargin=*,label=\rm{(\alph*)}]
\item Classify all $V\in\ydg$ such that $\dim\toba(V)<\infty$.
\item For each of them, give a presentation by generators and relations of
$\toba(V)$.
\item Given a finite-dimensional pointed Hopf algebra $H$ with $G(H)\simeq G$
and infinitesimal braiding $V$, decide if $\operatorname{gr}H\simeq
\toba(V)\#\Bbbk G$, that is, if $H$ is generated by group-like and
skew-primitive elements (\emph{generation in degree one}).
\item Compute all the \emph{liftings} of $V$, i.e.\ all the Hopf algebras $H$
such that $\operatorname{gr}H\simeq\toba(V)\#\Bbbk G$.
\end{enumerate}

When $G$ is abelian, the method was first applied in \cite{AS-Annals} for
groups whose order is not divisible by small primes. In general, step (a) was
solved by Heckenberger \cite{H-arith}, steps (b) and (c) by Angiono
\cite{An-diagonal}, and step (d) in \cite{AAG,AnGI-II}, following the strategy
introduced in \cite{A+} to construct liftings as cocycle deformations. In
particular, every finite-dimensional pointed Hopf algebra over an abelian group
is a cocycle deformation of its associated graded Hopf algebra.

Over non-abelian groups the situation is far from complete. For Yetter-Drinfeld modules which are not simple, Heckenberger and Vendramin
classified those whose Nichols algebra is finite-dimensional, under a mild
technical hypothesis on the braiding between the simple summands; moreover
they computed their root systems and dimensions
\cite{HV-rank2,HV-rank>2}. The remaining steps of the Lifting Method have been
carried out for some of these examples \cite{AnSa,ALS}, as well as
for several simple Yetter-Drinfeld modules over particular groups, see e.g.\
\cite{GV2} and the references therein.

The present work is a continuation of \cite{AnSa}, where the Lifting Method was
completed for a Yetter-Drinfeld module, called $\mathtt{HV}_1$ there, which is
the direct sum of a point and the simple module attached to the transpositions
of $\mathbb S_3$ with constant cocycle $-1$, whose Nichols algebra is the
Fomin-Kirillov algebra $\FK_3$ \cite{FK,MS}. Here we consider two Yetter-Drinfeld
modules from \cite{HV-rank2}, denoted $\HV$ and $\HVc$, which are related by
the Weyl groupoid. Both of them decompose as $V_1\oplus V_2$, where $V_1$ is
again the Yetter-Drinfeld module whose Nichols algebra is $\FK_3$, and $V_2$ is
a simple Yetter-Drinfeld module of dimension two: for $\HV$, $V_2$ is
homogeneous of a central degree and the group acts on it through an
irreducible representation of degree two, while for $\HVc$, $V_2$ is supported
on a conjugacy class with two elements.

\smallbreak

Let $G$ be a finite non-abelian group generated by $g$, $\epsilon$,
$z$ such that
\begin{align*}
g\epsilon&=\epsilon^2g, & gz&=zg, & z\epsilon&=\epsilon z, & \epsilon^3&=1.
\end{align*}
Fix $\omega\in\G_3'$ and $q_1,q_2\in\Bbbk^\times$ such that $q_1^2q_2=1$. The
Yetter-Drinfeld modules $\HV$ and $\HVc$ over $G$, depending on these
parameters, are described in \S\ref{subsec:HVtres} and
\S\ref{subsec:HVcuatro}, respectively. We first address step (b) of the Lifting Method. Then, for step (c), we show that every finite-dimensional pointed Hopf algebra with $G(H)\simeq G$ and whose infinitesimal braiding is either $\HV$ or $\HVc$, is generated by its group-like and skew-primitive elements.

Finally, we compute all the liftings. For $V\in\{\HV,\HVc\}$ we introduce a set
$\cR_V$ of deformation parameters, see \eqref{eq:parameters} and
\eqref{eq:parameters-HV4}, and for each $\bsl\in\cR_V$ a Hopf algebra
$\cL(\bsl)$ presented by generators and relations.

\begin{mainthm}\label{thm:intro-liftings}
Let $V$ be either $\HV$ or $\HVc$ and let $\bsl\in\cR_V$. Then $\cL(\bsl)$ is a
lifting of $\toba(V)$ over $\Bbbk G$, and it is a cocycle deformation of
$\toba(V)\#\Bbbk G$. Conversely, every lifting of $\toba(V)$ over $\Bbbk G$ is
isomorphic to $\cL(\bsl)$ for some $\bsl\in\cR_V$.
\end{mainthm}

See Theorems \ref{thm:liftings} and \ref{thm:liftings-HV4} for the precise statements.
In particular, every finite-dimensional pointed Hopf algebra with
group of group-like elements $G$ and infinitesimal braiding $\HV$ or $\HVc$ is
a cocycle deformation of its associated graded Hopf algebra.

For the computation of the liftings we follow the strategy of
\cite{A+,AAG}. Some of the computations, namely the minimality of the
presentations, the non-vanishing of some of the algebras involved in the
construction of cleft objects, and the coaction of the deformation of the
relation of highest degree, were performed with GAP \cite{GAP}.\footnote{The GAP scripts are available at \url{https://github.com/osgutierrezro/Lifting-HV3-and-HV4}}

\smallbreak

The paper is organized as follows. In \S2 we recall some preliminaries on Yetter-Drinfeld modules, Nichols
algebras, cleft objects and liftings, and we introduce the Yetter-Drinfeld
modules $\HV$ and $\HVc$ as principal realizations of braided vector spaces of
rack type; we also show that both of them are self-dual as braided vector
spaces. In \S\ref{sec:HV} and \S\ref{sec:HV4} we compute minimal
presentations of $\toba(\HV)$ and $\toba(\HVc)$, respectively. In \S 5 we prove that the Andruskiewitsch-Schneider Conjecture holds for pointed Hopf algebras whose infinitesimal braiding is of type $\HV$, $\HVc$. Finally, \S\ref{sec:liftings} and
\S\ref{sec:liftings-HV4} are devoted to the computation of all the liftings of
$\HV$ and $\HVc$, respectively.

\section{Preliminaries}

\subsection{Notation}
Throughout, $\Bbbk$ is an algebraically closed field of characteristic zero;
all vector spaces, algebras and tensor products are over $\Bbbk$. For
$\ell\le \theta\in\N_0$ we set $\I_{\ell,\theta}=\{\ell,\ell+1,\dots,\theta\}$ and
$\I_\theta=\I_{1,\theta}$. We denote by $\G_N$ the group of $N$-th roots of
unity in $\Bbbk$ and by $\G_N'$ the subset of primitive ones; throughout,
$\omega\in\G_3'$.

For a group $G$, we denote by $\widehat G$ the group of characters of $G$ and
by $\varepsilon$ the trivial character.

Let $A$ be an algebra and $S\subseteq A$. We denote by $\langle S\rangle$ the
two-sided ideal generated by $S$ and by $\Bbbk\langle S\rangle$ the subalgebra
generated by $S$.

Let $H$ be a Hopf algebra with antipode $\Ss$. We use Sweedler's notation for the comultiplication and coactions. We
denote by $G(H)$ the group of group-like elements of $H$ and, for $g,h\in G(H)$, $\cP_{g,h}(H)=\{x\in H:\Delta(x)=x\ot h+g\ot x\}$ is 
the space of $(g,h)$-primitive elements; in particular, $\cP(H)=\cP_{1,1}(H)$. If $A$ is a right
(resp.\ left) $H$-comodule algebra, $A^{\co H}$ (resp.\ ${}^{\co H}A$) denotes
the subalgebra of right (resp.\ left) coinvariants. The right adjoint action of
$H$ on itself is $\ad_r(h)(b)=\Ss(h_{(1)})\,b\,h_{(2)}$, $b,h\in H$. The coradical
filtration of $H$ is denoted $(H_n)_{n\ge0}$ and $\operatorname{gr}H$ is the
associated graded coalgebra. We refer to \cite{Montgomery,Radford} for other notations or concepts related to Hopf algebras.

\subsection{Braided vector spaces, Yetter-Drinfeld modules and braided Hopf algebras}

Recall that a \emph{braided vector space} is a pair $(V,c)$ where $V$ is a vector space and $c\in \operatorname{GL}(V\ot V)$ satisfies the braid equation:
\begin{align*}
(c\ot \id)(\id\ot c)(c\ot \id)=(\id\ot c)(c\ot \id)(\id\ot c).
\end{align*}

\medbreak

Let $H$ be a Hopf algebra with bijective antipode. Attached to $H$ there is a braided tensor category $\ydh$. An object of $\ydh$, called a \emph{Yetter-Drinfeld module over $H$}, is a left $H$-module and left $H$-comodule $V$ such that
\begin{align}\label{eq:yd-comp}
\delta (h\cdot v)= h_{(1)}v_{(-1)}\Ss(h_{(3)}) \ot h_{(2)} \cdot v_{(0)} && \text {for all }  h\in H, \, & v\in V.
\end{align}
The monoidal structure on $\ydh$ comes from the usual tensor product of modules and comodules over a Hopf algebra. 
The left dual of a finite-dimensional $V \in \ydh$ is the vector space $V^*$, where $H$ acts via the antipode $(h\cdot f)(v)=f(\Ss(h)\cdot v)$
and the coaction $\delta(f)= f_{(-1)} \ot f_{(0)}$ is determined by 
\begin{align*}
f_{(-1)}  f_{(0)} (v) &= \Ss^{-1} (v _{(-1)})  f (v_{(0)}), & f&\in V^*, \quad v \in V.
\end{align*}

For $V, U\in \ydh$, the braiding $c_{V, U} \colon V\ot U \to U\ot V$ is given by
\begin{align}\label{eq:yd-braid}
c_{V,U}(v\ot u) &= v_{(-1)}\cdot u \ot v_{(0)}, & v\in V, \, \, & u\in U.
\end{align}
The pair $(V, c_{V,V})$ is a braided vector space. Similarly, one defines right Yetter-Drinfeld modules over $H$; their category is denoted by ${\mathcal{YD}}_H^H$.

\smallbreak

Conversely, a \emph{realization} of a braided vector space $(V,c)$ over $H$ is a structure of $H$-Yetter-Drinfeld module on $V$ such that the braiding $c$ coincides with the categorical braiding $c_{V,V}$. The realization is \emph{principal} if there exists a basis $\{v_i\}_{i\in I}$ of $V$ and $\{g_i\}_{i\in I}\subseteq G(H)$ such that $\delta(v_i)=g_i\ot v_i$, $i\in I$.

\medbreak

The braiding provides a monoidal structure on the category of algebras in $\ydh$.
Namely, if $(A, \mu_A)$ and $(B, \mu_B)$ are algebras in $\ydh$, then the map
\begin{align*}
\mu_{A\ot B}=(\mu_A\ot \mu_B)(\id_A\ot c_{A,B} \ot \id_B)
\end{align*}
defines an algebra object $A\underline{\ot}B=(A\ot B, \mu_{A\ot B})$ in $\ydh$.

\medbreak

We are mainly interested in Yetter-Drinfeld modules over a group algebra
$\Bbbk G$. Let $V$ be simultaneously a left $\Bbbk G$-comodule and a left
$\Bbbk G$-module. Then $V=\oplus_{g\in G}V_g$, where
$V_g=\{v\in V\colon\delta(v)=g\ot v\}$. In this setting the Yetter-Drinfeld
compatibility \eqref{eq:yd-comp} reads
\begin{align*}
\delta(g\cdot v)&=ghg^{-1}\ot g\cdot v, & g,h&\in G,\ v\in V_h .
\end{align*}
Thus $V\in\ydg$ means that $g\cdot V_h\subseteq V_{ghg^{-1}}$ for all $g,h\in G$.

Recall that the \emph{support} of $V$ is the subset 
\begin{align*}
\supp V := \{ g\in G: V_g\neq 0 \}  \subset G.
\end{align*}

We recall that a Hopf algebra in $\ydh$ is a collection $(R, \mu, \Delta, \Ss)$, where $R$ is an object of $\ydh$ endowed with a $\ydh$-algebra structure $(R, \mu)$ and with a $\ydh$-coalgebra structure $(R, \Delta)$ which are compatible in the sense that 
$\Delta \colon R \to R\underline{\ot}R$ and $\varepsilon \colon R \to \kk$ are algebra maps, 
and such that $\Ss$ is a convolution inverse of the identity of $R$.
In this case, the left adjoint action of $R$ on itself is the linear map $\ad_c \colon R \to \End(R)$,
\begin{align*}
(\ad_cx)y&=\mu(\mu\ot \Ss)(\id\ot c)(\Delta \ot \id)(x\ot y), &  x, y \in R,
\end{align*}
so the action of a primitive element $x \in R$ is
\begin{align*}
(\ad_cx)y&=xy - (x_{(-1)}\cdot y)x_{(0)}, &   y \in R.
\end{align*}

Let $R$ be a Hopf algebra in $\ydh$. The space $\cP(R)$
of primitive elements of $R$ is a Yetter-Drinfeld submodule of $R$. We write
$\Delta(r)=r^{(1)}\ot r^{(2)}$ for the comultiplication of $R$. The
\emph{bosonization} $R\#H$ is the Hopf algebra with underlying vector space
$R\ot H$, multiplication and comultiplication given by
\begin{align}\label{eq:bosonization}
\begin{aligned}
(r\#h)(s\#k)&=r\,(h_{(1)}\cdot s)\#h_{(2)}k,\\
\Delta(r\#h)&=r^{(1)}\#(r^{(2)})_{(-1)}h_{(1)}\ot(r^{(2)})_{(0)}\#h_{(2)},
\end{aligned}
\end{align}
for $r,s\in R$, $h,k\in H$, see e.g.\ \cite[\S 1.5]{AS-MSRI}. We identify $R$
and $H$ with the subalgebras $R\#1$ and $1\#H$; then $hrh^{-1}=h\cdot r$ for
$h\in G(H)$. The maps $H\hookrightarrow R\#H$, $h\mapsto 1\#h$,  and $R\#H\twoheadrightarrow H$, $r\#h\mapsto \varepsilon(r)h$, are Hopf
algebra morphisms whose composite is the identity, and $R=(R\#H)^{\co H}$.

If $H=\Bbbk G$ and $r\in\cP(R)$ is homogeneous of degree $g\in G$, then by
\eqref{eq:bosonization}
\begin{align*}
\Delta(r)&=r\ot1+g\ot r, & \text{that is, } r&\in\cP_{g,1}(R\#\Bbbk G).
\end{align*}

\subsection{Racks}\label{subsec:racks-realizations}

We now recall a prototypical example of Yetter-Drinfeld modules over groups. A \emph{rack} $X=(X,\rhd)$ is a pair where $X$ is a non-empty set and  $\rhd:X\times X\rightarrow X$ is an operation such that
\begin{align*}
x\rhd (y\rhd z) &=(x\rhd y)\rhd (x\rhd z), & \text{for all }&x,y,z\in X
\end{align*}
and the maps $\phi_x\colon X\to X$, $\phi_x(y)=x\rhd y$, $y\in X$,
are bijective for all $x\in X$. A \emph{quandle} is a rack such that $x\rhd x=x$ for all $x\in X$.

Let $G$ be a group. An example of a rack (which is moreover a quandle) is obtained by taking $X$ to be a union of conjugacy classes of $G$ and the operation of conjugation $g \rhd h=ghg^{-1}$, $g,h\in X$. 

A \emph{2-cocycle} on $X$ is a function  $\bq:X\times X\rightarrow\Bbbk^\times$, $(x,y)\mapsto q_{x,y}$, such that
\begin{align*}
q_{x,y\rhd z}q_{y,z}&=q_{x\rhd y,x\rhd z}q_{x,z}, & \text{for all }&x,y,z\in X.
\end{align*}
Let $(X,\rhd)$ be a rack and $\bq$ a 2-cocycle on $X$.
Let $V$ be the vector space with basis $\{v_x\colon x\in X\}$. Let $c: V\ot V\to V\ot V$ be the linear map
\begin{align}\label{eqn:rack-braiding}
c(v_x\ot v_y)&=q_{x,y}v_{x\rhd y}\ot v_x, & x,y&\in X.
\end{align}
The pair $(V,c)$ is a braided vector space denoted by $V(X,\bq)$. 

\medspace

Next we recall the definition of a \emph{principal realization} of a braided vector space $V(X,\bq)$ over $\Bbbk G$, $G$ a group (here we restrict to the case of group algebras as in \cite[Definition 3.2]{AG}, see \cite[\S 4]{GV2} for the case of an arbitrary Hopf algebra). It is given by the data $(\cdot, (g_i)_{i\in X}, (\chi_i)_{i\in X})$ consisting of:
\begin{itemize}[leftmargin=*]
\item an action $\cdot:G\times X\to X$ of $G$ on $X$; 
\item a family of elements $g_i \in G$, $i\in X$,  such that $g_{h\cdot i} = hg_ih^{-1}$ and $g_i\cdot j=i\rhd j$, for all $i, j \in X$, $h\in G$; 
\item a family of functions $\chi_i:G\to\Bbbk^\times$, $i\in X$, called $1$-cocycles, such that $\chi_i(g_j)=q_{ji}$, $i,j\in X$, $\chi_i(ht)=\chi_i(t)\chi_{t\cdot i}(h)$, for all $i\in X$, $h,t\in G$.
\end{itemize}
These data define a Yetter-Drinfeld structure on $V(X,\bq)$ by
\begin{align}
\delta(v_i) &= g_i\ot v_i, & g\cdot v_i&=\chi_i(g)v_{g\cdot i}, & 
i\in X,& \,\, g\in G.
\end{align}

\subsection{Nichols algebras}\label{subsec:Nichols}
Let $V\in\ydh$. The \emph{Nichols algebra} of $V$ is the unique graded braided
Hopf algebra $\toba(V)=\oplus_{n\ge0}\toba^n(V)$ in $\ydh$ such that
$\toba^0(V)=\Bbbk1$, $\toba^1(V)=V$, $\toba(V)$ is generated as an algebra by $V$,
and $\cP(\toba(V))=V$, see \cite{AS-MSRI}. It is a quotient
$\toba(V)=T(V)/\cJ(V)$ of the tensor algebra $T(V)$. The ideal 
$\cJ(V)=\oplus_{n\ge2}\cJ_n(V)$ is the unique maximal element in the class of graded Hopf
ideals and Yetter-Drinfeld submodules of $T(V)$ with zero components in degrees
$0$ and $1$.

\medbreak

We recall that a \emph{pre-Nichols algebra} $\wtoba$ of $V$ is a graded braided
Hopf algebra $\wtoba=\oplus_{n\ge0}\wtoba^n$ in $\ydh$ such that
$\wtoba^0=\Bbbk1$, $\wtoba^1=V$ and $\wtoba$ is generated as an algebra by $V$,
see \cite{A+}; i.e., it is a graded braided Hopf algebra intermediate between
$T(V)$ and $\toba(V)$. By definition, the inclusion $V\hookrightarrow\wtoba$
induces epimorphisms of graded braided Hopf algebras
$T(V)\twoheadrightarrow\wtoba\twoheadrightarrow\toba(V)$.

Dually, a \emph{post-Nichols algebra} $\cF$ of $V$ is a graded braided Hopf
subalgebra of the cotensor coalgebra $T^c(V)$ containing $\toba(V)$; i.e., it
is a graded braided Hopf algebra $\cF=\oplus_{n\ge0}\cF^n$ such that
$\cF^0=\Bbbk1$, $\cF^1=V$ and $\cP(\cF)=\cF^1$.

\medbreak

Fix a basis $(x_i)_{i\in I}$ of $V$. In any pre-Nichols algebra we use the
notation
\begin{align*}
    x_{i_1\dots i_n}&:=(\ad_c x_{i_1})\cdots(\ad_c x_{i_{n-1}})\,x_{i_n}, &
n&\ge2,\ i_1,\dots,i_n\in I.
\end{align*}
Suppose that $\delta(x_i)=g_i\ot x_i$ for some $g_i\in G(H)$, $i\in I$. Then
\begin{align*}
\delta( x_{i_1\dots i_n})&=g_{i_1\dots i_n}\otimes x_{i_1\dots i_n}, & \text{where }g_{i_1\dots i_n}&:=g_{i_1}\cdots g_{i_n}.
\end{align*}

Let $(f_i)_{i\in I}$ be the dual basis of $(x_i)_{i\in I}$. The \emph{skew derivation} $\partial_i\colon T(V)\to T(V)$ is
defined by $\partial_i(1)=0$, $\partial_i|_V=f_i$ and recursively
\begin{align*}
\partial_i(xy)&=x\,\partial_i(y)+\partial_i(x)\,g_i\cdot y, & x,y&\in T(V).
\end{align*}

This family of derivations descends to every pre-Nichols algebra $\wtoba$ and
gives a criterion to characterize Nichols algebras, see \cite{AS-MSRI}:
\begin{align*}
\wtoba&=\toba(V) & &\iff & \bigcap_{i\in I}\ker\partial_i&=\Bbbk1.
\end{align*}
In particular, every $x\in\wtoba$ of positive degree such that
$\partial_i(x)=0$ for all $i\in I$ projects to $0$ onto $\toba(V)$.

\subsection{Cleft objects and cocycle deformations}\label{subsec:cleft}
We recall the notions and results from \cite{A+} that we need; see
\cite[\S 2]{A+} and the references therein.

\subsubsection{Cocycle deformations}
Let $H$ be a Hopf algebra. A \emph{$2$-cocycle} on $H$ is a
convolution-invertible linear map $\sigma\colon H\ot H\to\Bbbk$ such that
\begin{align*}
\sigma(x,1)=\sigma(1,x)&=\varepsilon(x), \\
\sigma(x_{(1)},y_{(1)})\sigma(x_{(2)}y_{(2)},z)&=\sigma(y_{(1)},z_{(1)})\sigma(x,y_{(2)}z_{(2)}),
\end{align*}
for all $x,y,z\in H$. Then
$x\cdot_\sigma y=\sigma(x_{(1)},y_{(1)})\,x_{(2)}y_{(2)}\,\sigma^{-1}(x_{(3)},y_{(3)})$
defines a new associative product on $H$, and $H$ with this product and the
same coalgebra structure is a new Hopf algebra, denoted by $H^{\sigma}$. A Hopf algebra $L$ is a
\emph{cocycle deformation} of $H$ if $L\simeq H^{\sigma}$ for some $2$-cocycle
$\sigma$. We also denote by $H_{(\sigma)}$ the right $H$-comodule algebra with
product $x\cdot_{(\sigma)}y=\sigma(x_{(1)},y_{(1)})x_{(2)}y_{(2)}$ and coaction
$\Delta$.

\subsubsection{Galois and cleft objects}
Let $A$ be a right $H$-comodule algebra with $A^{\co H}=\Bbbk$. 
\begin{itemize}[leftmargin=*]
\item $A$ is a \emph{(right) $H$-Galois object} if the map $\operatorname{can}\colon A\ot A\to A\ot H$, $a\ot b\mapsto ab_{(0)}\ot b_{(1)}$, is bijective.

\item $A$ is a \emph{(right) $H$-cleft object} if there exists an
$H$-colinear convolution-invertible map $\gamma\colon H\to A$. We may assume
$\gamma(1)=1$, in which case $\gamma$ is called a \emph{section}.
\item Every cleft object is a Galois object \cite[Remarks 2.2]{A+}.
\item The map $\sigma\mapsto H_{(\sigma)}$ induces a bijection between cohomology classes of
$2$-cocycles on $H$ and isomorphism classes of $H$-cleft objects
\cite[\S 2.3]{A+}.
\end{itemize}

Given an $H$-Galois object $A$, there is a Hopf algebra $L=L(A,H)$ such that $A$ is an $(L,H)$-biGalois object, that
is, a left $L$-Galois object and a right $H$-Galois object with commuting
coactions \cite[\S 3]{Schauenburg}. The Hopf algebra $L(A,H)$ is unique, up to
isomorphism, with this property \cite[Theorem 3.3]{Schauenburg}. Moreover, if
$\sigma$ is a $2$-cocycle on $H$, then
\begin{align*}
L(H_{(\sigma)},H)\simeq H^{\sigma},
\end{align*}
see \cite[Theorem 3.9]{Schauenburg} and \cite[Remark 2.3]{A+}. Hence, if $A$
is an $H$-cleft object, then $L(A,H)$ is a cocycle deformation of $H$.

\subsubsection{Cleft objects of quotient Hopf algebras}
Let $\pi\colon L\twoheadrightarrow K$ be a surjective map of Hopf
algebras with bijective antipode, and let $X={}^{\co K}L$ be the subalgebra of
left coinvariants. Then $X$ is an algebra in ${\mathcal{YD}}_L^L$ with the
right adjoint action $\ad_r(h)(b)=\Ss(h_{(1)})\,b\,h_{(2)}$ and the coaction
given by $\Delta$. If $A$ is an $L$-Galois object and
$\operatorname{can}^{-1}(1\ot h)=\sum_i\ell_i(h)\ot r_i(h)$, then $A$ is an
algebra in ${\mathcal{YD}}_L^L$ with the \emph{Miyashita-Ulbrich action}
\begin{align}\label{eq:M-U-action}
a\leftharpoonup h&=\sum_i\ell_i(h)\,a\,r_i(h), & a\in A, &\, h\in L.
\end{align}

Assume that $L$ is left and right $K$-coflat. 
Next we recall two ways of constructing $K$-cleft objects as quotients of $L$-cleft objects, following  \cite[Theorems 4 \& 8]{Gu}:
\begin{enumerate}[leftmargin=*,label=\rm{(\Alph*)}]
\item\label{item:gunther-A} Assume that a subcoalgebra of $L$ is mapped isomorphically onto the coradical of $K$. Then there is a bijective
correspondence between isomorphism classes of $K$-cleft objects and classes of
pairs $(A,f)$, where $A$ is an $L$-cleft object and $f\colon X\to A$ is an
algebra map in ${\mathcal{YD}}_L^L$, given by $(A,f)\mapsto A/Af(X^+)$.
\item\label{item:gunther-B} Let $Y\subseteq L$ be a right coideal subalgebra such that $K=L/LY^+L$. Assume
that $L$ is faithfully flat over the normal subalgebra $N(Y)$
generated by $Y$. Then there is a bijective correspondence between isomorphism
classes of $K$-cleft objects and classes of pairs $(A,f)$, where $A$ is an
$L$-cleft object and $f\colon Y\to A$ is an $L$-colinear algebra map such that
$Af(Y^+)A\neq A$, given by $(A,f)\mapsto A/Af(Y^+)A$.

\end{enumerate}
The main difference between these two results is that \ref{item:gunther-B} requires checking that the quotient is non-zero, while \ref{item:gunther-A} requires computing the coinvariants $X$ and checking that $f$ is an $L$-linear algebra map.

\subsubsection{Liftings}
Let $V\in\ydh$ with $H$ cosemisimple. A \emph{lifting} of $V$ (or of
$\toba(V)$) over $H$ is a Hopf algebra $A$ such that
$\operatorname{gr}A\simeq\toba(V)\#H$. A \emph{lifting map} is an epimorphism
of Hopf algebras $\varphi\colon T(V)\#H\twoheadrightarrow A$ such that
$\varphi_{|H}=\id_H$ and $\varphi_{|V\#H}$ is an isomorphism onto the first term
of the coradical filtration modulo $H$, see \cite[Definition 4.3]{A+}. By \cite[Proposition 2.4]{AV}, a Hopf algebra
whose coradical is a Hopf subalgebra isomorphic to $H$ is a lifting of $V$ if
and only if there exists a lifting map onto it.

\subsection{The Yetter-Drinfeld module $\HV$}\label{subsec:HVtres}
The objective of this work is to describe all the liftings of two Yetter-Drinfeld modules in \cite[\S 8.3]{HV-rank2} related by the Weyl groupoid. We will denote them $\HV$ and $\HVc$.
\footnote{We reserve the name $\HVdos$ for the one obtained by reflecting the Yetter-Drinfeld module of \cite{AnSa}, which will be studied in a forthcoming paper.}

We start by describing $\HV$.

Let $G$ be a finite non-abelian group generated by $g, z, \epsilon \in G$ such that
\[
g \epsilon = \epsilon^2 g, \qquad gz = zg, \qquad z\epsilon = \epsilon z, \qquad \epsilon^3 = 1.
\]

\begin{remark}
Let $\Gamma_3$ be as in \cite{HV-rank2}, i.e.\ the enveloping group of $\mO^3_2$. Then there is an epimorphism $\Gamma_3\twoheadrightarrow G$, $\gamma\mapsto g$, $\nu\mapsto\epsilon$, $\zeta\mapsto z$.
\end{remark}

Let $V_1, V_2$ be the following simple Yetter-Drinfeld modules over $G$:
\begin{enumerate}[leftmargin=*,label=\rm{(\alph*)}]
\item Let $V_1 =M(g,\rho) = \kk G \otimes_{\kk G^g} (\rho, \kk)$, where $\rho$ is a character of the centralizer
\[
G^g = \langle g, z \rangle.
\]
Let $v \in V_g$ with $v \neq 0$. The elements
\begin{align*}
x_1&:=v, & x_2 &:=\epsilon v, & x_3&:=\epsilon^2 v
\end{align*}
form a basis of $V_1$. The degrees of these vectors with respect to the $G$-grading are respectively
\[
g,\quad g\epsilon,\quad g\epsilon^2,
\]
which form the conjugacy class of $g$, i.e., $g^G = \{g, g\epsilon, g\epsilon^2\}$.

\item Let $V_2 = M(z,\sigma) = \kk G \otimes_{\kk G^z} (\sigma,W)$, where $\sigma$ is the absolutely irreducible representation of $G = G^z$ of degree $2$, that is, $\dim W=2$. We take a basis $\{x_4:=w, x_5:=gw\}$ of $W$ as in \cite[Lemma 3.2]{HV-rank2}. Let $\omega \in \G'_3$ be the eigenvalue of the action of $\epsilon$ on $w$.
\end{enumerate}
As in \cite{HV-rank2}, we assume  that $\sigma$ and $\rho$ satisfy the following conditions: 
\begin{align*}
\rho(g) &= \sigma(z) = -1, & \rho(z^2)\sigma(g^2) &= 1, 
\end{align*}
and we define
\begin{align*}
q_1 := \rho(z), \quad \qquad q_2 := \sigma(g^2).
\end{align*}
Therefore $q_1^2q_2=1$. 
Set $\HV:=V_1\oplus V_2$. We also denote by $\HV$ the underlying braided vector space.

\begin{remark}
The Yetter-Drinfeld modules $V_1$ and $V_2$ correspond to $V$ and $W$ in \cite[Example 1.11]{HV-rank2}.
\end{remark}
\subsubsection{Action on $\HV$}
Let $g_i\in G$ be the degree of $x_i$, that is
\begin{align*}
g_1&=g, & g_2&=g\epsilon, & g_3&=g\epsilon^2, & g_4&=g_5=z.
\end{align*}
Then the action of $G$ on $\HV$ is given by:
\begin{align}\label{eq:G-action}
\begin{array}{c|ccccc}
& x_1 &  x_2 & x_3 & x_4 & x_5 \\
\hline
g_1 & -x_1 & -x_3 & -x_2 & x_5 & q_2 x_4 \\
g_2 & -x_3 & -x_2 & -x_1 & \omega x_5 & \omega^2 q_2 x_4 \\
g_3 & -x_2 & -x_1 & -x_3 & \omega^2 x_5 & \omega q_2 x_4 \\
g_4 & q_1 x_1 & q_1 x_2 & q_1 x_3 & -x_4 & -x_5
\end{array}
\end{align}
Notice that $g_i\cdot x_j= -x_{2j-i}$ for all $i,j\in \I_3$, where we consider $2j-i$ modulo $3$. We will use this convention throughout the paper.

\subsubsection{$\HV$ as a braided vector space}

Recall that the braiding in $\ydg$ is given by \eqref{eq:yd-braid}. We now describe the restrictions of this braiding to $V_i\otimes V_j$.

\begin{itemize}[leftmargin=*]
\item \textbf{Braiding on $V_1 \otimes V_1$:} 
\[
c(x_i \otimes x_j) = -(x_{2j-i} \otimes x_i), \qquad i,j \in \I_3.
\]

\item \textbf{Braiding on $V_2 \otimes V_2$:} 
\[
c(x_i \otimes x_j) = -(x_j \otimes x_i), \qquad i,j \in \I_{4,5}.
\]

\item \textbf{Braiding on $V_1 \otimes V_2$:} 
\[
c(x_i \otimes x_j) = \omega^{(j-3)(i-1)} q_2^{(j-4)} (x_{9-j} \otimes x_i), \qquad i \in \I_3,\ j \in \I_{4,5}.
\]

\item \textbf{Braiding on $V_2 \otimes V_1$:} 
\[
c(x_j \otimes x_i) = q_1 (x_i \otimes x_j), \qquad j \in \I_{4,5},\ i \in \I_3.
\]
\end{itemize}

Next we prove that $\HV$ is self-dual as a braided vector space.

\begin{lemma}\label{lemma:HV3-self-dual}
Let $(f_i)_{i\in\I_5}$ be the dual basis of $(x_i)_{i\in\I_5}$. Then the linear map 
\begin{align*}
&\HV \to \HV ^*, & x_i &\mapsto f_i, \, i \in \I_3, & x_4& \mapsto f_5, & x_5 &\mapsto f_4,
\end{align*}
is an isomorphism of braided vector spaces.
\end{lemma}
\begin{proof}
Let us compute the structure of $\HV^*\in\ydg$: we have $ \delta (f_i) = g_i^{-1} \ot f_i$, so $c( f_i \ot f_j ) = g_i^{-1} \cdot f_j \ot f_i$. Straightforward computations show the following:
\[
\begin{array}{c|ccccc}
& f_1 & f_2 & f_3 & f_4 & f_5 \\
\hline
g_1^{-1} & -f_1 & -f_3 & -f_2 & q_2 f_5 & f_4 \\
g_2^{-1} & -f_3 & -f_2 & -f_1 & \omega^2 q_2 f_5 & \omega f_4 \\
g_3^{-1} & -f_2 & -f_1 & -f_3 & \omega q_2 f_5 & \omega^2 f_4 \\
g_4^{-1} & q_1 f_1 & q_1 f_2 & q_1 f_3 & -f_4 & -f_5
\end{array}
\]
Then the statement follows from this table.
\end{proof}

\subsubsection{$\HV$ as a principal realization}\label{subsubsec:HV-rack}
Let $X=\I_5$ with the operation
\begin{align*}
i\rhd j&=2j-i, & i\rhd k&=9-k, & k\rhd l &= l, &
i,j&\in\I_3,\ k\in\I_{4,5},\ l\in\I_5,
\end{align*}
where $2j-i$ is taken modulo $3$. Then $(X,\rhd)$ is a quandle, which contains
$\mO^3_2$ as a subquandle and has $\I_{4,5}$ as a second orbit.

Let $\operatorname{sgn}\colon G\to\{\pm1\}$ be the character given by
$\operatorname{sgn}(g)=-1$, $\operatorname{sgn}(\epsilon)=\operatorname{sgn}(z)=1$.
The group $G$ acts on $X$ by
\begin{align}\label{eq:action-rack-HV3}
g_{h\cdot i}&=hg_ih^{-1}, \ i\in\I_3, & h\cdot k&=\begin{cases}k, &\operatorname{sgn}(h)=1,\\ 9-k,&\operatorname{sgn}(h)=-1,\end{cases}\quad k\in\I_{4,5}.
\end{align}
Then $g_{h\cdot k}=hg_kh^{-1}$ and $g_k\cdot l=k\rhd l$ for all $h\in G$,
$k,l\in X$. By \eqref{eq:G-action} there are functions
$\chi_k\colon G\to\Bbbk^\times$, $k\in X$, such that
\begin{align}\label{eq:HV-realization}
\delta(x_k)&=g_k\ot x_k, & h\cdot x_k&=\chi_k(h)\,x_{h\cdot k}, & h&\in G,\ k\in X.
\end{align}
They are $1$-cocycles: $\chi_k(ht)=\chi_{t\cdot k}(h)\chi_k(t)$, and they are
determined by their values on the generators:
\begin{align*}
\begin{array}{c|ccc}
 & g & \epsilon & z\\ \hline
\chi_i,\ i\in\I_3 & -1 & 1 & q_1\\
\chi_4 & 1 & \omega & -1\\
\chi_5 & q_2 & \omega^2 & -1
\end{array}
\end{align*}

Let $\bq=(q_{kl})_{k,l\in X}$ be given by $q_{kl}:=\chi_l(g_k)$, $k,l\in X$;
explicitly,
\begin{align*}
q_{kl}=
\begin{cases}
-1, & k,l\in\I_3 \text{ or } k,l\in\I_{4,5},\\
\omega^{(l-3)(k-1)}q_2^{\,l-4}, & k\in\I_3,\ l\in\I_{4,5},\\
q_1, & k\in\I_{4,5},\ l\in\I_3.
\end{cases}
\end{align*}
Then $\bq$ is a $2$-cocycle on $X$, and \eqref{eq:HV-realization} is a principal
realization of $V(X,\bq)$ in the sense of \cite[Definition 3.2]{AG}; by \eqref{eqn:rack-braiding},
the braiding  of $\HV$ is
\begin{align*}
c(x_k\ot x_l)&=q_{kl}\,x_{k\rhd l}\ot x_k, & k,l&\in X.
\end{align*}

\begin{lemma}\label{lem:characters}
\begin{enumerate}[leftmargin=*,label=\rm{(\alph*)}]
\item $\chi_1=\chi_2=\chi_3=:\chi$, and $\chi$ is a character of $G$.
\item $\chi_{45}:=\chi_4\chi_5$ is a character of $G$, with $\chi_{45}(g)=q_2$,
$\chi_{45}(\epsilon)=\chi_{45}(z)=1$.
\end{enumerate}
\end{lemma}
\begin{proof}
(a) The values of $\chi_i$, $i\in\I_3$, on the generators do not depend on $i$.
By the cocycle condition and induction on the length of words, $\chi_i(h)$
does not depend on $i$ for all $h\in G$, and then
$\chi(ht)=\chi_{t\cdot i}(h)\chi_i(t)=\chi(h)\chi(t)$.
(b) As $h\cdot\{4,5\}=\{4,5\}$,
$\chi_{45}(ht)=\chi_{t\cdot4}(h)\chi_{t\cdot5}(h)\chi_4(t)\chi_5(t)=\chi_{45}(h)\chi_{45}(t)$.
\end{proof}

\subsection{The Yetter-Drinfeld module $\HVc$}\label{subsec:HVcuatro}
Next we describe $\HVc$, which looks similar to, but is not isomorphic to, $\HV$.
We keep the group $G$ of \S\ref{subsec:HVtres}, the elements $g,\epsilon,z$, and
the simple Yetter-Drinfeld module $V_1=M(g,\rho)$. Now let
$V_2'=M(\epsilon z,\sigma')=\Bbbk G\ot_{\Bbbk G^{\epsilon z}}(\sigma', \Bbbk)$, where
$\sigma'$ is a character of the centralizer
$G^{\epsilon z}=\langle\epsilon,z,g^2\rangle$, satisfying, as in \cite[Example 1.9]{HV-rank2},
\begin{align*}
\rho(g)&=\sigma'(\epsilon z)=-1, & \rho(z)^2\sigma'(\epsilon g^2)&=\sigma'(\epsilon)=1.
\end{align*}
We set $\qt_1:=\rho(z)$ and $\qt_2:=\sigma'(g^2)$. Hence $\sigma'(z)=-1$ and $\qt_1^2\qt_2=1$.

Let $w\in(V_2')_{\epsilon z}$, $w\neq0$. Then $x_4:=w$, $x_5:=gw$ is a basis of $V_2'$, and the degrees of $x_4$, $x_5$ are $\epsilon z$ and
$\epsilon^2z$, respectively.  Set $\HVc:=V_1\oplus V_2'$.

\subsubsection{Action on $\HVc$}
The $G$-degree of $x_i$, $i\in\I_5$, is, respectively,
\begin{align*}
\gt_1&=g, & \gt_2&=g\epsilon, & \gt_3&=g\epsilon^2, & \gt_4&:=\epsilon z, & \gt_5&:=\epsilon^2z.
\end{align*}
The elements $\gt_k$ act on $\HVc$  by
\begin{align}\label{eq:G-action-HV4}
\begin{array}{c|ccccc}
 & x_1 & x_2 & x_3 & x_4 & x_5 \\ \hline
\gt_1 & -x_1 & -x_3 & -x_2 & x_5 & \qt_2x_4 \\
\gt_2 & -x_3 & -x_2 & -x_1 & x_5 & \qt_2x_4 \\
\gt_3 & -x_2 & -x_1 & -x_3 & x_5 & \qt_2x_4 \\
\gt_4 & \qt_1x_2 & \qt_1x_3 & \qt_1x_1 & -x_4 & -x_5 \\
\gt_5 & \qt_1x_3 & \qt_1x_1 & \qt_1x_2 & -x_4 & -x_5
\end{array}
\end{align}

\subsubsection{$\HVc$ as a braided vector space}

We describe the restrictions of the braiding of $\HVc$ to the tensor products of simple summands.

\begin{itemize}[leftmargin=*]
\item \textbf{Braiding on $V_1 \otimes V_1$:} 
\[
c(x_i \otimes x_j) = -(x_{2j-i} \otimes x_i), \qquad i,j \in \I_3.
\]

\item \textbf{Braiding on $V'_2 \otimes V'_2$:} 
\[
c(x_i \otimes x_j) = -(x_j \otimes x_i), \qquad i,j \in \I_{4,5}.
\]

\item \textbf{Braiding on $V_1 \otimes V'_2$:} 
\[
c(x_i \otimes x_j) = \qt_2^{(j-4)} (x_{9-j} \otimes x_i), \qquad i \in \I_3,\ j \in \I_{4,5}.
\]

\item \textbf{Braiding on $V'_2 \otimes V_1$:} 
\[
c(x_j \otimes x_i) = \qt_1 (x_{i+j} \otimes x_j), \qquad j \in \I_{4,5},\ i \in \I_3.
\]
\end{itemize}

\begin{remark}
Although $\HV$ and $\HVc$ look similar, they are not isomorphic as braided vector spaces. 
In fact, $V_1$ and $V_2$, respectively $V_2'$, are indecomposable braided vector subspaces of $\HV$, respectively $\HVc$, and 
$c_{|V_2\otimes V_1}$ is $q_1$ times the usual flip, while $c_{|V'_2\otimes V_1}$ is not.
\end{remark}

Next we prove that $\HVc$ is also self dual as braided vector space.

\begin{lemma}\label{lemma:HV4-self-dual}
Let $(f_i)_{i\in\I_5}$ be the dual basis of $(x_i)_{i\in\I_5}$. Then the linear map 
\begin{align*}
&\HVc \to \HVc^*, & x_i &\mapsto f_i, \, i \in \I_3, & x_4& \mapsto f_5, & x_5 &\mapsto f_4,
\end{align*}
is an isomorphism of braided vector spaces.
\end{lemma}
\begin{proof}
Let us compute the braiding of $\HVc^* \in \ydg$. In this case,
\begin{align*}
\begin{array}{c|ccccc}
& f_1 & f_2 & f_3 & f_4 & f_5 \\ \hline
\gt_1^{-1} & -f_1 & -f_3 & -f_2 & \qt_2f_5 & f_4 \\
\gt_2^{-1} & -f_3 & -f_2 & -f_1 & \qt_2f_5 & f_4 \\
\gt_3^{-1} & -f_2 & -f_1 & -f_3 & \qt_2f_5 & f_4 \\
\gt_4^{-1} & \qt_1f_3 & \qt_1f_1 & \qt_1f_2 & -f_4 & -f_5 \\
\gt_5^{-1} & \qt_1f_2 & \qt_1f_3 & \qt_1f_1 & -f_4 & -f_5
\end{array}
\end{align*}
and the statement follows from this table.
\end{proof}

\subsubsection{$\HVc$ as a principal realization}\label{subsubsec:HV4-rack}
Let $X'=\I_5$ with the operation
\begin{align*}
&\begin{aligned}
i\rhd j&=2j-i, & i\rhd 4&=5, & i\rhd5&=4,\\
4\rhd j&=j+1, & 5\rhd j&=j+2, & k\rhd l&=l, 
\end{aligned}
& i,j&\in\I_3,\ k,l\in\I_{4,5},
\end{align*}
where the indices in $\I_3$ are taken modulo $3$. Then $(X',\rhd)$ is a
quandle, which contains $\mO^3_2$ as a subquandle, and $\{\gt_4,\gt_5\}$ is a
conjugacy class of $G$.

The group $G$ acts on $X'$ by 
\begin{align}\label{eq:action-rack-HV4}
\gt_{h\cdot k}&=h\gt_kh^{-1}, & k\in X', &\, h\in G;
\end{align}
explicitly, the action on $\I_3$ is as in \S\ref{subsubsec:HV-rack}, and
$h\cdot k=k$ if $\operatorname{sgn}(h)=1$ and $h\cdot k=9-k$ if
$\operatorname{sgn}(h)=-1$, $k\in\I_{4,5}$. By \eqref{eq:G-action-HV4} there are
$1$-cocycles $\chi_k'\colon G\to\Bbbk^\times$, $k\in X'$, such that
$h\cdot x_k=\chi_k'(h)\,x_{h\cdot k}$, determined by
\begin{align*}
\begin{array}{c|ccc}
 & g & \epsilon & z\\ \hline
\chi_i',\ i\in\I_3 & -1 & 1 & \qt_1\\
\chi_4' & 1 & 1 & -1\\
\chi_5' & \qt_2 & 1 & -1
\end{array}
\end{align*}
Let $\bq'=(q'_{kl})_{k,l\in X'}$ be given by $q'_{kl}:=\chi'_l(\gt_k)$; explicitly,
\begin{align*}
q'_{kl}=
\begin{cases}
-1, & k,l\in\I_3 \text{ or } k,l\in\I_{4,5},\\
\qt_2^{\,l-4}, & k\in\I_3,\ l\in\I_{4,5},\\
\qt_1, & k\in\I_{4,5},\ l\in\I_3.
\end{cases}
\end{align*}
Then $\HVc$ is a principal realization of $V(X',\bq')$ in the sense of
\cite[Definition 3.2]{AG}; by \eqref{eqn:rack-braiding}, its braiding is
$c(x_k\ot x_l)=q'_{kl}\,x_{k\rhd l}\ot x_k$, $k,l\in X'$.

\begin{lemma}\label{lem:characters-HV4}
\begin{enumerate}[leftmargin=*,label=\rm{(\alph*)}]
\item $\chi_1'=\chi_2'=\chi_3'=\chi$, the character of Lemma \ref{lem:characters} (a).
\item $\chi'_{45}:=\chi'_4\chi'_5$ is a character of $G$, with
$\chi'_{45}(g)=\qt_2$ and $\chi'_{45}(\epsilon)=\chi'_{45}(z)=1$; that is,
$\chi'_{45}=\chi_{45}$.
\end{enumerate}
\end{lemma}
\begin{proof}
As in Lemma \ref{lem:characters}, since the values on the generators coincide.
\end{proof}

\section{The Nichols algebra $\toba(\HV)$}\label{sec:HV}

Our aim is to describe the Nichols algebra $\toba(\HV)$. More precisely, we will give a presentation by generators and relations together with a basis, which is the content of Theorem \ref{thm:presentation}.

\subsection{Roots of $\HV$}

The root system of $\HV$ is of standard type $B_2$, cf. \cite{HS-adv,HV-rank2}. We fix the following notation for the set of positive roots: \begin{align}\label{eq:B2-roots}
\varDelta_+ &= \{1, 1^22, 12, 2\}.
\end{align}
From now on we restrict to a group $G$ as in \S \ref{subsec:HVtres} and consider $\HV \in \ydg$. For a shorter notation, we set
\begin{align*}
\runow & := (\ad_c V_1)V_2, &\rdosw & := (\ad_c V_1)^2 V_2.
\end{align*}
Thus for $\HV$ we have a family of Yetter-Drinfeld modules indexed by $\varDelta_+$, which provide a remarkable PBW-type decomposition of the Nichols algebra.

\begin{remark}\label{rem:inclusion}
Since $V_1$ and $V_2$ are Yetter-Drinfeld submodules of $\HV$, we have inclusions of Hopf algebras in $\ydg$
\begin{align*}
\toba(V_1) \hookrightarrow \toba(\HV) \hookleftarrow \toba(V_2).
\end{align*}
In addition, by \cite[Theorem 2.6, Corollary 2.7(2)]{HS-JA}, the inclusions of $\runow$ and $\rdosw$ into $\toba(\HV)$ induce algebra monomorphisms
\begin{align*}
\toba(\runow) \hookrightarrow \toba(\HV) \hookleftarrow \toba(\rdosw).
\end{align*}
\end{remark}

\begin{theorem}\label{thm:HV}\cite[Theorem 8.4]{HV-rank2}
The multiplication map 
\begin{align*}
\toba(V_2) \otimes \toba(\runow) \otimes \toba(\rdosw) \otimes \toba(V_1) \to \toba(\HV)
\end{align*}
is an isomorphism of $\N_0^2$-graded objects in $\ydg$. Hence 
\begin{align*}
\dim \toba(\HV) = 2304 = 2^8 3^2.
\end{align*}
\end{theorem}

\subsection{The Nichols algebras of $V_1$ and $V_2$}
According to Theorem \ref{thm:HV} we need to describe the Nichols algebras of $V_1$,  $\rdosw$, $\runow$ and $V_2$. We start with the simple roots:

\begin{itemize}[leftmargin=*]
\item The Nichols algebra $\toba(V_1)$ is $\FK_3$. By \cite{FK,MS}, it is presented by generators $x_i$, $i \in \I_3$, with relations
\[
\begin{aligned}
x_i^2 & = 0, \quad i \in \I_3, \\[4pt]
x_1x_2 + x_3x_1 + x_2x_3 & = 0, \quad 
x_2x_1 + x_1x_3 + x_3x_2 = 0.
\end{aligned}
\]
Moreover, $\dim \toba(V_1) = 12$; the following set is a basis of $\toba(V_1)$:
\[
\left\{\, x_1^{n_1}x_2^{n_2}x_3^{n_3} : 0 \leq n_1, n_2, n_3 \leq 1 \,\right\}
\;\cup\;
\left\{\, x_1^{n_1}x_2x_1x_3^{n_3} : 0 \leq n_1, n_3 \leq 1 \,\right\}.
\]

\item The Nichols algebra $\toba(V_2)$ is $\bigwedge V_2$, so it is presented by generators $x_j$, $j \in \I_{4,5}$, with relations
\[
\begin{aligned}
x_4^2 & = x_5^2 = 0, & x_4x_5 + x_5x_4 & = 0.
\end{aligned}
\]
Moreover, $\dim \toba(V_2) = 4$; the following set is a basis of $\toba(V_2)$:
\[
\left\{x_4^{n_4}x_5^{n_5}: 0 \leq n_4, n_5 \leq 1 \right\}.
\]
\end{itemize}
These relations hold in $\toba(\HV)$ by Remark \ref{rem:inclusion}.

\subsection{Structure of $\runow$}

Set
\begin{align*}
x_{ij} & := (\ad_c x_i) x_j= x_ix_j-q_2^{j-4}\omega^{(j-3)(i-1)}x_{9-j}x_i, & i \in \I_3, &\ j \in \I_{4,5}.
\end{align*}
Notice that $\runow$ is spanned by the $x_{ij}$'s, but they may satisfy linear relations in $\toba(\HV)$, which we need in order to compute $\dim V_{12}$.  We compute the skew derivations to find such relations.

\begin{lemma}\label{lem:V12}
\begin{enumerate}[leftmargin=*]
\item The following relations hold in $\toba(\HV)$:
\begin{align}\label{eq:rels-1,1}
x_{i4} + \omega^{i-1}q_1 x_{i5} &= 0, && i\in \I_3.
\end{align}
\item $\runow$ has basis $\{x_{i4}\}_{i \in \I_3}$; their degrees in the $G$-grading as Yetter-Drinfeld modules are $\{g_{i4}\}_{i \in \I_3}$.
\end{enumerate}
\end{lemma}
\begin{proof}
By direct computation, $\partial_k(x_{ij})=0$ when $k\in\I_3$, and for $k\in\I_{4,5}$,
\begin{align*}
\partial_k(x_{ij})&=t_{ijk} \, x_i, & \text{where }t_{ijk}=\begin{cases} 1 & k=j, \\ -q_1q_2^{j-4}\omega^{(j-3)(i-1)} & k\ne j.
\end{cases}
\end{align*}
Then relations \eqref{eq:rels-1,1} hold since they belong to $\cap_k\ker \partial_k$. From here, $\runow$ is spanned by $\{x_{i4}\}_{i \in \I_3}$, and the same skew derivations show that this set is linearly independent.
\end{proof}

\subsection{The Nichols algebra $\toba(\runow)$}

To compute the Nichols algebra $\toba(\runow)$ we need to know the braiding, which requires the action of $G$ on $\runow$.
From \eqref{eq:G-action} we have that
\begin{align*}
g_{i4} \cdot x_{j4}& = -\omega^{(j-i)} x_{(2j-i)4}, & i,j &\in \I_3.
\end{align*}
Hence, $\toba(\runow) \simeq \FK_3$, where the isomorphism is given by $x_i \mapsto \omega^{i-1} x_{i4}$.
Also, the following relations hold:
\begin{align*}
x_{i4}^2&=0, \quad i \in \I_3 
\\
x_{14}x_{24} + \omega x_{34}x_{14} + \omega^2 x_{24}x_{34}&=0, \quad
x_{24}x_{14} + \omega x_{14}x_{34} + \omega^2 x_{34}x_{24}=0,
\end{align*}
and the following set is a basis:
\[
\left\{\, x_{14}^{n_{14}} x_{24}^{n_{24}} x_{34}^{n_{34}} : 0 \leq n_{i4} \leq 1 \,\right\}
\;\cup\;
\left\{\, x_{14}^{n_{14}} x_{24} x_{14} x_{34}^{n_{34}} : 0 \leq n_{i4} \leq 1 \,\right\}.
\]

\subsection{Structure of $\rdosw$}

Set
\begin{align*}
x_{ij4} := (\ad_c x_i) x_{j4} = x_ix_{j4}-\omega^{j-i}q_1q_2 x_{(2j-i)4}x_i & &i,j \in \I_3.
\end{align*}
Notice that $\rdosw$ is spanned by the $x_{ij4}$'s, but we need the relations in $\toba(\HV)$ to determine a basis of $\rdosw$.

\begin{lemma}\label{lem:V112}
\begin{enumerate}[leftmargin=*]
\item The following relations hold in $\toba(\HV)$:
\begin{align}\label{eq:rels-2,1}
\omega^2 x_{134} - x_{214} &= 0, & \omega^2 x_{124} - x_{234} &= 0.
\end{align}
\item $\rdosw$ has basis $\{x_{1i4} : i\in \I_{2,3}\}$; their degrees in the $G$-grading as Yetter-Drinfeld modules are $g_{1i4}$, $i \in \I_{2,3}$.
\end{enumerate}
\end{lemma}
\begin{proof}
Using the relations of $\toba(V_1)$, we obtain:
\begin{align*}
x_{ii4} = \ad_c(x_i^2) x_4 & = 0, &
x_{124} + x_{234} + x_{314} & = 0, &
x_{214} + x_{134} + x_{324} & = 0.
\end{align*}
From these relations, $\rdosw$ is spanned by $\{x_{134},x_{214}, x_{124},x_{234} \}$. 
By direct computation, $\partial_k(x_{ij4})=0$ when $k\in\I_3$, and
\begin{align*}
\partial_4(x_{ij4})&=x_ix_j- \omega^{j-i}x_{2j-i}x_i, & \partial_5(x_{ij4})&=-q_1\omega^{j-1} (x_ix_j- \omega^{i-j}x_{2j-i}x_i).
\end{align*}
Then relations \eqref{eq:rels-2,1} hold since they belong to $\cap_k\ker \partial_k$. The rest of the proof is as for Lemma \ref{lem:V12}.
\end{proof}

\subsection{The Nichols algebra $\toba(\rdosw)$}

To compute $\toba(\rdosw)$, first we need to know the braiding:
\[
c(x_{1i4} \otimes x_{1j4}) = g_{1i4} \cdot x_{1j4} \otimes x_{1i4} = -(x_{1j4} \otimes x_{1i4}), \qquad i,j \in \I_{2,3}.
\]
Consequently $\toba(\rdosw) \simeq \bigwedge \rdosw$. Thus it has a basis:
\[
\left\{ x_{124}^{n_{124}} x_{134}^{n_{134}} : 0 \leq n_{124}, n_{134} \leq 1 \right\}.
\]
Also, the following relations hold:
\begin{align*}
x_{1i4}^2&=0, \quad i\in\I_{2,3}, & x_{124}x_{134}+x_{134}x_{124}&=0.
\end{align*}

\subsection{Defining relations of $\toba(\HV)$} The main result of this section is the following:

\begin{theorem}\label{thm:presentation}
The Nichols algebra $\toba(\HV)$ is presented by generators $x_i$, $i \in \I_5$, and the following relations:
\begin{align}
x_i^2 & = 0, \quad i \in \I_5, \label{eq:rel1}\\
x_1x_2 + x_3x_1 + x_2x_3 & = 0, \label{eq:rel2}\\
x_2x_1 + x_1x_3 + x_3x_2 & = 0, \label{eq:rel3}\\
x_4x_5 + x_5x_4 & = 0, \label{eq:rel5}\\
x_{i4} + \omega^{i-1} q_1 x_{i5} & = 0, \quad i \in \I_3, \label{eq:rel6}\\
x_{i4}^2 & = 0, \quad i \in \I_3, \label{eq:rel7}\\
x_{124}x_{134} + x_{134}x_{124} & = 0. \label{eq:rel8}
\end{align}

Let $\cG$ be the set of generators \eqref{eq:rel1}--\eqref{eq:rel8} of the ideal $\cJ(\HV)$. Then $\cG$ is minimal. Moreover, the following set is a basis of $\toba(\HV)$:
\begin{align*}
  \mathtt{B} &= \{ b_2b_{12}b_{1^22}b_1 : b_{\alpha}\in\mathtt{B}_{\alpha} \},
\end{align*}
where
\begin{align*}
  \mathtt{B}_1 &=\left\{\, x_1^{n_1}x_2^{n_2}x_3^{n_3} : 0 \leq n_i \leq 1 \,\right\}
  \;\cup\;
  \left\{\, x_1^{n_1}x_2x_1x_3^{n_3} : 0 \leq n_i \leq 1 \,\right\},
  \\
  \mathtt{B}_{1^22} &= \left\{ x_{124}^{n_{124}} x_{134}^{n_{134}} : 0 \leq n_{124}, n_{134} \leq 1 \right\},
  \\
  \mathtt{B}_{12} &= \left\{\, x_{14}^{n_{14}} x_{24}^{n_{24}} x_{34}^{n_{34}} : 0 \leq n_{i4} \leq 1 \,\right\}
  \;\cup\;
  \left\{\, x_{14}^{n_{14}} x_{24} x_{14} x_{34}^{n_{34}} : 0 \leq n_{i4} \leq 1 \,\right\},
  \\
  \mathtt{B}_2 &=\left\{x_4^{n_4}x_5^{n_5}: 0 \leq n_4, n_5 \leq 1 \right\}.
\end{align*}
   
\end{theorem}

The proof is postponed to \S \ref{subsec:proof-thm-presentation}. We first give a longer presentation, which ensures that the quotient $\wtoba$ of $T(\HV)$ by these relations is spanned by $\mathtt{B}$. As $\dim\toba(\HV)=|\mathtt{B}|$ and $\wtoba$ projects onto $\toba(\HV)$, we get $\wtoba\simeq\toba(\HV)$. Finally, we check which relations are redundant, in order to get a minimal presentation, which is used in the rest of the paper.

\subsubsection{A first presentation of $\toba(\HV)$}

We begin with the set of relations that we have already shown to hold in $\toba(\HV)$.
As explained, this set is not minimal, but from it we will find the minimal set $\cG$ and prove Theorem \ref{thm:presentation}. 

\begin{lemma}\label{lem:first-presentation}
The Nichols algebra $\toba(\HV)$ is presented by generators $x_i$, $i \in \I_5$, with relations \eqref{eq:rel1}--\eqref{eq:rel8} and 
\begin{align}
x_{14}x_{24} + \omega x_{34}x_{14} + \omega^2 x_{24}x_{34} & = 0, \label{eq:prelim8}\\
x_{24}x_{14} + \omega x_{14}x_{34} + \omega^2 x_{34}x_{24} & = 0, \label{eq:prelim9}\\
x_{124} + x_{234} + x_{314} & = 0, \label{eq:prelim10}\\
x_{214} + x_{134} + x_{324} & = 0, \label{eq:prelim11}\\
\omega^2 x_{1i4} - x_{2(i+1)4} & = 0, \quad i \in \I_{2,3},\label{eq:prelim12}\\
x_{1i4}^2 & = 0, \quad i \in \I_{2,3}. \label{eq:prelim13}
\end{align}

\end{lemma}

\begin{proof}
Let $\wtoba$ be the algebra presented by generators $\wx_i$, $i \in \I_5$, with relations \eqref{eq:rel1}--\eqref{eq:rel8}, \eqref{eq:prelim8}--\eqref{eq:prelim13}, written in terms of the $\wx_i$'s. Note that there exists a surjective algebra map $\phi: \wtoba \to \toba(\HV)$ defined by $\phi(\wx_i) := x_i$, since all these relations hold in $\toba(\HV)$, see Remark \ref{rem:inclusion}.

Set $S_2 := \{\wx_4, \wx_5\}$, $S_{12} := \{\wx_{i4}\}_{i \in \I_3}$, $S_{1^22} := \{\wx_{124}, \wx_{134}\}$, $S_1 := \{\wx_i\}_{i \in \I_3}$. Let $\wtoba_{\alpha}$ be the subalgebra generated by $S_{\alpha}$ and denote by $\phi_{\alpha}$ the restriction of $\phi$ to $\wtoba_{\alpha}$, $\alpha \in \varDelta_+$.

\begin{claim}\label{claim:iso-factors}
$\phi_{\alpha} : \wtoba_{\alpha} \to \toba(V_{\alpha})$ is an algebra isomorphism for each $\alpha \in \varDelta_+$.
\end{claim}
\begin{proof}
Fix $\alpha\in\varDelta_+$. Since $S_{\alpha}$ generates $\wtoba_{\alpha}$ and is mapped by $\phi$ onto the set of generators of $\toba(V_{\alpha})$, it follows that $\phi(\wtoba_{\alpha}) = \toba(V_{\alpha})$. Moreover, since the defining relations of $\toba(V_{\alpha})$ are satisfied by the corresponding elements of $S_{\alpha}$, we have an algebra map $\toba(V_{\alpha}) \to \wtoba_{\alpha}$ which is a section of $\phi_{\alpha}$.
\end{proof}

\begin{claim}\label{claim:surjective-mult}
The multiplication map $\wtoba_2 \otimes \wtoba_{12} \otimes \wtoba_{1^22} \otimes \wtoba_1 \to \wtoba$ is surjective.
\end{claim}
\begin{proof}
We fix the following subspaces of $\wtoba$:
\begin{align*}
\mD_2 &:= \wtoba_2, & \mD_{12} &:= \wtoba_2 \wtoba_{12}, &
\mD_{1^22} &:= \wtoba_2 \wtoba_{12} \wtoba_{1^22}, & \mD_1 &:= \wtoba_2 \wtoba_{12} \wtoba_{1^22} \wtoba_1.
\end{align*}
We want to show that $\wtoba = \mD_1$. Since $1 \in \mD_1$, it suffices to prove that $\mD_1$ is a left ideal of $\wtoba$, which reduces to showing that $\wx_i \mD_1 \subset \mD_1$ for all $i \in \I_5$.

\begin{step}
$\mD_{1^22} S_{12} \subset \mD_{1^22}$ and $\mD_1 S_{1^22} \subset \mD_1$.
\end{step}

First we prove some auxiliary relations that hold in $\wtoba$:
\begin{align}
\wx_{h}\wx_{1j4} &= -\omega^{j-1} q_1 q_2 \wx_{1k4} \wx_{h}, \qquad h \in \I_3,\ j\ne k \in \I_{2,3}, \label{eq:aux2}\\
\wx_{1j4}\wx_{h4} &= -\omega^{j-1} q_1 q_2 \wx_{(h+j-1)4} \wx_{1j4}, \qquad h \in \I_3,\ j \in \I_{2,3}. \label{eq:aux1}
\end{align}
They follow from \eqref{eq:rel1}, \eqref{eq:rel7}, \eqref{eq:prelim10}, \eqref{eq:prelim11} and \eqref{eq:prelim12}.

For the first inclusion, we need to show that $\mD_{1^22} \wx_{h4} \subset \mD_{1^22}$ for all $h \in \I_3$. The subspace $\mD_{1^22}$ is spanned by monomials
\[
y = \wx_4^{n_1} \wx_5^{n_2} \wx_{h_14} \cdots \wx_{h_k4} \wx_{1j_14} \cdots \wx_{1j_l4}, \quad k,l \geq 0,\ h_i \in \I_3,\ j_t \in \I_{2,3}.
\]
Fix $h \in \I_3$. If $l = 0$, then $y \wx_{h4} \in  \mD_{12} \subseteq \mD_{1^22}$. 
If $l > 0$, then by repeated applications of \eqref{eq:aux1} we obtain
\[
y \wx_{h4} = a \, \wx_4^{n_1} \wx_5^{n_2} \wx_{h_14} \cdots \wx_{h_k4} \wx_{h'4} \wx_{1j_14} \cdots \wx_{1j_l4}
\]
for some $h' \in \I_3$ and $a \in \kk$. Hence $y \wx_{h4} \in \mD_{1^22}$.

For the second inclusion, we need to show that $\mD_1 \wx_{1j4} \subset \mD_1$ for all $j \in \I_{2,3}$. The subspace $\mD_1$ is spanned by elements
\[
y' = \wx_4^{n_1} \wx_5^{n_2} \wx_{h_14} \cdots \wx_{h_k4} \wx_{1j_14} \cdots \wx_{1j_l4} \wx_{i_1} \cdots \wx_{i_m},
\]
with $k,l,m \geq 0$, $h_r, i_s \in \I_3$, $j_t \in \I_{2,3}$. If $m = 0$, then $y' \wx_{1j4} \in \mD_1$ by definition. If $m > 0$, then by \eqref{eq:aux2} we obtain
\[
y' \wx_{1j4} = a' \, \wx_4^{n_1} \wx_5^{n_2} \wx_{h_14} \cdots \wx_{h_k4} \wx_{1j_14} \cdots \wx_{1j_l4} \wx_{1j'4} \wx_{i_1} \cdots \wx_{i_m}
\]
for some $j' \in \I_{2,3}$ and $a' \in \kk$. Thus $y' \wx_{1j4} \in \mD_1$.

\begin{step}
For all $i \in \I_3$, the following inclusions hold:
\begin{align*}
\wx_i \wtoba_2 & \subset \mD_{12} +\mD_{12}\wx_i, &
\wx_i \wtoba_{12} & \subset \mD_{1^22} +\mD_{1^22}\wx_i.
\end{align*}
\end{step}

The first inclusion is a consequence of the following explicit computations:
\begin{align*}
\wx_i \wx_4 &= \wx_{i4} + \omega^{i-1} \wx_5 \wx_i, \\
\wx_i \wx_5 &= -\omega^{1-i}q_1^{-1} \wx_{i4} + \omega^{1-i}q_2 \wx_4 \wx_i, \\
\wx_i \wx_4 \wx_5 &
= -q_2 \omega^{1-i}(\wx_4 +q_1\omega^{i-1} \wx_5) \wx_{i4} +q_2 \wx_5\wx_4\wx_i.
\end{align*}
Here, the first two equalities are straightforward. For the last, we use the following equalities:
\begin{align}\label{eq:B2-B12-commute}
\wx_{ij} \wx_4 &= -\omega^{i-1} \wx_5 \wx_{ij}, &
\wx_{ij} \wx_5 &= -\omega^{1-i}q_2 \wx_4 \wx_{ij}, & i\in\I_3, \, j\in\I_{4,5}.
\end{align}

For the second inclusion, we prove that $\wx_i \wx_{h_14} \cdots \wx_{h_k4} \in \mD_{1^22}+\mD_{1^22}\wx_i$ by induction on $k$. The case $k = 0$ is trivial. Assume that the statement holds for $k$: for any $h \in \I_3$,
\begin{align*}
\wx_i \wx_{h_14} \cdots \wx_{h_k4} \wx_{h4} \in \mD_{1^22} \wx_i \wx_{h4}
=\mD_{1^22} (\wx_{ih4}+( g_i\cdot \wx_{h4})\wx_i)
\\
\subset \mD_{1^22} (S_{1^22} + S_{12} \wx_i) \subset \mD_{1^22} +\mD_{1^22} \wx_i,
\end{align*}
where we use the inductive hypothesis, Step 1, and that $\mD_{1^22} S_{1^22} \subset \mD_{1^22}$.

\begin{step}
$\mD_2 \mD_{12} \subset \mD_{12}$ and $\mD_{12} \mD_{1^22} \subset \mD_{1^22}$.
\end{step}

The first inclusion can be written as $\wtoba_2 \wtoba_2 \wtoba_{12} \subset \wtoba_2 \wtoba_{12}$, which holds since $\wtoba_2$ is a subalgebra. For the second we use that $\wtoba_2 \wtoba_{12} = \wtoba_{12} \wtoba_2$,
which in turn follows from \eqref{eq:B2-B12-commute}, and the fact that $\wtoba_{12}$ and $\wtoba_2$ are subalgebras.

\begin{step}
For all $i \in \I_3$, $\wx_i \mD_{1^22} \subset \mD_{1^22} +\mD_{1^22}\wx_i$.
\end{step}

By \eqref{eq:aux2}, we have $\wx_i\wtoba_{1^22} \subset \wtoba_{1^22}\wx_i$. Then, using Steps 2 and 3 and that each $\wtoba_{\alpha}$ is a subalgebra, we get
\begin{align*}
\wx_i \mD_{1^22} &= \wx_i \wtoba_2 \wtoba_{12} \wtoba_{1^22} \\
&\subset (\mD_{12} +\mD_{12}\wx_i) \wtoba_{12} \wtoba_{1^22} =  \mD_{12}\wtoba_{12} \wtoba_{1^22}+ \mD_{12}\wx_i \wtoba_{12} \wtoba_{1^22} \\
&\subset\mD_{1^22}+ \mD_{12}  (\mD_{1^22} +\mD_{1^22}\wx_i) \wtoba_{1^22} \\
&\subset\mD_{1^22}+ \mD_{12}\mD_{1^22}\wtoba_{1^22}\wx_i \subset \mD_{1^22} +\mD_{1^22}\wx_i.
\end{align*}

\begin{step}
For all $i \in \I_3$, $\wx_i \mD_1 \subset \mD_1$, so $\mD_1$ is a left ideal.
\end{step}

For $i \in \I_3$, we use Step 4 and that $\wtoba_{1}$ is a subalgebra:
\[
\wx_i \mD_1 = \wx_i \mD_{1^22} \wtoba_1 \subset (\mD_{1^22} +\mD_{1^22}\wx_i)\wtoba_1 = \mD_{1^22} \wtoba_1 = \mD_1.
\]
The cases $i\in\I_{4,5}$ follow since $\wtoba_{2}$ is a subalgebra. 
\end{proof}

Next, using Claim \ref{claim:surjective-mult}, Claim \ref{claim:iso-factors}, Theorem \ref{thm:HV}, and that $\phi$ is surjective,
\[
\dim \wtoba \leq \dim \wtoba_2 \dim \wtoba_{12} \dim \wtoba_{1^22} \dim \wtoba_1
= \dim \toba(\HV) \leq \dim \wtoba,
\]
so $\phi$ is moreover an isomorphism. This concludes the proof of the lemma.
\end{proof}

\subsection{Proof of Theorem \ref{thm:presentation}}\label{subsec:proof-thm-presentation}
By Lemma \ref{lem:first-presentation}, we know that $\toba(\HV)$ is presented by generators $x_i$, $i \in \I_5$, and relations \eqref{eq:rel1}--\eqref{eq:rel8}, \eqref{eq:prelim8}--\eqref{eq:prelim13}. We now show that the subset $\cG$ already generates $\cJ(\HV)$, and that it is minimal. That is, we show:
\begin{itemize}[leftmargin=*]
\item the ideal $I$ generated by $\cG$ equals $\cJ(\HV)$; in particular, relations \eqref{eq:prelim8}--\eqref{eq:prelim13} belong to $I$;
\item if $r \in \cG$, then the ideal $I_r$ generated by $\cG \setminus \{r\}$ does not contain $r$, so $I_r\neq\cJ(\HV)$.
\end{itemize}
The tensor algebra $T(\HV)$ is $\N_0^2$-graded, with $x_1, x_2, x_3$ in degree $(1,0)$ and $x_4, x_5$ in degree $(0,1)$. We fix the usual partial order of $\N_0^2$,
\[
(a,b) \le (a',b') \quad \text{if and only if} \quad a \le a' \ \text{and} \ b \le b'.
\]
This induces an order on the set of homogeneous elements of $T(\HV)$.
The following table contains the $\N_0^2$-degrees for the relations $r$ of $\cG$:

\begin{table}[h]
\centering
\begin{tabular}{|c|c|c|}
\hline
$r$ & $\N_0^2$-degree & $g_r$ \\ \hline
\eqref{eq:rel1}--\eqref{eq:rel5}& $(2,0),(0,2)$ & $g_i^2$, $g_1g_2$, $g_1g_3$, $g_4^2$ \\
\eqref{eq:rel6} & $(1,1)$ & $g_ig_4$\\
\eqref{eq:prelim10}--\eqref{eq:prelim12} & $(2,1)$ & $g_1g_2g_4$, $g_1g_3g_4$\\
\eqref{eq:rel7}, \hspace{-8pt} \eqref{eq:prelim8}, \hspace{-8pt} \eqref{eq:prelim9} & $(2,2)$ & $g_1^2g_4^2$, $g_1g_2g_4^2$, $g_1g_3g_4^2$ \\
\eqref{eq:rel8}, \hspace{-8pt} \eqref{eq:prelim13}& $(4,2)$ & $g_1^4g_4^2$ \\ 
\hline
\end{tabular}
\caption{$\N_0^2$-degrees of the relations of $\toba(\HV)$}\label{table:relations-HV3}
\end{table}

Relations of degrees $(2,0)$, $(0,2)$ and $(1,1)$ cannot be generated by the other relations, since they have minimal degree and the relations of $\cG$ in each of these degrees are linearly independent. Hence \eqref{eq:rel1}--\eqref{eq:rel6} cannot be removed.

For the remaining assertions we use the software GAP \cite{GAP} with the package GBNP, following Algorithm~\ref{alg:redundant-relations}. Coefficients are taken in the field $\mathbb{Q}(\omega)(q_1)$, with $q_2=q_1^{-2}$.\\

\begin{algorithm}[H]
\caption{Dimension of the quotient and detection of redundant relations}
\label{alg:redundant-relations}

\KwIn{
Free non-commutative algebra $F = \kk\langle x_1,\dots,x_n\rangle$, graded by total degree, with the deg-lex order; \\
finite set $\cG\subset F$ of homogeneous relations
}

\KwOut{
$\dim F/\langle \cG\rangle$, and the list of essential and redundant elements of $\cG$
}

\BlankLine

$B \gets$ a Gröbner basis of $\langle \cG\rangle$\;
\If{$\mathrm{NF}(1, B)=0$}{\Return{$\langle\cG\rangle=F$}}
$D \gets$ number of monomials not divisible by any leading monomial of $B$ \tcp*{$D=\dim F/\langle\cG\rangle$}

\ForEach{$r \in \cG$}{
$d \gets \deg r$\;
$B_r \gets$ a Gröbner basis of $\langle \cG\setminus\{r\}\rangle$, truncated at degree $d$\;
\eIf{$\mathrm{NF}(r, B_r) = 0$}{
mark $r$ as \textbf{redundant}\;
}{
mark $r$ as \textbf{essential}\;
}
}

\Return{$D$ and the marks}

\end{algorithm}

\smallbreak

Since all the relations are homogeneous, the ideal $\langle\cG\setminus\{r\}\rangle$ is graded. Hence its homogeneous component of degree $d=\deg r$ is determined by a Gröbner basis truncated at degree $d$, which is finite. Thus the test in the loop decides exactly whether $r\in I_r$. Note that $\cG\setminus\{r\}$ includes the relations of the same degree as $r$; for instance, the three relations in \eqref{eq:rel7} are tested against each other.

The output of Algorithm~\ref{alg:redundant-relations} is the following.
\begin{itemize}[leftmargin=*]
\item $\mathrm{NF}(1,B)\neq 0$ and $\dim T(\HV)/I=2304$. Since $\cG\subset\cJ(\HV)$, there is a surjection $T(\HV)/I\twoheadrightarrow\toba(\HV)$. As $\dim\toba(\HV)=2304$ by Theorem \ref{thm:HV}, this surjection is an isomorphism, that is, $I=\cJ(\HV)$.
\item Every $r\in\cG$ is essential.
\end{itemize}
Therefore $\cG$ is a minimal set of generators of $\cJ(\HV)$.
\qed

\section{The Nichols algebra $\toba(\HVc)$}\label{sec:HV4}

Throughout this section we keep the notation of \S\ref{subsec:HVcuatro}. The action of $G$ on $\HVc$ was given in 
\eqref{eq:G-action-HV4}. We will use repeatedly that $\qt_1\qt_2=\qt_1^{-1}$.

Our aim is to give a minimal presentation of $\toba(\HVc)$ together with a PBW basis, see Theorem \ref{thm:presentation-HV4}. We follow the strategy of \S\ref{sec:HV}.

\subsection{Roots of $\HVc$}
Recall that $\HVc$ is Weyl equivalent to $\HV$: its root system is also of standard type $B_2$ \eqref{eq:B2-roots}.
 We set
\begin{align*}
\runowc&:=(\ad_c V_1)V_2', & \rdoswc&:=(\ad_c V_1)^2 V_2'.
\end{align*}

\begin{theorem}\label{thm:HV4}\cite[Theorem 8.3]{HV-rank2}
The multiplication map
\begin{align}\label{pbw:HV4}
\toba(V_2')\ot\toba(\runowc)\ot\toba(\rdoswc)\ot\toba(V_1)\to\toba(\HVc)
\end{align}
is an isomorphism of $\N_0^2$-graded objects in $\ydg$. Hence
\begin{align*}
\dim\toba(\HVc)=2304=2^83^2
\end{align*}
\end{theorem}

\subsection{The Nichols algebras of $V_1$ and $V_2'$}
The Nichols algebra $\toba(V_1)$ is $\FK_3$, as in \S\ref{sec:HV}. As $\gt_4$
and $\gt_5$ act on $V_2'$ by $-1$, $c(x_k\ot x_l)=-x_l\ot x_k$ for $k,l\in\I_{4,5}$;
hence $\toba(V_2')=\bigwedge V_2'$. As in Remark \ref{rem:inclusion}, we have
inclusions $\toba(V_1)\hookrightarrow\toba(\HVc)\hookleftarrow\toba(V_2')$, so the
defining relations of $\toba(V_1)$ and $\toba(V_2')$ hold in $\toba(\HVc)$.

\subsection{Structure of $\runowc$}
Let $i\in\I_3$. As in \S \ref{sec:HV} we set:
\begin{align*}
x_{i4}&:=(\ad_c x_i)x_4=x_ix_4-x_5x_i, & x_{i5}&:=(\ad_c x_i)x_5=x_ix_5-\qt_2x_4x_i.
\end{align*}

The subspace $\runowc$ is spanned by these elements.

\begin{lemma}\label{lem:V12-HV4}
\begin{enumerate}[leftmargin=*,label=\rm{(\alph*)}]
\item The following relations hold in $\toba(\HVc)$:
\begin{align}\label{eq:rels-11-HV4}
x_{i4}+\qt_1x_{(i+2)5}&=0, & i&\in\I_3.
\end{align}
\item $\runowc$ has basis $\{x_{i4}\}_{i\in\I_3}$, and $x_{i4}$ has $G$-degree
$\gt_{i4}$.
\end{enumerate}
\end{lemma}
\begin{proof}
Again, $\partial_k(x_{i4})=\partial_k(x_{i5})=0$ for $k\in\I_3$, and
\begin{align}\label{eq:der-xi4-HV4}
\begin{aligned}
\partial_4(x_{i4})&=x_i, & \partial_5(x_{i4})&=-\qt_1x_{i+2}, \\
\partial_4(x_{i5})&=-\qt_1\qt_2x_{i+1}, &\partial_5(x_{i5})&=x_i .
\end{aligned}
\end{align}
Hence $\partial_k\big(x_{i4}+\qt_1x_{(i+2)5}\big)=0$ for $k\in\I_{4,5}$, so \eqref{eq:rels-11-HV4} holds. Thus $\runowc$ is spanned by the $x_{i4}$'s,
which are linearly independent since $\partial_4(x_{i4})=x_i$.
\end{proof}

\subsection{The Nichols algebra $\toba(\runowc)$}

To compute $\toba(\runowc)$ we need the braiding of $\runowc$. By \eqref{eq:rels-11-HV4}, $x_{j5}=-\qt_1^{-1}x_{(j+1)4}$, $j\in\I_3$. For $i,j\in \I_3$, $k\in\I_{4,5}$:
\begin{align}\label{eq:action-V12-HV4}
\gt_i\cdot x_{j4}&=\qt_1^{-1}x_{(2j-i+1)4}, & \gt_k\cdot x_{j4}&=-\qt_1x_{(j+k)4}.
\end{align}
The degree of $x_{i4}$ is $\gt_{i4}$. Hence
\begin{align*}
c(x_{i4}\ot x_{j4})&=-x_{(2j-i)4}\ot x_{i4}, & i, j&\in\I_3,
\end{align*}
so $\toba(\runowc)\simeq\FK_3$, where the isomorphism is given by $x_i\mapsto x_{i4}$.

Thus $\toba(\runowc)$ is presented by generators $x_{i4}$, $i\in\I_3$, with relations
\begin{align*}
x_{i4}^2&=0, \qquad i\in\I_3,\\
x_{14}x_{24}+x_{24}x_{34}+x_{34}x_{14}&=0, \qquad
x_{14}x_{34}+x_{24}x_{14}+x_{34}x_{24}=0,
\end{align*}
and the following set is a basis:
\begin{align*}
\left\{x_{14}^{n_{14}}x_{24}^{n_{24}}x_{34}^{n_{34}}:0\le n_{i4}\le1\right\}
\cup\left\{x_{14}^{n_{14}}x_{24}x_{14}x_{34}^{n_{34}}:0\le n_{i4}\le1\right\}.
\end{align*}

\subsection{Structure of $\rdoswc$}

Set
\begin{align}\label{eq:xij4-HV4}
x_{ij4}:=(\ad_c x_i)x_{j4}=x_ix_{j4}-\qt_1^{-1}x_{(2j-i+1)4}x_i, && i,j\in\I_3,
\end{align}
where the second equality follows from \eqref{eq:action-V12-HV4}. Notice that $\rdoswc$
is spanned by the $x_{ij4}$'s, but relations may appear in $\toba(\HVc)$, and we need
them to determine a basis of $\rdoswc$.

\begin{lemma}\label{lem:V112-HV4}
\begin{enumerate}[leftmargin=*,label=\rm{(\alph*)}]
\item The following relations hold in $\toba(\HVc)$:
\begin{align}\label{eq:rels-21-HV4}
x_{ii4}&=0, & x_{i(i+1)4}&=0, \quad i\in\I_3, & x_{134}+x_{214}+x_{324}&=0.
\end{align}
\item $\rdoswc$ has basis $\{x_{134},x_{214}\}$. The elements $x_{i(i+2)4}$, $i\in\I_3$,
have $G$-degree $\gt_{i(i+2)4}$, which is central in $G$.
\end{enumerate}
\end{lemma}

\begin{proof}
(a) As $\ad_c$ is an algebra map, $(\ad_c x_i)(\ad_c x_j)(x_4)=\ad_c(x_ix_j)(x_4)$. Using the
relations of $\toba(V_1)$ we get
\begin{align*}
x_{ii4}&=0, &
x_{134}+x_{214}+x_{324}&=\ad_c(x_1x_3+x_2x_1+x_3x_2)(x_4)=0.
\end{align*}
For the remaining relations we compute the skew derivations. From \eqref{eq:der-xi4-HV4} we
get, in $T(\HVc)$, $\partial_k(x_{ij4})=0$ for $k\in\I_3$, and
\begin{align}\label{eq:der-xij4-HV4}
\begin{aligned}
\partial_4(x_{ij4})&=x_ix_j-x_{2j-i+1}x_{i+1}, \\
\partial_5(x_{ij4})&=-\qt_1\big(x_ix_{j+2}-x_{2j-i}x_{i+2}\big).
\end{aligned}
\end{align}
Taking $j=i+1$,
\begin{align*}
\partial_4(x_{i(i+1)4})&=x_ix_{i+1}-x_ix_{i+1}=0, &
\partial_5(x_{i(i+1)4})&=-\qt_1\big(x_i^2-x_{i+2}^2\big)=0
\end{align*}
in $\toba(\HVc)$. Hence $x_{i(i+1)4}\in\cap_k\ker\partial_k$, so $x_{i(i+1)4}=0$.

\smallbreak
(b) By (a), $\rdoswc$ is spanned by $x_{134}$, $x_{214}$ and $x_{324}=-x_{134}-x_{214}$.
By \eqref{eq:der-xij4-HV4} and the relations of $\toba(V_1)$,
\begin{align*}
\partial_4(x_{134})&=x_1x_3-x_3x_2=2x_1x_3+x_2x_1, & \partial_4(x_{214})&=x_2x_1-x_1x_3 .
\end{align*}
These elements are linearly independent, since $x_1x_3$ and $x_2x_1$ belong to the basis
of $\toba(V_1)$. Hence $x_{134}$ and $x_{214}$ are linearly independent.
\end{proof}

\begin{remark}
By \eqref{eq:xij4-HV4} and \eqref{eq:rels-21-HV4}, for all $i\in\I_3$,
\begin{align}\label{eq:xi-x4-HV4}
\begin{aligned}
x_ix_{i4}&=\qt_1^{-1}x_{(i+1)4}x_i, \\ x_ix_{(i+1)4}&=\qt_1^{-1}x_{i4}x_i, \\
x_ix_{(i+2)4}&=\qt_1^{-1}x_{(i+2)4}x_i+x_{i(i+2)4}.
\end{aligned}
\end{align}
\end{remark}

\subsection{The Nichols algebra $\toba(\rdoswc)$}\label{subsec:V112'}

To compute the braiding of $\rdoswc$ we need the action of $G$. By \eqref{eq:G-action-HV4}
and \eqref{eq:action-V12-HV4},
\begin{align}\label{eq:action-V112-HV4}
\begin{aligned}
\gt_h\cdot x_{j(j+2)4}&=-\qt_1^{-1}x_{(2j-h)(2j-h+2)4}, \\
\gt_4\cdot x_{j(j+2)4}&=-\qt_1^2x_{(j+1)(j+3)4}, \\
\gt_5\cdot x_{j(j+2)4}&=-\qt_1^2x_{(j+2)(j+4)4}.
\end{aligned}\end{align}
Using \eqref{eq:rels-21-HV4}, the braiding is given by:
\begin{align*}
c(x_{i(i+2)4}\ot x_{j(j+2)4})=-x_{j(j+2)4}\ot x_{i(i+2)4}, \qquad i,j\in\I_{2}.
\end{align*}
Consequently
$\toba(\rdoswc)\simeq\bigwedge\rdoswc$. It is presented by generators $\{x_{134},x_{214}\}$,
with relations
\begin{align*}
x_{134}^2&=x_{214}^2=0, & x_{134}x_{214}+x_{214}x_{134}&=0,
\end{align*}
and it has basis
$\left\{x_{134}^{n_{134}}x_{214}^{n_{214}}:0\le n_{134},n_{214}\le1\right\}$.

\subsection{Defining relations of $\toba(\HVc)$} The main result of this section is the following:

\begin{theorem}\label{thm:presentation-HV4}
The Nichols algebra $\toba(\HVc)$ is presented by generators $x_i$, $i\in\I_5$,
and relations
\begin{align}
x_i^2&=0, \quad i\in\I_5, \label{eq:rel4-1}\\
x_1x_2+x_2x_3+x_3x_1&=0, \label{eq:rel4-2} \\ x_1x_3+x_2x_1+x_3x_2&=0, \label{eq:rel4-3}\\
x_4x_5+x_5x_4& =0, \label{eq:rel4-4}\\
x_{i4}+\qt_1x_{(i+2)5}&=0, \quad i\in\I_3, \label{eq:rel4-5}\\
x_{14}^2&=0, \label{eq:rel4-6}\\
x_{14}x_{24}+x_{24}x_{34}+x_{34}x_{14}&=0,\label{eq:rel4-7} \\
x_{14}x_{34}+x_{24}x_{14}+x_{34}x_{24}&=0, \label{eq:rel4-8}\\
x_{134}x_{214}+x_{214}x_{134}&=0. \label{eq:rel4-9}
\end{align}
Let $\cG'$ be the set of generators \eqref{eq:rel4-1}--\eqref{eq:rel4-9} of the
ideal $\cJ(\HVc)$. Then $\cG'$ is minimal. Moreover, the following set is a
basis of $\toba(\HVc)$:
\begin{align*}
\mathtt{B}'=\{b_2b_{12}b_{1^22}b_1 : b_\alpha\in\mathtt{B}'_\alpha\},
\end{align*}
where $\mathtt{B}'_\alpha$ coincides with $\mathtt{B}_\alpha$ in
Theorem \ref{thm:presentation}.
\end{theorem}

The proof follows the same steps as that of Theorem \ref{thm:presentation}, and is postponed to \S\ref{subsec:proof-thm-presentation-HV4}.

\subsubsection{A first presentation of $\toba(\HVc)$}

We now give a presentation of $\toba(\HVc)$ which, although far from minimal, is useful to check that $\mathtt{B}'$ is a basis of $\toba(\HVc)$. Later we will discard some of these relations in order to get a minimal set.

\begin{lemma}\label{lem:first-presentation-HV4}
The Nichols algebra $\toba(\HVc)$ is presented by generators $x_i$, $i\in\I_5$,
with relations \eqref{eq:rel4-1}--\eqref{eq:rel4-9} and
\begin{align}
x_{i4}^2&=0, \quad i\in \I_{2,3}\label{eq:prelim4-1}\\
x_{i(i+1)4}&=0, \quad i\in\I_3, \label{eq:prelim4-2}\\
x_{134}+x_{214}+x_{324}&=0, \label{eq:prelim4-3}\\
x_{i(i+2)4}^2&=0, \quad i\in\I_{2} \label{eq:prelim4-4}\\
x_{i4}x_4+x_5x_{i4}&=0,  \quad i\in\I_3, \label{eq:prelim4-5}\\
x_{i4}x_5+\qt_2x_4x_{i4}&=0, \quad i\in\I_3, \label{eq:prelim4-5prima}\\
x_ix_{j(j+2)4}+\qt_1^{-1}x_{(2j-i)(2j-i+2)4}\,x_i&=0, \quad i,j\in\I_3, \label{eq:prelim4-6}\\
x_{j(j+2)4}\,x_{i4}+\qt_1^{-1}x_{i4}\,x_{j(j+2)4}&=0, \quad i,j\in\I_3. \label{eq:prelim4-7}
\end{align}
\end{lemma}

\begin{proof}
Let $\wtoba$ be the algebra presented by generators $\wx_i$, $i\in\I_5$, with
relations \eqref{eq:rel4-1}--\eqref{eq:rel4-9} and
\eqref{eq:prelim4-1}--\eqref{eq:prelim4-7}, written in the $\wx_i$'s.

\begin{claim}\label{claim:rels-hold-HV4}
There exists a surjective algebra map $\phi\colon\wtoba\to\toba(\HVc)$ such that
$\phi(\wx_i)=x_i$, $i\in\I_5$.
\end{claim}
\begin{proof}
We have to check that all the relations hold in $\toba(\HVc)$.
Relations \eqref{eq:rel4-1}--\eqref{eq:prelim4-4} hold in $\toba(\HVc)$ by a version of Remark \ref{rem:inclusion} for $\HVc$.

\smallbreak
\noindent\emph{Relations \eqref{eq:prelim4-5}, \eqref{eq:prelim4-5prima}.} By direct computation,
\begin{align*}
x_{i4}x_4+x_5x_{i4}&=x_ix_4^2-x_5^2x_i, &
x_{i5}x_5+\qt_2x_4x_{i5}&=x_ix_5^2-\qt_2^2x_4^2x_i,
\end{align*}
which vanish by \eqref{eq:rel4-1}.

\smallbreak
\noindent\emph{Relations \eqref{eq:prelim4-6}.} Using \eqref{eq:action-V112-HV4} gives
\begin{align*}
(\ad_c x_i)(x_{j(j+2)4})=x_ix_{j(j+2)4}+\qt_1^{-1}x_{(2j-i)(2j-i+2)4}\,x_i.
\end{align*}
Hence we have to show that $(\ad_c x_i)(x_{j(j+2)4})=0$. As $\ad_c$
is an algebra map, $(\ad_c x_i)(\ad_c x_j)=\ad_c(x_ix_j)$. We distinguish three
cases.
\begin{itemize}[leftmargin=*]
\item $j=i$: $(\ad_c x_i)(x_{i(i+2)4})=\ad_c(x_i^2)(x_{(i+2)4})=0$.
\item $j=i+1$: here $x_{(i+1)(i+3)4}=(\ad_c x_{i+1})(x_{i4})$ and
$x_ix_{i+1}=-x_{i+1}x_{i+2}-x_{i+2}x_i$ by \eqref{eq:rel4-2}. Hence
\begin{align*}
(\ad_c x_i)(x_{(i+1)i4})=-(\ad_c x_{i+1})(x_{(i+2)i4})-(\ad_c x_{i+2})(x_{ii4})=0,
\end{align*}
by \eqref{eq:rels-21-HV4}, since $i=(i+2)+1$.
\item $j=i+2$: here $x_{(i+2)(i+4)4}=(\ad_c x_{i+2})(x_{(i+1)4})$ and
$x_ix_{i+2}=-x_{i+1}x_i-x_{i+2}x_{i+1}$. Hence $(\ad_c x_i)(x_{(i+2)(i+1)4})=0$ by a similar argument.
\end{itemize}

\smallbreak
\noindent\emph{Relations \eqref{eq:prelim4-7}.} Fix $j\in\I_3$. We use
\eqref{eq:xi-x4-HV4}, \eqref{eq:rel4-6}, \eqref{eq:rel4-7} and
\eqref{eq:prelim4-1}, and distinguish three cases. For $i=j+2$,
\begin{align*}
x_{j(j+2)4}x_{(j+2)4}&=x_jx_{(j+2)4}^2-\qt_1^{-1}x_{(j+2)4}x_jx_{(j+2)4}\\
&=-\qt_1^{-1}x_{(j+2)4}\big(\qt_1^{-1}x_{(j+2)4}x_j+x_{j(j+2)4}\big) \\
&=-\qt_1^{-1}x_{(j+2)4}x_{j(j+2)4}.
\end{align*}
For $h=j+1$, we use \eqref{eq:rel4-7} to get $x_{(j+2)4}x_{(j+1)4}=-x_{j4}x_{(j+2)4}-x_{(j+1)4}x_{j4}$. Then
\begin{align*}
x_{j(j+2)4}x_{(j+1)4}&=x_jx_{(j+2)4}x_{(j+1)4}-\qt_1^{-2}x_{(j+2)4}x_{j4}x_j\\
&= -\qt_1^{-1}x_{(j+1)4}x_{j(j+2)4} \\
& \quad-\qt_1^{-2}\big(x_{(j+1)4}x_{(j+2)4}+x_{j4}x_{(j+1)4}+x_{(j+2)4}x_{j4}\big)x_j\\
&=-\qt_1^{-1}x_{(j+1)4}x_{j(j+2)4}.
\end{align*}
The case $i=j$ follows analogously to $i=j+1$.
\end{proof}

Set $S_2:=\{\wx_4,\wx_5\}$, $S_{12}:=\{\wx_{i4}\}_{i\in\I_3}$,
$S_{1^22}:=\{\wx_{134},\wx_{214}\}$, $S_1:=\{\wx_i\}_{i\in\I_3}$. Let
$\wtoba_\alpha$ be the subalgebra generated by $S_\alpha$, $\alpha\in\varDelta_+$.

\begin{claim}\label{claim:factors-HV4}
For each $\alpha\in\varDelta_+$ there is an algebra isomorphism
$\toba(V_\alpha)\to \wtoba_\alpha$. In particular,
$\dim\wtoba_\alpha=\dim\toba(V_\alpha)$.
\end{claim}
The proof is the same as for Claim \ref{claim:iso-factors}.

\begin{claim}\label{claim:surjective-mult-HV4}
The multiplication map
$\wtoba_2\ot\wtoba_{12}\ot\wtoba_{1^22}\ot\wtoba_1\to\wtoba$ is surjective.
\end{claim}
\begin{proof} The strategy coincides with the one of Claim \ref{claim:surjective-mult}.
We fix the following subspaces of $\wtoba$:
\begin{align*}
\mD_2&:=\wtoba_2, & \mD_{12}&:=\wtoba_2\wtoba_{12}, &
\mD_{1^22}&:=\wtoba_2\wtoba_{12}\wtoba_{1^22}, &
\mD_1&:=\wtoba_2\wtoba_{12}\wtoba_{1^22}\wtoba_1 .
\end{align*}
We want to show that $\wtoba=\mD_1$. Since $1\in\mD_1$, it suffices to prove
that $\mD_1$ is a left ideal of $\wtoba$, which reduces to showing that
$\wx_i\mD_1\subseteq\mD_1$ for all $i\in\I_5$.

We first record some consequences of the defining relations of $\wtoba$. By
\eqref{eq:xij4-HV4}, \eqref{eq:rel4-1} and \eqref{eq:rel4-5},
\begin{align*}
\wx_{ii4}=-\wx_i\wx_5\wx_i-\qt_1^{-1}\wx_{(i+1)4}\wx_i=-\wx_i\wx_5\wx_i+\wx_{i5}\wx_i
=-\qt_2\wx_4\wx_i^2=0 .
\end{align*}
Together with \eqref{eq:prelim4-2}, this shows that \eqref{eq:xi-x4-HV4} holds. In particular, by \eqref{eq:prelim4-3},
\begin{align}\label{eq:xi-S12-HV4}
\wx_i\wx_{j4}&\in\operatorname{span}(S_{1^22})+\operatorname{span}(S_{12}\,\wx_i), & i,j&\in\I_3 .
\end{align}
Once we have these relations, the proof follows the same steps as the proof of Claim \ref{claim:surjective-mult}, since we have again enough relations to exchange PBW terms appropriately. With \eqref{eq:xi-S12-HV4}, \eqref{eq:prelim4-5} and \eqref{eq:prelim4-5prima} playing the role of \eqref{eq:B2-B12-commute}, \eqref{eq:prelim4-6} together with \eqref{eq:prelim4-3} that of \eqref{eq:aux2}, and \eqref{eq:prelim4-7} that of \eqref{eq:aux1}, Steps 1--5 in the proof of Claim \ref{claim:surjective-mult} apply verbatim.
\end{proof}

Next, using Claims \ref{claim:rels-hold-HV4}, \ref{claim:factors-HV4} and
\ref{claim:surjective-mult-HV4}, and Theorem \ref{thm:HV4},
\begin{align*}
2304=\dim\toba(\HVc)\le\dim\wtoba\le\prod_{\alpha\in\varDelta_+}\dim\wtoba_\alpha
=\prod_{\alpha\in\varDelta_+}\dim\toba(V_\alpha)=2304 .
\end{align*}
Hence all these inequalities are equalities. Therefore $\phi$ is an
isomorphism, the maps of Claim \ref{claim:factors-HV4} are isomorphisms, and the
multiplication map of Claim \ref{claim:surjective-mult-HV4} is bijective. This
concludes the proof of the lemma.
\end{proof}

\subsection{Proof of Theorem \ref{thm:presentation-HV4}}\label{subsec:proof-thm-presentation-HV4}
By Lemma \ref{lem:first-presentation-HV4}, $\toba(\HVc)$ is presented by
generators $x_i$, $i\in\I_5$, and relations \eqref{eq:rel4-1}--\eqref{eq:rel4-9},
\eqref{eq:prelim4-1}--\eqref{eq:prelim4-7}. Moreover, the multiplication map
$\toba(V_2')\ot\toba(\runowc)\ot\toba(\rdoswc)\ot\toba(V_1)\to\toba(\HVc)$ is
bijective, so $\mathtt{B}'$ is a basis of $\toba(\HVc)$; in particular we
recover the decomposition \eqref{pbw:HV4}.
It remains to show that the relations \eqref{eq:prelim4-1}--\eqref{eq:prelim4-7}
already belong to the ideal generated by $\cG'$, and that $\cG'$ is minimal.

The tensor algebra $T(\HVc)$ is $\N_0^2$-graded, with $x_1,x_2,x_3$ in degree
$(1,0)$ and $x_4,x_5$ in degree $(0,1)$; we partially order $\N_0^2$ as in
\S\ref{subsec:proof-thm-presentation}.
This induces an order on the set of homogeneous elements of $T(\HVc)$.
Table \ref{table:HV4} contains the $\N_0^2$-degrees for the relations $r$.

\begin{table}[h]
\centering
\begin{tabular}{|c|c|c|}
\hline
$r$ & $\N_0^2$-degree & $\gt_r$ \\ \hline
\eqref{eq:rel4-1}--\eqref{eq:rel4-4}& $(2,0),(0,2)$ & $\gt_i^2$, $\gt_1\gt_2$, $\gt_1\gt_3$, $\gt_4^2$\\
\eqref{eq:rel4-5} & $(1,1)$ & $\gt_{i}\gt_4$\\
\eqref{eq:prelim4-2}--\eqref{eq:prelim4-3}& $(2,1)$ & $\gt_1\gt_2\gt_4$, $\gt_1\gt_3\gt_4$\\
\eqref{eq:prelim4-5}--\eqref{eq:prelim4-5prima} & $(1,2)$  & $\gt_i\gt_{4}^2$, $\gt_{i+1}\gt_4^2$\\
\eqref{eq:rel4-6}--\eqref{eq:rel4-8}, \eqref{eq:prelim4-1}  & $(2,2)$ & $(\gt_1\gt_4)^2$, $\gt_1\gt_3\gt_4^2$, $\gt_1^2\gt_4^2$, $\gt_1\gt_2\gt_4^2$ \\
\eqref{eq:prelim4-6} & $(3,1)$ & $\gt_i\gt_1\gt_3\gt_4$\\
\eqref{eq:prelim4-7} & $(3,2)$ & $\gt_1^2\gt_{i+2}\gt_4^2$ \\ 
        \eqref{eq:rel4-9}, \eqref{eq:prelim4-4} & $(4,2)$ & $\gt_1^3\gt_2\gt_4^2$\\ 
        \hline
\end{tabular}
\caption{$\N_0^2$-degrees of the relations of $\toba(\HVc)$}\label{table:HV4}
\end{table}
As for Theorem \ref{thm:presentation}, relations of degrees $(2,0)$, $(0,2)$, $(1,1)$, that is \eqref{eq:rel4-1}--\eqref{eq:rel4-5}, cannot be removed. For degrees $(2,1)$, $(1,2)$, $(2,2)$, $(3,1)$, $(3,2)$  and $(4,2)$, we use the software GAP \cite{GAP}, as described in Algorithm~\ref{alg:redundant-relations}. With this procedure, we check that $\cG'$ is a minimal set of relations.
\qed

\section{Generation in degree one}

In this section we deal with the Andruskiewitsch-Schneider Conjecture \cite[\S 5]{AS-Annals} for $\HV$ and $\HVc$.
Let $V$ be either $\HV$ or $\HVc$, and let $\wtoba$ be a finite-dimensional pre-Nichols algebra of $V$, with a fixed isomorphism $\wtoba^1\simeq V$ in $\ydg$. This induces an epimorphism $\pi:T(V) \twoheadrightarrow \wtoba$ of graded Hopf algebras in $\ydg$.
We proceed as in \cite[Lemma 5.4]{AS-Annals} to show that this map factors through all the defining relations of the ideal $\mathcal{J} (V)$. We start with some technical results.

\begin{lemma}\label{lem:trivial-braiding-zero}
Let $\wtoba$ be a finite-dimensional pre-Nichols algebra of $V$, and let $r\in\cP(\wtoba)$ be homogeneous of degree $\ge 2$ such that
$c(r\ot r)=r\ot r$. Then $r=0$.
\end{lemma}
\begin{proof}
As $r$ is primitive and $c(r\ot r)=r\ot r$, the elements $r\ot1$ and $1\ot r$ commute in $\wtoba\underline{\ot}\wtoba$. Hence
$\Delta(r^n)=\sum_{k=0}^n\binom nk r^k\ot r^{n-k}$ for all $n\in\N$.

Suppose $r\neq0$. As $\wtoba$ is finite-dimensional and $r$ has positive degree, $r$ is nilpotent; let $n\ge2$ be minimal such that $r^n=0$. The component of $\Delta(r^n)$ in $\wtoba^d\ot\wtoba^{(n-1)d}$ is $n\,r\ot r^{n-1}\neq0$, since $\operatorname{char}\kk=0$ and $r^{n-1}\neq0$, a contradiction.
\end{proof}

For $r\in\cG$ (respectively, $r\in\cG'$) we denote by $g_r$ (respectively, $\gt_r$) its $G$-degree.

\begin{lemma}\label{lemma:S-discard-prmitive-trivial}

\begin{enumerate}[leftmargin=*,label=\rm{(\alph*)}]
\item\label{item:S-discard-HV3} Let $\wtoba$ be a finite-dimensional pre-Nichols algebra of $\HV$. Then \eqref{eq:rel1}--\eqref{eq:rel8} hold in $\wtoba$.

\item \label{item:S-discard-HV4}
Let $\wtoba$ be a finite-dimensional pre-Nichols algebra of $\HVc$. Then the relations \eqref{eq:rel4-1}--\eqref{eq:rel4-9} hold in $\wtoba$.
\end{enumerate}

\end{lemma}
\begin{proof}
\ref{item:S-discard-HV3} Assume that one of the defining relations in \eqref{eq:rel1}--\eqref{eq:rel8} is not zero in $\wtoba$. Let $r$ be of minimal degree such that $r\ne 0$. By \cite[Lemma 3.2]{An-diagonal}, $r\in\cP(\wtoba)$ as the presentation is minimal. By direct computation, $g_r\cdot r=r$, so $c(r\otimes r)=r\otimes r$. This contradicts Lemma \ref{lem:trivial-braiding-zero}. Hence, all the relations \eqref{eq:rel1}--\eqref{eq:rel8} hold in $\wtoba$. 

\smallbreak 

\noindent\ref{item:S-discard-HV4} Assume that one of the defining relations in \eqref{eq:rel4-1}--\eqref{eq:rel4-9} is not zero in $\wtoba$. Let $r$ be of minimal degree such that $r\ne 0$. Again, using \cite[Lemma 3.2]{An-diagonal} and that $\gt_r\cdot r=r$ by direct computation, we get a contradiction with Lemma \ref{lem:trivial-braiding-zero}. Hence, all the relations \eqref{eq:rel4-1}--\eqref{eq:rel4-9} hold in $\wtoba$.
\end{proof}

We can now prove the main result of this section, namely, that $\toba(V)$ is the unique finite-dimensional pre-Nichols (respectively, post-Nichols) algebra of $V$.

\begin{theorem}\label{thm:pre-post-Nichols}
Let $V$ be either $\HV$ or $\HVc$.
\begin{enumerate}[leftmargin=*,label=\rm{(\alph*)}] 
\item\label{item:prenichols} Let $\wtoba =\oplus_{n\geq0} \wtoba^n$ be a finite-dimensional pre-Nichols algebra of $V$. Then $\wtoba\simeq\toba(V)$.

\item\label{item:postnichols} Let $\cF =\oplus_{n\geq0} \cF^n$ be a finite-dimensional post-Nichols algebra of $V$. Then $\cF\simeq\toba(V)$.
\end{enumerate}
\end{theorem}

\begin{proof}
For \ref{item:prenichols} we proceed as in \cite [Theorem 4.1]{An-diagonal}. By definition, $\wtoba \simeq T(V)/ I$, where $I$ is a 
graded Yetter-Drinfeld submodule and Hopf ideal of $T(V)$ generated by homogeneous elements of degree $\geq 2$, so $I \subseteq \cJ (V)$. By Lemma \ref{lemma:S-discard-prmitive-trivial}, $I = \cJ (V)$, hence $\wtoba \simeq \toba(V)$.

\smallbreak

\noindent\ref{item:postnichols} By Lemmas \ref{lemma:HV3-self-dual} and \ref{lemma:HV4-self-dual} $V^*\simeq V$ as braided vector spaces. Let $\mathcal{F} =\oplus_{n\geq0} \mathcal{F}^n$ be a finite-dimensional post-Nichols algebra of $V$. By \cite[Lemma 5.5]{AS-adv}, $\mathcal{F}^*$ is a finite-dimensional pre-Nichols algebra of $V^*$. By \ref{item:prenichols} we have that $\mathcal{F}^*\simeq \toba(V^*)$, hence $\mathcal{F}\simeq \toba(V)$.
\end{proof}

Finally, we prove that the Andruskiewitsch-Schneider Conjecture holds.

\begin{theorem}\label{thm:gen-degree-one}
Let $H$ be a finite-dimensional pointed Hopf algebra with $G(H)\simeq G$ with infinitesimal braiding $V$.
Then $H$ is generated by its group-like and skew-primitive elements.
\end{theorem}
\begin{proof}
As in \cite[Theorem 5.5]{AS-Annals}, the proof of the statement boils down to showing that $\toba(V)$ is the only finite-dimensional post-Nichols algebra of $V$, which is precisely the content of Theorem \ref{thm:pre-post-Nichols} \ref{item:postnichols}.
\end{proof}

\section{Liftings of $\HV$}\label{sec:liftings}

In this section we compute all finite-dimensional pointed Hopf algebras whose infinitesimal braiding is $\HV$. By Theorem \ref{thm:gen-degree-one} it remains to consider all liftings of $\toba(\HV)\# \Bbbk G$, i.e. all Hopf algebras $H$ such that $\operatorname{gr} H \simeq \toba(\HV)\# \Bbbk G$. We will follow the strategy developed in \cite{A+,AAG}.

\subsection{Stratification}\label{subsec:strata} The first task is to come up with a convenient stratification $\cG= \cG_0 \sqcup \cG_1 \sqcup \cdots  \sqcup \cG_l$ 
of the minimal set of generators of the ideal $\cJ (\HV)$ found in Theorem \ref{thm:presentation}. 
We set:
\begin{align*}
\toba_0 &= T(\HV), & \toba_k &= T ( \HV ) / \langle \cup_{j=0}^{k-1} \cG_j \rangle, \quad k\in\I_l, & 
\toba_{l+1}=\toba(\HV).
\end{align*}
We require the following two conditions on $\cG_k$, $0\le k  \le l$:
\begin{itemize}[leftmargin=*]
\item The vector space spanned by
$\cG_k$ is a $\Bbbk G$-Yetter-Drinfeld submodule of $T(\HV)$.
\item The elements of $\cG_k$ are primitive in the braided Hopf algebra $\toba_k$, which ensures that $\toba_{k+1}$ is also a braided Hopf algebra. 
\end{itemize}
A stratification with these properties is the following:
\begin{align*}
\cG_0=& \{x_4^2, x_5^2 \}  ,& \cG_1&= \{ s:=x_4x_5+x_5x_4  \} ,
\\
\cG_2 =& \{ x_i^2 \colon i \in \I_{3} \}, & \cG_3&= \{ x_1 x_i + x_{5-i} x_1 + x_i x_{5-i} : i\in\I_{2,3} \},
\\
\cG_4= & \{ x_{i4}+ \omega^{i-1}q_1x_{i5} \colon i\in \I_3 \} , & \cG_5& =  \{ x_{i4}^2  \colon i\in \I_3 \},
\\
\cG_6 =& \{ x_{124}x_{134}+x_{134}x_{124} \}.
\end{align*}

For $r\in\cG$, let $g_r$ be the element of $G$ such that $r\in T(\HV)_{g_r}$, see Table \ref{table:relations-HV3}.

\smallbreak

To determine whether a relation $r$ can be \emph{deformed} in \S \ref{subsec:cleft-objects}, we need to compute the $G$-action on $r$.
We keep the notation of \S\ref{subsubsec:HV-rack}. To deal with $\cG_4$ and $\cG_5$, we need a technical result.

\begin{lemma}\label{lem:chi12}
\begin{enumerate}[leftmargin=*,label=\rm{(\alph*)}]
\item\label{item:chi12} There exists a unique character $\chi_{12}\colon G\to\Bbbk^\times$ such that
\begin{align*}
\chi_{12}(g)&=q_1^{-1}, & \chi_{12}(\epsilon)&=1, & \chi_{12}(z)&=-q_1.
\end{align*}
\item\label{item:G4} Let $P_i:=\omega^{i-1}\big(x_{i4}+\omega^{i-1}q_1x_{i5}\big)\in T(\HV)$, $i\in\I_3$. Then,
\begin{align*}
h\cdot P_i&=\operatorname{sgn}(h)\chi_{12}(h)\,P_{h\cdot i}, & h&\in G,\ i\in\I_3.
\end{align*}
\end{enumerate}
\end{lemma}
\begin{proof}
\ref{item:chi12} Set $w_i:=\omega^{i-1}x_{i4}\in\toba_5$, $i\in\I_3$. As $\{w_i\}$ is a basis of $V_{12}$, there exists a function $\chi_{12}:G\to\Bbbk^{\times}$ such that $h\cdot w_i=\chi_{12}(h)w_{h\cdot i}$. As in Lemma \ref{lem:characters} we can check that $\chi_{12}$ is a character. It is uniquely determined by its values on $g$, $\epsilon$ and $z$ as these elements generate $G$.

\smallbreak

\noindent\ref{item:G4} Since $G$ acts by automorphisms, $h\cdot(\ad_c x)(y)=(\ad_c\, h\cdot x)(h\cdot y)$ for all $h\in G$. Hence, there exists a function $\eta:G\to \Bbbk^{\times}$ such that $h\cdot P_i=\eta(h)P_{h\cdot i}$. As in the previous item we prove that $\eta$ is a character. In addition,
\begin{align*}
\epsilon\cdot P_i&=P_{i+1}, & g\cdot P_i&=-q_1^{-1}P_{2-i}, & z\cdot P_i&=-q_1P_i,
\end{align*}
so $\eta=\operatorname{sgn}\chi_{12}$ as they have the same values on the generators of $G$.
\end{proof}

The previous information allows us to describe the $G$-action on each stratum, using \eqref{eq:action-rack-HV3}:
\begin{itemize}[leftmargin=*,label=$\heartsuit$]
\item $\cG_0$: $x_k^2\in T(\HV)_{g_4^2}$ and $h\cdot x_k^2=\chi_k^2(h)\,x_{h\cdot k}^2$, for all $h\in G$, $k\in\I_{4,5}$.

\smallbreak

\item $\cG_1$: $x_4x_5+x_5x_4\in T(\HV)_{g_4^2}$ and
$h\cdot (x_4x_5+x_5x_4)=\chi_{45}(h)\, (x_4x_5+x_5x_4)$ for all $h\in G$.

\smallbreak

\item $\cG_2$: $x_i^2\in T(\HV)_{g_1^2}$ and $h\cdot x_i^2=\chi^2(h)\,x_{h\cdot i}^2$ for all $h\in G$, $i\in\I_3$.

\smallbreak

\item $\cG_3$: $r_i:=x_1x_i+x_{5-i}x_1+x_ix_{5-i}\in T(\HV)_{g_1g_i}$, and 
$h\cdot r_i=\chi^2(h)\,r_{\operatorname{sgn}(h)i}$, where the subindex is taken modulo $5$, $h\in G$, $i\in\I_{2,3}$.

\smallbreak

\item $\cG_4$: As in Lemma \ref{lem:chi12}, $P_i:=\omega^{i-1}\big(x_{i4}+\omega^{i-1}q_1x_{i5}\big)
\in T(\HV)_{g_ig_4}$, and $h\cdot P_i=\operatorname{sgn}\chi_{12}(h)\,P_{h\cdot i}$, for all $h\in G$, $i\in\I_3$.

\smallbreak

\item $\cG_5$: As in Lemma \ref{lem:chi12}, we set $w_i:=\omega^{i-1}x_{i4}$, $i\in\I_3$. Hence
$w_i^2\in T(\HV)_{g_1^2g_4^2}$ and $h\cdot w_i^2=\chi_{12}^2(h)\,w_{h\cdot i}^2$, for all $h\in G$, $i\in\I_3$.

\smallbreak

\item $\cG_6$: Set $u:=x_{124}x_{134}+x_{134}x_{124}\in T(\HV)_{g_1^4g_4^2}$. Then $h\cdot u=\chi^4\chi_{45}(h)\,u$ for all $h\in G$.
\end{itemize}

\begin{lemma}\label{lem:gr-neq-gi}
If $r\in\cG$, then $g_r \neq g_i$ for all $i \in \I_4$.
\end{lemma}
\begin{proof}
We use the action of \(G\) on \(V=V_1\oplus V_2\) given in \eqref{eq:G-action}. Notice that the degree of each element of $\cG_k$ is, respectively,
\begin{align*}
&g_4^2, & &g_4^2, & &g_i^2, & &g_1g_i, & &g_ig_4, & &g_1^2g_4^2, & &g_1^4g_4^2.
\end{align*}
We proceed case by case:

\begin{enumerate}[leftmargin=*]
\item \(g_4^2\) acts as the identity on \(V_2\). If \(g_4^2 = g_i\) for some \(i \in \mathbb{I}_3\), then \(g_i\) would act as the identity on \(V_2\), but \(g_1,g_2,g_3\) interchange \(x_4,x_5\). If \(g_4^2 = g_4\), then \(g_4=1\), a contradiction. Thus \(g_4^2\notin\{g_i\}_{i\in \mathbb{I}_4}\).

\item $g_1^2$ does not interchange $x_4,x_5$; hence it cannot be equal to $g_1,g_2,g_3$. Also, $g_1^2\cdot x_4=q_2x_4$,  $g_4\cdot x_4=-x_4$, $g_1^2\cdot x_i=x_i$,  $g_4\cdot x_i=q_1 x_i$, hence $g_1^2 \ne g_4$ since $q_1^2q_2=1$. Thus $g_1^2\notin\{g_i\}_{i\in \mathbb{I}_4}$.

\item  The element \(g_1g_2\) is not equal to \(g_1\) or \(g_2\), since  \(g_1\ne e\) and \(g_2\ne e\). 
Also, $g_1g_2\cdot x_3=x_1$, $g_3\cdot x_3=-x_3$, $g_4\cdot x_3 =q_1x_3$, so \(g_1g_2\ne g_3, g_4\). Analogously, $g_1g_3\ne g_i$ for all $i\in \I_4$.

\item For each $i\in \I_3$, $g_i g_4 \neq g_i, g_4$. Also, $g_i g_4 \ne g_j$ for all $j \in \mathbb{I}_3$ with $j\ne i$, since $g_4\cdot x_j=q_1 x_j$, but $g_i^{-1}g_j\cdot x_j=x_{2j-i}$. 
Thus $g_i g_4\notin\{g_i\}_{i\in \mathbb{I}_4}$.

\item Let $t\in\I_2$: $g_1^{2t} g_4^2$ does not interchange $x_4,x_5$; hence it cannot be equal to $g_1,g_2,g_3$. Assume that $g_1^{2t} g_4^2=g_4$. As 
\begin{align*}
g_1^{2t} g_4^2\cdot x_1 &= q_1^2x_1, & 
g_1^{2t} g_4^2\cdot x_4 &= q_2^tx_4, &
g_4\cdot x_1&=q_1x_1, & 
g_4\cdot x_4&=-x_4,
\end{align*}
we have that $q_1=1$ and $q_2^t=-1$, a contradiction since $q_1^2q_2=1$. Thus $g_1^2 g_4^2, g_1^4 g_4^2 \notin \{g_i\}_{i\in \mathbb{I}_4}$.
\end{enumerate}

Therefore, in all cases, $g_r \notin \{g_1,g_2,g_3,g_4\}$. 
\end{proof}

\subsection{Computing Cleft Objects}\label{subsec:cleft-objects}
The second task of the strategy is the introduction of a suitable family of cleft objects of $\cH:=\toba(\HV)\#\Bbbk G$. To this end we define a family of $\kk G$-module algebras whose bosonizations with $\kk G$ give the desired cleft extensions.

According to the previous computations, we introduce the set $\cR_{\HV}$ of deformation parameters, which consists of the $6$-tuples $\bsl=(\lambda_k)_{k\in\I_6}\in\Bbbk^6$, subject to the following restrictions:
\begin{align}\label{eq:parameters}
\begin{aligned}
\lambda_1&=0 \text{ if either } \chi_{45}\neq\varepsilon \text{ or } g_4^2=1,\\
\lambda_2&=0 \text{ if either } \chi^2\neq\varepsilon \text{ or } g_1^2=1,\\
\lambda_3&=0 \text{ if } \chi^2\neq\varepsilon,\\
\lambda_4&=0 \text{ if } \operatorname{sgn}\chi_{12}\neq\varepsilon,\\
\lambda_5&=0 \text{ if either } \chi_{12}^2\neq\varepsilon \text{ or } g_1^2g_4^2=1,\\
\lambda_6&=0 \text{ if either } \chi^4\chi_{45}\neq\varepsilon \text{ or } g_1^4g_4^2=1.
\end{aligned}
\end{align}
The parameter $\lambda_k$ corresponds to the stratum $\cG_k$; there is no
parameter for $\cG_0$, see Remark \ref{rem:parameters}.

\begin{remark}\label{rem:chars-HV}
Notice that $\chi_{12}^2=\chi^2\chi_{45}$. By direct computation,
\begin{itemize}[leftmargin=*]
\item $\chi_{45}=\varepsilon$, respectively $\chi^2=\varepsilon$, $\chi_{12}^2=\varepsilon$, $\chi^4\chi_{45}=\varepsilon$, if and only if $q_2=1$;
\item $\operatorname{sgn}\chi_{12}=\varepsilon$ if and only if $q_1=-1$.
\end{itemize}
\end{remark}

\begin{remark}\label{rem:parameters}
Following the strategy in \cite{A+,AG-tour}, we need to compute appropriate Hopf-Galois objects in order to obtain the liftings as cocycle deformations. These Hopf-Galois objects are obtained by deforming each defining relation $r$ of the Nichols algebra by a scalar, one for each simple summand of the Yetter-Drinfeld submodule of each stratum. The relation becomes essentially $r=\lambda_r$, so the scalar $\lambda_r$ is forced to be zero if the character associated to the action of $G$ on $r$ is not trivial. This explains the first condition on each $\lambda_k$ in \eqref{eq:parameters} and the absence of $\lambda_0$ for $\cG_0$. Indeed, for $r\in\cG_0$, $g_r=g_4^2$. As  $g_2\cdot x_4^2=\omega^2x_5^2$, the character is not trivial, which forces $\lambda_0=0$.

Next, the associated lifting involves a relation of the type $\widehat{r}=\lambda_r(1-g_r)$, where $\widehat{r}$ is a deformed version of $r$. Hence we can normalize the scalar $\lambda_r$ to be zero when $g_r=1$, which explains the second condition on each $\lambda_k$ in \eqref{eq:parameters}. Notice that there is no second condition for $\lambda_3$ and $\lambda_4$ as $g_r\ne 1$.
\end{remark}

Let $\bsl\in\cR_{\HV}$. We label the generators of $T(\HV)$ by $(y_i)_{i\in\I_5}$
but still use the notation $s$, $r_i$, $P_i$, $w_i$, $u$, $y_{ij}$, $y_{ij4}$ for the corresponding elements written in terms of the $y_i$'s. We define recursively $\cE_0(\bsl):=T(\HV),$
\begin{align*}
\cE_1(\bsl)&:=\cE_0(\bsl)/\langle y_4^2,\ y_5^2\rangle, &   \cE_2(\bsl)&:=\cE_1(\bsl)/\langle s-\lambda_1\rangle,\\
 \cE_3(\bsl)&:=\cE_2(\bsl)/\langle y_i^2-\lambda_2 : i\in\I_3\rangle, & \cE_4(\bsl)&:=\cE_3(\bsl)/\langle r_i-\lambda_3 : i\in\I_{2,3}\rangle,\\
 \cE_5(\bsl)&:=\cE_4(\bsl)/\langle P_i-\lambda_4 : i\in\I_3\rangle, & \cE_6(\bsl)&:=\cE_5(\bsl)/\langle w_i^2-\lambda_4w_i-\lambda_5 : i\in\I_3\rangle.
\end{align*}
Each $\cE_{k}(\bsl)$ is a $\Bbbk G$-module algebra since the ideal is stable under the $G$-action by \eqref{eq:parameters}. Thus we can introduce 
\begin{align*}
\cA_k(\bsl)&:=\cE_k(\bsl) \# \Bbbk G, & \cH_k&:=\toba_k \# \Bbbk G.
\end{align*}

\begin{lemma}\label{lem:cleft-Ek}
Let $k\in\I_{6}$. Then $\cE_k(\bsl)\neq 0$ and each $\cA_k(\bsl)$ is an $\cH_k$-cleft object. There exists an $\cH_k$-colinear section $\gamma_k \colon \cH_k \to \cA_k$ which restricts to an
algebra map $(\gamma_k) _{|\Bbbk G} \in \Alg (\Bbbk G, \cA_k)$.
\end{lemma}

\begin{proof}
Fix $\bsl\in\cR_{\HV}$; to ease the notation we write $\cE_k=\cE_k(\bsl)$,
$\cA_k=\cA_k(\bsl)$. We proceed recursively on $k$. All the steps follow the
same pattern, which we describe first; then we give the specific
computations for each $k$.

\smallbreak
\noindent\textit{The general pattern.} Assume that $\cA_{k-1}$ is an
$\cH_{k-1}$-cleft object, with a section $\gamma_{k-1}$ as in the statement.
Let $r$ be one of the relations in $\cG_{k-1}$, $t$ the \emph{same} relation but written in terms of $y_i$'s, $g_r$ the $G$-degree of $r$ and $\lambda=\lambda_{k-1}$, with $\lambda_0=0$.
\begin{enumerate}[leftmargin=*,label=\rm{(\alph*)}]
\item\label{item:pattern-a} \emph{One generator.} We show that the ideal of $\cA_{k-1}$ defining
$\cE_k$ is generated by $t-\lambda$. Then
$\cA_k\simeq\cA_{k-1}/\langle t-\lambda\rangle$ by
\cite[Proposition 5.8]{A+}.

\item\label{item:pattern-b} \emph{The subalgebra $Y$.} Let $Y'$ be the subalgebra of $\cH_{k-1}$
generated by $r$; it is a left coideal subalgebra, since
$\Delta(r)=r\ot1+g_r\ot r$. As in \cite[Lemma 5.3]{AnSa}, $Y:=\Ss(Y')$ is a right coideal subalgebra. As $g_r\cdot r=r$ and $\Ss(r)=-g_r^{-1}r$, $Y$ is the subalgebra generated by $rg_r^{-1}$, and
\begin{align*}
\Delta(rg_r^{-1})=rg_r^{-1}\ot g_r^{-1}+1\ot rg_r^{-1}.
\end{align*}
Notice that $r\in\cP(\toba_{k-1})_{g_r}$ is non-zero since the defining set $\cG$ is minimal by Theorem \ref{thm:presentation}. Then $Y$ is a polynomial algebra in the variable $rg_r^{-1}$, see \cite[(16)]{AG-tour}.
Finally, $\langle Y^+\rangle=\langle rg_r^{-1}\rangle=\langle r\rangle$, and
the ideal generated by $r$ in $\cH_{k-1}$ contains its $G$-conjugates, which
span $\Bbbk\cG_{k-1}$. Hence
$\cH_{k-1}/\langle Y^+\rangle=\cH_{k-1}/\langle\cG_{k-1}\rangle\simeq\cH_k$.

\item\label{item:pattern-c} \emph{The map $\phi$.} As $Y$ is a polynomial algebra, there is a
unique algebra map $\phi\colon Y\to\cA_{k-1}$ such that
\begin{align*}
\phi(rg_r^{-1})=(t-\lambda)g_r^{-1}.
\end{align*}
The right coaction of $\cA_{k-1}$ satisfies $\delta(y_i)=y_i\ot1+g_i\ot x_i$,
see \cite[(18)]{AG-tour}. If $t$ satisfies
\begin{align}\label{eq:delta-t}
\delta(t)=t\ot1+g_r\ot r,
\end{align}
then $\delta\big((t-\lambda)g_r^{-1}\big)=(t-\lambda)g_r^{-1}\ot g_r^{-1}
+1\ot rg_r^{-1}=(\phi\ot\id)\Delta(rg_r^{-1})$, so $\phi$ is
$\cH_{k-1}$-colinear.

\item \emph{Conclusion.} By \ref{item:pattern-a}--\ref{item:pattern-c},
$\cA_{k-1}/\langle\phi(Y^+)\rangle=\cA_{k-1}/\langle t-\lambda\rangle\simeq\cA_k$.
If $\cE_k\neq0$, then $\cA_k\neq0$, so $\cA_k$ is an $\cH_k$-cleft object
by  \cite[Theorem 8]{Gu}. The claim about the section $\gamma_k$
follows from \cite[Proposition 5.8]{A+}.
\end{enumerate}
Hence, for each $k$ we need to check \ref{item:pattern-a}, equation \eqref{eq:delta-t}, and $\cE_k\neq0$.
Now we check the first two statements case by case.

\smallbreak
\begin{description}[leftmargin=*]
\item[$k=1$] Here $\lambda_0=0$, so $\cE_1=\toba_1$, $\cA_1=\cH_1$ and we take $\gamma_1=\id_{\cH_1}$.

\smallbreak

\item[$k=2$] Here, $r=s=x_4x_5+x_5x_4$, $t=y_4y_5+y_5y_4$, $g_r=g_4^2$, so \ref{item:pattern-a} holds as $\cG_1$ has a single element, and \eqref{eq:delta-t} holds since $s$ is primitive in $T(\HV)$.

\smallbreak

\item[$k=3$] Here, $r=x_1^2$, $t=y_1^2$, $g_r=g_1^2$. Since $\chi(\epsilon)=1$ and $\epsilon\cdot1=2$, $\epsilon\cdot2=3$,
\begin{align*}
\epsilon\,(y_1^2-\lambda_2)\,\epsilon^{-1}&=y_2^2-\lambda_2, &
\epsilon^2(y_1^2-\lambda_2)\,\epsilon^{-2}&=y_3^2-\lambda_2,
\end{align*}
so $\langle y_i^2-\lambda_2: i\in\I_3\rangle=\langle y_1^2-\lambda_2\rangle$, and \ref{item:pattern-a} follows.
Finally, \eqref{eq:delta-t} holds since $x_1^2$ is primitive in $T(\HV)$.

\smallbreak

\item[$k=4$] Here, $r=r_2$, $t=y_1y_2+y_3y_1+y_2y_3$, $g_r=g_1g_2$. For \ref{item:pattern-a}, 
\begin{align*}
g\,(r_2-\lambda_3)\,g^{-1}=\chi^2(g)r_3-\lambda_3\overset{\eqref{eq:parameters}}{=}\chi^2(g)(r_3-\lambda_3).
\end{align*}
Again, \eqref{eq:delta-t} holds since $r_2$ is primitive in $T(\HV)$.

\smallbreak

\item[$k=5$] Here, $r=P_1$, $t=y_{14}+q_1y_{15}$, $g_r=g_1g_4$. For \ref{item:pattern-a}, we use that $\epsilon\cdot P_i=P_{i+1}$ by Lemma \ref{lem:chi12}, so $\epsilon\,(P_i-\lambda_4)\,\epsilon^{-1}=P_{i+1}-\lambda_4$. For \eqref{eq:delta-t}, we use that $P_1$ is primitive in $T(\HV)$.

\smallbreak

\item[$k=6$] Here, $r=x_{14}^2$, $t=y_{14}^2-\lambda_4y_{14}$, $g_r=g_1^2g_4^2$. Hence \ref{item:pattern-a} follows since $\epsilon\cdot w_i=w_{i+1}$. Finally, for \eqref{eq:delta-t} we check that, in $\cA_4$,
\begin{align*}
\delta(y_{14}^2)=y_{14}^2\ot 1+P_1g_{14}\ot x_{14}+P_1y_1g_4\ot (x_4-q_1x_5)+g_{14}^2\ot x_{14}^2,
\end{align*}
so the coaction satisfies in $\cA_5$,
\begin{align*}
\delta(y_{14}^2)=y_{14}^2\ot 1+\lambda_4g_{14} \,  1\ot x_{14}+\lambda_4 \, y_1g_4\ot (x_4-q_1x_5)+g_{14}^2\ot x_{14}^2.
\end{align*}
Hence, $\delta(t)=t\ot1+g_r\ot w_1^2$.

\end{description}

\smallbreak
\noindent\textit{Non-vanishing.} By construction there is a chain of
surjective algebra maps
\begin{align*}
\cE_1\twoheadrightarrow\cE_2\twoheadrightarrow\cdots\twoheadrightarrow\cE_6.
\end{align*}
Hence $\cE_6\neq0$ implies $\cE_k\neq0$ for all $k\in\I_6$.

To see that $\cE_6\neq0$, notice that $\cE_6=\toba_6\neq0$ if $\bsl=0$. Hence we may assume $\bsl\ne 0$, in which case $q_2=1$,
so $q_1=\pm1$; moreover, $\lambda_4=0$ when $q_1=1$. We compute with GAP \cite{GAP}, using the package GBNP, a non-commutative Gröbner basis $J$ of the ideal defining $\cE_6$, with coefficients in $\mathbb Q(\omega)(\lambda_1,\dots,\lambda_5)$ for $q_1=-1$ and $q_1=1$ (with $\lambda_4=0$). In both cases:
\begin{itemize}[leftmargin=*]
\item all the elements of $J$ are monic and have coefficients in
$\mathbb Q(\omega)[\lambda_1,\dots,\lambda_5]$, so the computation remains
valid after any specialization of the parameters;
\item no element of $J$ is constant, so $1$ is in normal form.
\end{itemize}
Hence $1$ does not belong to the ideal defining $\cE_6$, that is,
$\cE_6\neq0$, for all $\bsl\in\cR_{\HV}$.
\end{proof}

Let $u_y:=y_{124}y_{134}+y_{134}y_{124}$ be the element $u$ written in the $y_i$'s. The element $u$ is primitive in $\toba_6$ but not
in $T(\HV)$. Hence $u_y$ does not satisfy \eqref{eq:delta-t} in $\cA_6$, and we need a correction term, as for the
stratum $\cG_5$. The origin of the correction is that $\Delta(x_{1j4})$ contains terms whose left
factor has degree $2$; in $\cA_6$ these left factors are subject to the deformed
relations, namely the Fomin-Kirillov relations, which equal $\lambda_3$ instead of $0$,
and the relations $P_i$, which equal $\lambda_4$ instead of $0$, so the mixed terms of
$\delta(u_y)$ contain contributions proportional to $\lambda_3$ and to $\lambda_4$.
We look for a correction in the span of the elements $y_{1j4}y_k$, $y_ky_{1j4}$,
$j\in\I_{2,3}$, $k\in\I_{1}\cup\I_{4,5}$; since $\cA_6^{\co\cH_6}=\Bbbk$, the correction is
unique up to an additive constant, namely
\begin{align}\label{eq:u-tilde-def}
\begin{aligned}
\tilde u &:= u_y-\frac{\lambda_3}{1-\omega}\big(y_{124}(y_4+q_1y_5)+(y_4+q_1y_5)y_{124}\big)
\\
& \qquad -\frac{\lambda_3}{1-\omega^2}\big(y_{134}(y_4+q_1y_5)+(y_4+q_1y_5)y_{134}\big)
\\
& \qquad -2\omega\,\lambda_4\big(y_{124}\,y_1+y_1\,y_{124}\big).
\end{aligned}
\end{align}
The element $\tilde u$ satisfies
\begin{align}\label{eq:rho-u-tilde}
\delta(\tilde u)=\tilde u\ot1+g_1^4g_4^2 \ot u \quad\text{in }\cA_6 \ot\cH_6 .
\end{align}
We check it with GAP \cite{GAP},  as in \cite[\S 4.8]{AG-tour}.

\begin{definition}\label{def:E-lambda}
Let $\bsl\in\cR_{\HV}$. We define
\begin{align*}
\cE(\bsl)&:=\cE_7(\bsl):=\cE_6(\bsl)/\langle\tilde u-\lambda_6\rangle, &
\cA(\bsl)&:=\cE(\bsl)\#\Bbbk G .
\end{align*}
\end{definition}

Let $\chi_u:=\chi^4\chi_{45}$, so that $h\cdot u=\chi_u(h)u$ in $\toba_6$ for all $h\in G$, see \S \ref{subsec:strata}.
As $\cA_6$ is an $\cH_6$-cleft object by Lemma \ref{lem:cleft-Ek}, $\cA_6^{\co\cH_6}=\Bbbk$. Hence \eqref{eq:rho-u-tilde} implies that $\tilde u=\gamma_6(u)$ up to a constant, which can be absorbed in $\lambda_6$.

Notice that the action of $G$ on $\tilde u$ is given by $h\cdot\tilde u=\chi_u(h)\tilde u$ for all $h\in G$, since either $\lambda_3=0$ or else $\chi^2=\varepsilon$.
Therefore $\cE(\bsl)$ is a $\Bbbk G$-module algebra, and $\cA(\bsl)=\cE(\bsl)\#\Bbbk G$ is well-defined.

\begin{remark}\label{rem:degree-principle}
The ideal $\cJ(\HV)$ is $\N_0^2$-graded and generated by $\cG$, so its
component of degree $d\in\N_0^2$ is spanned by the elements $arb$ with
$r\in\cG$ and $\deg a+\deg r+\deg b=d$; in particular only the $r\in\cG$ with
$\deg r\le d$ contribute. As $u$ is the only element of
$\cG\setminus\cup_{j=0}^5\cG_j$ and $\deg u=(4,2)$, the projection
$\toba_6\twoheadrightarrow\toba(\HV)$ is an isomorphism in each degree
$d\not\ge(4,2)$. Hence every relation of $\toba(\HV)$ of such a degree also
holds in $\toba_6$.
\end{remark}

\begin{lemma}\label{lem:u-normal}
In $\toba_6$, $(\ad_c x_i)(u)=0$  for all $i\in\I_5$.
\end{lemma}

\begin{proof}
By Remark \ref{rem:degree-principle} we can use relations of small degree in Lemma \ref{lem:first-presentation} and its proof. First, 
$(\ad_c x_i)(x_{1j4})=0$ for all $i\in\I_3$, $j\in\I_{2,3}$ by \eqref{eq:aux2}, so $(\ad_c x_i)(u)=0$ for all $i\in\I_3$.

Next we claim that $(\ad_c x_4)(u)=0$. If so, we are done, since as $G$ acts on $\toba_6$ by automorphisms of braided Hopf algebras, \begin{align*}
0 &= g_1\cdot(\ad_c x_4)(u)=(\ad_c\,g_1\cdot x_4)(g_1\cdot u) =\chi_u(g_1)(\ad_c x_5)(u).
\end{align*}
Using again the relations of small degree in Lemma \ref{lem:first-presentation}:
\begin{align}\label{eq:adx4-x124}
\begin{aligned}
(\ad_c x_4)(x_{124})&
=x_4x_{124}+q_1^2(x_1x_{24}-\omega q_1q_2x_{34}x_1)x_4
\\
&=x_4x_{124}
-\omega q_1^2x_1x_5x_{24}
-\omega q_1x_{34}(x_{14}+x_5x_1)
\\
&=(1-\omega)x_4x_{124}+\omega q_1 (x_{14}x_{24}-x_{34}x_{14}).
\end{aligned}\end{align}
Analogously we get:
\begin{align}\label{eq:adx4-x134}
(\ad_c x_4)(x_{134})&=(1-\omega^2)\,x_4x_{134}+\omega^2q_1\big(x_{14}x_{34}-x_{24}x_{14}\big).
\end{align}
From \eqref{eq:adx4-x124} and \eqref{eq:adx4-x134} we also get:
\begin{align}\label{eq:x4-x1j4}
\begin{aligned}
q_1^2x_{1j4}x_4&=(\ad_c x_4)x_{1j4}-x_4x_{1j4}
\\
&=-\omega^{j-1}x_4x_{1j4}+\omega^{j-1}q_1\big(x_{14}x_{j4}-x_{(2j-1)4}x_{14}\big).
\end{aligned}
\end{align}

Let $Z\subset\toba_6$ be the subspace spanned by the products $x_{a4}x_{b4}$, $a,b\in\I_3$. From the formulas we see that the computation of $(\ad_c x_4)u$ involves relations between the elements of $Z$ and $x_{1j4}$. Let $\sigma$ be the linear map on $Z$ given by
$\sigma(x_{a4}x_{b4})=x_{(a+1)4}x_{(b+1)4}$, with indices modulo $3$. By \eqref{eq:aux1}, $x_{1j4}x_{h4}=-\omega^{j-1}q_1q_2\,x_{(h+j-1)4}x_{1j4}$; applying it twice and using $q_1^2q_2=1$,
\begin{align}\label{eq:x1j4-Z}
x_{124}\,L&=\omega^2q_1^{-2}\,\sigma(L)\,x_{124}, &
x_{134}\,L&=\omega\,q_1^{-2}\,\sigma^2(L)\,x_{134}, & L&\in Z.
\end{align}
Using that $\ad_c x_4$ is a skew-derivation, \eqref{eq:x1j4-Z} and \eqref{eq:x4-x1j4},
\begin{align*}
(\ad_c x_4)u &= 
(1-\omega)x_4x_{124}x_{134}
+\omega q_1 (x_{14}x_{24}-x_{34}x_{14})x_{134}
\\ & \quad
-q_1^2(1-\omega^2)\,x_{124}x_4x_{134}
-\omega^2q_1^3x_{124}\big(x_{14}x_{34}-x_{24}x_{14}\big)
\\ & \quad
+(1-\omega^2)\,x_4x_{134}x_{124}
+\omega^2q_1\big(x_{14}x_{34}-x_{24}x_{14}\big)x_{124}
\\ & \quad
-(1-\omega)q_1^2x_{134}x_4x_{124}
-\omega q_1^3x_{134}(x_{14}x_{24}-x_{34}x_{14})
\\ &= 
(1-\omega)x_4x_{124}x_{134}
+\omega q_1 (x_{14}x_{24}-x_{34}x_{14})x_{134}
\\ & \quad
+(1-\omega^2)\omega x_4x_{124}x_{134}-(1-\omega^2)\omega q_1\big(x_{14}x_{24}-x_{34}x_{14}\big)x_{134}
\\ & \quad
-\omega q_1 \big(x_{24}x_{14}-x_{34}x_{24}\big)x_{124}
\\ & \quad
+(1-\omega^2)\,x_4x_{134}x_{124}
+\omega^2q_1\big(x_{14}x_{34}-x_{24}x_{14}\big)x_{124}
\\ & \quad
+(\omega^2-1)x_4x_{134}x_{124}+(1-\omega^2)q_1(x_{14}x_{34}-x_{24}x_{14})x_{124}
\\ & \quad
-\omega^2 q_1 (x_{34}x_{14}-x_{24}x_{34})x_{134}
\\ & = [q_1(x_{14}x_{24}-x_{34}x_{14})-\omega^2q_1(x_{34}x_{14}-x_{24}x_{34})]x_{134}
\\ &  \quad + [-\omega q_1 (x_{24}x_{14}-x_{34}x_{24})+q_1 (x_{14}x_{34}-x_{24}x_{14})]x_{124}
\\ &= q_1( x_{14}x_{24}+ \omega^2 x_{24}x_{34}+ \omega x_{34}x_{14})x_{134}
\\ & \quad + q_1 \omega^2(x_{24}x_{14}+ \omega x_{14}x_{34} + \omega^2 x_{34}x_{24})x_{124}= 0,
\end{align*}
which vanishes by the Fomin-Kirillov relations \eqref{eq:prelim8}, \eqref{eq:prelim9} of $\toba(V_{12})$. Hence $(\ad_c x_4)(u)=0$.
\end{proof}

\begin{lemma}\label{lem:cleft-E}
Let $\bsl\in\cR_{\HV}$, $\cH:=\cH_7=\toba(\HV)\#\Bbbk G$. Then $\cA(\bsl)$ is an $\cH$-cleft object. 
There exists an $\cH$-colinear section $\gamma\colon\cH\to\cA(\bsl)$ which restricts to an algebra map
$\gamma_{|\Bbbk G}\in\Alg(\Bbbk G,\cA(\bsl))$.
\end{lemma}

\begin{proof}
If $q_2\neq1$, then $\bsl=0$ by \eqref{eq:parameters}, so $\cE(\bsl)=\toba(\HV)$
and $\cA(\bsl)=\cH$, which is an $\cH$-cleft object with section $\id_{\cH}$.

From now on we assume $q_2=1$. Then $q_1^2=1$ and $\chi_u=\chi^4\chi_{45}=\varepsilon$.
Set $g_u:=g_1^4g_4^2$. It is central in $G$, since $g_1^2$ and $g_4$ are
central, and it acts trivially on $\HV$: $g_1^2$ acts on $V_1$ by $1$ and on $V_2$
by $q_2=1$, while $g_4^2$ acts on $V_1$ by $q_1^2=1$ and on $V_2$ by $1$. Hence
$g_u$ acts trivially on $T(\HV)$, $\toba_6$ and $\cE_6$, and
\begin{align}\label{eq:gu-commutes}
g_u\,e\,g_u^{-1}&=e, & e&\in\cE_6\cup\toba_6 .
\end{align}
We write $\cE_6=\cE_6(\bsl)$, $\cA_6=\cA_6(\bsl)$, and we identify
$\Bbbk G$ with its image in $\cA_6$ under the section of
\cite[Proposition 5.8 (b)]{A+}.

We apply \cite[Theorem 4]{Gu} to
$L=\cH_6$, $K=\cH_7$, the canonical projection
$\pi\colon\cH_6\twoheadrightarrow\cH_7$ and $A=\cA_6$. Its hypotheses hold:
\begin{itemize}[leftmargin=*]
\item $\cH_6$ is left and right $\cH_7$-coflat by \cite[Corollary 3.7]{A+};
\item $\cA_6$ is an $\cH_6$-cleft object by Lemma \ref{lem:cleft-Ek}, hence an
$\cH_6$-Galois object by \cite[Remarks 2.2 (1)]{A+};
\item $\Bbbk G\subset\cH_6$ is mapped isomorphically onto the coradical
$\Bbbk G$ of $\cH_7$, so the correspondence restricts to cleft objects.
\end{itemize}
It remains to compute $X={}^{\co\cH_7}\cH_6$ and to find an algebra map
$\phi\colon X\to\cA_6$ which is $\cH_6$-colinear and $\cH_6$-linear.

\smallbreak
Recall that $\cG_6=\{u\}$, with $u\in\cP(\toba_6)$ non-zero, and that $\Bbbk u$ is a Yetter-Drinfeld
submodule, since $h\cdot u=\chi_u(h)u=u$ for all $h\in G$. In $\cH_6$ we have
$\Delta(u)=u\ot1+g_u\ot u$, so $\Ss(u)=-g_u^{-1}u=-ug_u^{-1}$ by
\eqref{eq:gu-commutes}. Let $Y:=\Bbbk\langle\Ss(u)\rangle$. Then $Y$ is a right coideal subalgebra, and is the polynomial algebra in one variable $ug_u^{-1}$, by \cite[Lemma 5.13]{A+}. In addition, $\cH_6Y^+\cH_6=\langle u\rangle$, so $\cH_6/\cH_6Y^+\cH_6\simeq\cH_7$. 

We claim that $X=Y$. By \cite[Remark 5.5]{A+}, it is enough to check that
$x_i\Ss(u)-\Ss(u)x_i\in Y$ for all $i\in\I_5$. Using \eqref{eq:gu-commutes} and $g_i\cdot u=u$,
\begin{align*}
x_i\Ss(u)-\Ss(u)x_i &=-x_ig_u^{-1}u+g_u^{-1}ux_i
=-g_u^{-1}\big(x_iu-ux_i\big)
\\
&=-g_u^{-1}(\ad_c x_i)(u)=0
\end{align*}
by Lemma \ref{lem:u-normal}. Hence $X=Y=\Bbbk[ug_u^{-1}]$.

\smallbreak
Now we check that the map $\phi$ is $\cH_6$-colinear. As $X$ is a polynomial algebra, there is a unique algebra map $\phi\colon X\to\cA_6$ such
that
\begin{align*}
\phi(ug_u^{-1})=(\tilde u-\lambda_6)\,g_u^{-1}.
\end{align*}
Let $\delta\colon\cA_6\to\cA_6\ot\cH_6$ be the right coaction. By
\eqref{eq:rho-u-tilde}, $\delta(\tilde u)=\tilde u\ot1+g_u\ot u$. Hence
\begin{align*}
\delta\big((\tilde u-\lambda_6)g_u^{-1}\big)
&=\big((\tilde u-\lambda_6)\ot1+g_u\ot u\big)\big(g_u^{-1}\ot g_u^{-1}\big)\\
&=(\tilde u-\lambda_6)g_u^{-1}\ot g_u^{-1}+1\ot ug_u^{-1}
=(\phi\ot\id)\Delta(ug_u^{-1}).
\end{align*}
As $\delta\phi$ and $(\phi\ot\id)\Delta$ are algebra maps, $\phi$ is $\cH_6$-colinear.

\smallbreak
Finally we check that $\phi$ is $\cH_6$-linear. By \cite[\S 3]{A+}, $\cH_6$
acts on $X$ by the right adjoint action $\ad_r(h)(b)=\Ss(h_{(1)})\,b\,h_{(2)}$,
and on $\cA_6$ by the Miyashita-Ulbrich action \eqref{eq:M-U-action}, which by
\cite[Proposition 5.8 (a)]{A+} is
\begin{align*}
a\leftharpoonup h=\Ss(h_{(1)})\,a\,h_{(2)}, \qquad a\in\cA_6,\ h\in\cH_6,
\end{align*}
where we identify $h$ with its image in $\cA_6$ ($x_i\mapsto y_i$). Both
actions make $X$, respectively $\cA_6$, a right $\cH_6$-module algebra.
Hence, as in the proof of \cite[Remark 5.5]{A+}, it is enough to check that
$\phi(b\leftharpoonup h)=\phi(b)\leftharpoonup h$ for $b=ug_u^{-1}$ and $h$ in
the generating set $G\cup\{x_i\}_{i\in\I_5}$ of $\cH_6$:
\begin{itemize}[leftmargin=*]
\item \emph{$h\in G$.} Both actions are $b\mapsto h^{-1}bh$. As $g_u$ is
central, $h^{-1}ug_u^{-1}h=(h^{-1}\cdot u)\,g_u^{-1}=ug_u^{-1}$, and by \eqref{eq:rho-u-tilde},
\begin{align*}
h^{-1}(\tilde u-\lambda_6)g_u^{-1}h=(h^{-1}\cdot\tilde u-\lambda_6)\,g_u^{-1}
=(\tilde u-\lambda_6)\,g_u^{-1}.
\end{align*}
\item \emph{$h=x_i$, $i\in\I_5$.} As $\Ss(x_i)=-g_i^{-1}x_i$ and
$\Ss(g_i)=g_i^{-1}$, we have $b\leftharpoonup x_i=-g_i^{-1}(y_ib-by_i)$ on
$\cA_6$ and $\ad_r(x_i)(b)=-g_i^{-1}(x_ib-bx_i)$ on $X$. By
\eqref{eq:gu-commutes},
\begin{align*}
\ad_r(x_i)(ug_u^{-1})&=-g_i^{-1}\big(x_iu-ux_i\big)g_u^{-1}=-g_i^{-1}(\ad_c x_i)(u)\,g_u^{-1}=0,\\
\phi(ug_u^{-1})\leftharpoonup x_i&=-g_i^{-1}\big(y_i\tilde u-\tilde uy_i\big)g_u^{-1}
=-g_i^{-1}\mu_i\,g_u^{-1},
\end{align*}
where $\mu_i:=y_i\tilde u-\tilde uy_i\in\cE_6$; here the terms with
$\lambda_6$ cancel. Thus we have to show that $\mu_i=0$.
In $\cE_6\underline{\ot}\toba_6$,
\begin{align*}
\rho(\mu_i)&=(y_i\ot1+1\ot x_i)(\tilde u\ot1+1\ot u)-(\tilde u\ot1+1\ot u)(y_i\ot1+1\ot x_i)
\\
&=\mu_i\ot1.
\end{align*}
Hence, $\mu_i\in\Bbbk$.
Let $h\in G$. As $h\cdot y_i=\chi_i(h)y_{h\cdot i}$
and $h\cdot\tilde u=\tilde u$, we have $h\cdot\mu_i=\chi_i(h)\,\mu_{h\cdot i}$.
As $\mu_i$ is a constant, $h\cdot\mu_i=\mu_i$. Thus
\begin{align*}
\mu_i=\chi_i(h)\,\mu_{h\cdot i}\qquad\text{for all }h\in G,\ i\in\I_5 .
\end{align*}
Taking $i=1$ and $h=g$, which fixes $1$, we get $\mu_1=\chi(g)\mu_1=-\mu_1$,
so $\mu_1=0$. Taking $h=\epsilon,\epsilon^2$, as $\chi(\epsilon)=1$, we get
$\mu_2=\mu_3=\mu_1=0$. Taking $i=4$ and $h=\epsilon$, which fixes $4$, we get
$\mu_4=\chi_4(\epsilon)\mu_4=\omega\mu_4$, so $\mu_4=0$. Similarly
$\mu_5=\omega^2\mu_5$, so $\mu_5=0$.
\end{itemize}

\smallbreak

Hence, by \cite[Theorem 4]{Gu}, $\cA_6/\cA_6\phi(X^+)$ is an $\cH_7$-cleft object. As in
\cite[Remark 5.6 (b)]{A+}, we get
\begin{align*}
\cA_6/\langle\tilde u-\lambda_6\rangle & \simeq
\big(\cE_6/\langle\tilde u-\lambda_6\rangle\big)\#\Bbbk G=\cA(\bsl).
\end{align*}
Hence $\cA(\bsl)$ is an $\cH$-cleft object. The existence of the section
$\gamma$ follows from \cite[Proposition 5.8 (b)]{A+}.
\end{proof}

\begin{remark}
$\cE(\bsl)\neq0$, since a cleft object is non-zero. This is
consistent with a computation in GAP showing that
$\dim\cE(\bsl)=2304=\dim\toba(\HV)$.
\end{remark}

\subsection{Computing the liftings}\label{subsec:liftings}

\subsubsection{Notation}
Let $\cT:=T(\HV)\#\Bbbk G$. We label the generators of $\cT$ coming from
$\HV$ by $(a_i)_{i\in\I_5}$, so that
\begin{align*}
\Delta(a_i)&=a_i\ot1+g_i\ot a_i, & ha_ih^{-1}&=h\cdot a_i=\chi_i(h)\,a_{h\cdot i},
& i&\in\I_5,\ h\in G.
\end{align*}
As in \S\ref{subsec:cleft-objects}, for each element of $T(\HV)$ defined by a
formula in the $x_i$'s we use the same subscripts, with $a$ instead of $x$,
for the element of $\cT$ given by the same formula in the $a_i$'s.

Here we denote by $r_{(k)}$ the corresponding element $r$'' $\to$ ``the element $r$ chosen in the stratum $\cG_k$ in the proof of Lemma \ref{lem:cleft-Ek}; we denote accordingly by 
$t_{(k)}$ and $g_{(k)}$ 
the corresponding $t$ and $g_r$. 
Set $\lambda_0:=0$. By
\cite[Proposition 5.8]{A+} and Lemmas \ref{lem:cleft-Ek} and
\ref{lem:cleft-E}, $t_{(k)}=\gamma_k(r_{(k)})$ up to an additive constant,
$k\in\I_{0,6}$. Hence we may assume $\gamma_k(r_{(k)})=t_{(k)}$; any other choice differs by a constant, which only shifts the
parameter $\lambda_k$.

By \cite[\S 2.3]{A+}, there exists a unique Hopf algebra $\cL_k(\bsl)$ (up to isomorphism)
such that $\cA_k(\bsl)$ is an $(\cL_k(\bsl),\cH_k)$-biGalois object, which we will describe in Lemma \ref{lem:biGalois}.

We denote by $\delta_k\colon\cA_k(\bsl)\to \cL_k(\bsl)\ot\cA_k(\bsl)$ its left coaction. As $\cL_k(\bsl)$ is a quotient of $\cT$ \cite[Proposition 4.13]{A+}, $\delta_k$ is induced by the comultiplication of $\cT$, see \cite[(19)]{AG-tour}:
\begin{align}\label{eq:delta-left}
\delta_k(y_i)&=a_i\ot1+g_i\ot y_i, & \delta_k(h)&=h\ot h, & i&\in\I_5,\ h\in G.
\end{align}

\subsubsection{The Hopf algebras $\cL_k(\bsl)$}
Let $\bsl\in\cR_{\HV}$. We define recursively a chain of Hopf algebra
quotients of $\cT$
\begin{align*}
\cT=\cL_0\twoheadrightarrow\cL_1\twoheadrightarrow\cL_2(\bsl)
\twoheadrightarrow\cdots\twoheadrightarrow\cL_7(\bsl)=:\cL(\bsl)
\end{align*}
as follows. First,
\begin{align*}
\cL_1&:=\cL_0/\langle a_4^2\rangle, \\
\cL_2(\bsl)&:=\cL_1/\langle s-\lambda_1(1-g_4^2)\rangle,\\
\cL_3(\bsl)&:=\cL_2(\bsl)/\langle a_1^2-\lambda_2(1-g_1^2)\rangle,\\
\cL_4(\bsl)&:=\cL_3(\bsl)/\langle r_2-\lambda_3(1-g_1g_2)\rangle,\\
\cL_5(\bsl)&:=\cL_4(\bsl)/\langle P_1-\lambda_4(1-g_1g_4)\rangle .
\end{align*}
Next, for $k=5,6$ let $\hat a_k\in\cL_k(\bsl)$ be the element determined by
\begin{align}\label{eq:hat-a}
\hat a_k\ot1=\delta_k\big(t_{(k)}\big)-g_{(k)}\ot t_{(k)},
\end{align}
which exists by Lemma \ref{lem:biGalois} below and \cite[Proposition 5.10]{A+};
explicitly, $t_{(5)}=w_1^2-\lambda_4w_1$ and $t_{(6)}=\tilde u$, see \eqref{eq:u-tilde-def}.
Then
\begin{align*}
\cL_6(\bsl)&:=\cL_5(\bsl)/\langle\hat a_5-\lambda_5(1-g_1^2g_4^2)\rangle, &
\cL(\bsl)&:=\cL_6(\bsl)/\langle\hat a_6-\lambda_6(1-g_1^4g_4^2)\rangle .
\end{align*}

\begin{remark}\label{rem:L-one-generator}
Each ideal above is generated by a single element, but it contains the
deformations of all the elements of the corresponding stratum. Indeed, in a
Hopf algebra quotient of $\cT$ we have:
\begin{itemize}[leftmargin=*]
\item $g\,a_4^2\,g^{-1}=a_5^2$, so $a_5^2=0$ in $\cL_1$. Notice that
$\cL_1=\cH_1$.
\item $\epsilon^{i-1}\big(a_1^2-\lambda_2(1-g_1^2)\big)\epsilon^{1-i}
=a_i^2-\lambda_2(1-g_i^2)$, $i\in\I_3$, since $\chi(\epsilon)=1$ and
$g_i^2=g_1^2$ is central.
\item $g\,\big(r_2-\lambda_3(1-g_1g_2)\big)\,g^{-1}=r_3-\lambda_3(1-g_1g_3)$,
since $\chi^2(g)=1$ and $gg_1g_2g^{-1}=g_1g_3$.
\item $\epsilon^{i-1}\big(P_1-\lambda_4(1-g_1g_4)\big)\epsilon^{1-i}
=P_i-\lambda_4(1-g_ig_4)$, $i\in\I_3$, by Lemma \ref{lem:chi12}.
\item Similarly, conjugating $\hat a_5$ by $\epsilon$ and $\epsilon^2$ gives the
elements \eqref{eq:hat-a} attached to $w_2^2$ and $w_3^2$, since $\delta_5$ is
$G$-linear and $\epsilon\cdot w_i=w_{i+1}$.
\end{itemize}
\end{remark}

\begin{lemma}\label{lem:biGalois}
Let $\bsl\in\cR_{\HV}$ and $k\in\I_{0,6}$. Then $\cA_k(\bsl)$ is an
$(\cL_k(\bsl),\cH_k)$-biGalois object; that is,
$\cL_k(\bsl)\simeq L(\cA_k(\bsl),\cH_k)$. Moreover, the
element
\begin{align*}
\hat a_k:=
\begin{cases}
r_{(k)}, & k\in\I_{0,4},\\
\text{the element in \eqref{eq:hat-a}}, & k=5,6,
\end{cases}
\end{align*}
is $(g_{(k)},1)$-primitive in $\cL_k(\bsl)$ and satisfies
\begin{align}\label{eq:delta-t-left}
\delta_k(t_{(k)})=\hat a_k\ot1+g_{(k)}\ot t_{(k)} .
\end{align}
\end{lemma}

\begin{proof}
We suppress $\bsl$ from the notation and proceed recursively on $k$.

\smallbreak
\noindent\emph{The case $k=1$.} As $\lambda_0=0$, $\cE_1=\toba_1$ and
$\cA_1=\cH_1$. Clearly $\cH_1$ is an $(\cH_1,\cH_1)$-biGalois object, with
$\delta_1=\Delta$, and $\cL_1=\cH_1$ by Remark \ref{rem:L-one-generator}.

\smallbreak
\noindent\emph{The inductive step.} Let $k\in\I_{6}$ and assume that
$\cA_k$ is an $(\cL_k,\cH_k)$-biGalois object, whose left coaction $\delta_k$
satisfies \eqref{eq:delta-left}. Write $r=r_{(k)}$, $t=t_{(k)}$,
$g_r=g_{(k)}$ and $\lambda=\lambda_k$.
\begin{enumerate}[leftmargin=*,label=\rm{(\roman*)}]
\item By \eqref{eq:delta-t} the element $t$
satisfies $\delta(t)=t\ot1+g_r\ot r$ for the right $\cH_k$-coaction $\delta$
of $\cA_k$. Hence, by \cite[Proposition 5.10]{A+}, there exists
$\hat a_k\in\cL_k$ such that \eqref{eq:delta-t-left} holds, and $\hat a_k$ is
$(g_r,1)$-primitive.
\begin{itemize}[leftmargin=*]
\item If $k\in\I_{0,4}$, then $r$ is $(g_r,1)$-primitive already in $\cT$,
since it is primitive in $T(\HV)$. As $\delta_k$ is induced by the
comultiplication of $\cT$, see \eqref{eq:delta-left}, we get
$\delta_k(r))=r\ot1+g_r\ot r$, so $\hat a_k=r$ explicitly.
\item If $k=5,6$, then $\hat a_k$ is the element \eqref{eq:hat-a}.
\end{itemize}

\item By \eqref{eq:delta-t-left} and
$\delta_k(1)=1\ot1$,
\begin{align*}
\delta_k(t-\lambda)
=\big(\hat a_k-\lambda(1-g_r)\big)\ot1+g_r\ot(t-\lambda).
\end{align*}

\item By Lemmas \ref{lem:cleft-Ek} and \ref{lem:cleft-E},
$\cA_{k+1}=\cA_k/\langle t-\lambda\rangle$. By (ii) and
\cite[Corollary 5.12]{A+},
$L(\cA_{k+1},\cH_{k+1})\simeq\cL_k/\langle\hat a_k-\lambda(1-g_r)\rangle=\cL_{k+1}$,
where for the last equality we use Remark \ref{rem:L-one-generator}. 
\end{enumerate}
Hence $\cA_{k+1}$ is an $(\cL_{k+1},\cH_{k+1})$-biGalois object, and its left coaction is induced by $\delta_k$, so it also satisfies
\eqref{eq:delta-left}.
\end{proof}

\begin{remark}\label{rem:hat-a5}
A direct computation using the left coaction \eqref{eq:delta-left} gives
\begin{align*}
\hat a_5=a_{14}^2-\lambda_4a_{14}-\lambda_1\lambda_2(1-g_1^2)g_4^2 .
\end{align*}
Thus the relation defining $\cL_6(\bsl)$ reads
\begin{align*}
a_{14}^2-\lambda_4a_{14}=\lambda_5(1-g_1^2g_4^2)+\lambda_1\lambda_2(1-g_1^2)g_4^2 .
\end{align*}
The new term $\lambda_1\lambda_2(1-g_1^2)g_4^2$ comes from the summand
$q_1x_1^2\ot (x_4-q_1x_5)^2$ of $\Delta(x_{14}^2)$.

The element $\hat a_6$ is hard to compute explicitly. Our attempts to compute it with GAP were not successful. This is analogous to what happened with the element $a_{124134}$ in \cite[(5.3)]{AnSa}.
\end{remark}

Now we are ready to prove the main result of this section, which gives all the liftings.

\begin{theorem}\label{thm:liftings}
Let $G$ be a finite group with a principal realization of $\HV$ as in
\S\ref{subsec:HVtres}, and let $\bsl\in\cR_{\HV}$. Then
\begin{enumerate}[leftmargin=*,label=\rm{(\alph*)}]
\item\label{item:liftings-1} $\cL(\bsl)\simeq L(\cA(\bsl),\toba(\HV)\#\Bbbk G)$;
\item\label{item:liftings-2} $\cL(\bsl)$ is a lifting of $\toba(\HV)$ over $\Bbbk G$;
\item\label{item:liftings-3} $\cL(\bsl)$ is a cocycle deformation of $\toba(\HV)\#\Bbbk G$.
\end{enumerate}
Conversely, if $L$ is a lifting of $\toba(\HV)$ over $\Bbbk G$, then there
exists $\bsl\in\cR_{\HV}$ such that $L\simeq\cL(\bsl)$.
\end{theorem}

\begin{proof}
\ref{item:liftings-1} This is Lemma \ref{lem:biGalois} for $k=7$, since $\cA_7(\bsl)=\cA(\bsl)$,
$\cL_7(\bsl)=\cL(\bsl)$ and $\cH_7=\toba(\HV)\#\Bbbk G$.

\smallbreak
\noindent \ref{item:liftings-2} By Lemma \ref{lem:cleft-E}, $\cA(\bsl)$ is an $\cH$-cleft object; moreover
it is a quotient of $\cT$, and its section restricts to an algebra map on
$\Bbbk G$. Hence $\operatorname{gr}\cL(\bsl)\simeq\cH$ by
\cite[Proposition 4.14 (c)]{A+}, that is, $\cL(\bsl)$ is a lifting of
$\toba(\HV)$.

\smallbreak

\noindent \ref{item:liftings-3} By \ref{item:liftings-1}, $\cA(\bsl)$ is an $(\cL(\bsl),\cH)$-biGalois object. Hence
$\cL(\bsl)$ is a cocycle deformation of $\cH$ by \cite[Theorem 3.9]{Schauenburg}.

\smallbreak

For the converse, let $L$ be a lifting of $\toba(\HV)$ over
$\Bbbk G$, and let $\varphi\colon\cT\twoheadrightarrow L$ be a lifting map as
in \cite[Proposition 2.4]{AV}. As
$\HV\#\Bbbk G\subseteq\sum_{i\in\I_5,\,h\in G}\Bbbk g_ih\wedge\Bbbk h$, the
first term of the coradical filtration of $L$ is
\begin{align}\label{eq:L1-coradical}
L_1=\varphi(\Bbbk G\oplus\HV\#\Bbbk G)=\Bbbk G+\sum_{i\in\I_5,\,h\in G}\Bbbk g_ih\wedge\Bbbk h .
\end{align}
In particular, if $e\in L$ is $(g,1)$-primitive for some $g\in G$ with
$g\neq g_i$ for all $i\in\I_5$, then $e\in\Bbbk(1-g)$.
We show recursively that $\varphi$ factors through $\cL_k(\bsl)$ for a
suitable $\bsl\in\cR_{\HV}$.

\smallbreak
\noindent\emph{Step 1: the strata $\cG_0,\dots,\cG_4$.} Let
$k\in\I_{0,4}$ and $r\in\cG_k$. As $r$ is $(g_r,1)$-primitive in $\cT$,
$\varphi(r)$ is $(g_r,1)$-primitive in $L$. By Lemma \ref{lem:gr-neq-gi},
$g_r\neq g_i$ for all $i$, so $\varphi(r)=\mu_r(1-g_r)$ for some
$\mu_r\in\Bbbk$. Let $h\in G$: we have that $h\cdot r=\psi(h)\,r'$ for some $\psi(h)\in\Bbbk^{\times}$ and $r'\in\cG_k$, see
\S\ref{subsec:strata}. Conjugating by $h$,
\begin{align*}
\mu_r(1-g_{r'})=h\,\varphi(r)\,h^{-1}=\varphi(h\cdot r)=\psi(h)\,\mu_{r'}(1-g_{r'}) .
\end{align*}
If $g_r\neq1$, then $1-g_{r'}\neq0$, so $\mu_r=\psi(h)\mu_{r'}$; if $g_r=1$ we
set $\mu_r=0$. As in Remark \ref{rem:parameters}, this gives:
\begin{itemize}[leftmargin=*]
\item For $r=x_4^2\in\cG_0$ and $h=\epsilon$, which fixes $4$:
$\mu_r=\chi_4(\epsilon)^2\mu_r=\omega^2\mu_r$, so $\mu_r=0$. Similarly
$\varphi(x_5^2)=0$.
\item For each $k\in\I_4$, taking $h=\epsilon$ or $h=g$ we see that all the
$\mu_r$, $r\in\cG_k$, coincide with $\mu_{r_{(k)}}=:\lambda_k$.
\item Taking $h$ in the stabilizer of $r_{(k)}$, we see that $\lambda_k$
satisfies \eqref{eq:parameters}, $k\in\I_4$.
\end{itemize}
Hence $\varphi$ descends to a Hopf algebra map
$\varphi\colon\cL_5(\bsl)\twoheadrightarrow L$, for any choice of
$\lambda_5,\lambda_6$.

\smallbreak
\noindent\emph{Step 2: the stratum $\cG_5$.} By Lemma \ref{lem:biGalois},
$\hat a_5$ is $(g_{(5)},1)$-primitive in $\cL_5(\bsl)$, so
$\varphi(\hat a_5)$ is $(g_{(5)},1)$-primitive in $L$. As
$g_{(5)}=g_1^2g_4^2\neq g_i$ for all $i$ (Lemma \ref{lem:gr-neq-gi}),
$\varphi(\hat a_5)=\mu_5(1-g_{(5)})$ for some $\mu_5\in\Bbbk$. We set
$\lambda_5:=\mu_5$ if $g_{(5)}\neq1$, and $\lambda_5:=0$ otherwise; we check
that $\lambda_5$ satisfies \eqref{eq:parameters}.
\begin{itemize}[leftmargin=*]
\item If $q_2=1$, then $\chi_{12}^2=\chi^2\chi_{45}=\varepsilon$, and there is
nothing to check.
\item If $q_2\neq1$, then $\lambda_1=\dots=\lambda_4=0$ by Step 1 and
\eqref{eq:parameters}. Hence $\cL_5(\bsl)=\cH_5$ and $\hat a_5=w_1^2$,
which is $(g_{(5)},1)$-primitive in $\cH_5$. As $g_{(5)}$ is central, conjugating by $g$ gives
$\mu_5(1-g_{(5)})=\varphi(g\cdot w_1^2)=q_2\mu_5(1-g_{(5)})$,
so $\lambda_5=0$.
\end{itemize}
By Remark \ref{rem:L-one-generator}, $\varphi$ descends to a Hopf algebra map
$\varphi\colon\cL_6(\bsl)\twoheadrightarrow L$.

\smallbreak
\noindent\emph{Step 3: the stratum $\cG_6$.} Analogously,
$\varphi(\hat a_6)=\mu_6(1-g_{(6)})$ for some $\mu_6\in\Bbbk$, since
$g_{(6)}=g_1^4g_4^2\neq g_i$ for all $i$. We set $\lambda_6:=\mu_6$ if
$g_{(6)}\neq1$, and $\lambda_6:=0$ otherwise. The proof follows as for Step 2.
Thus $\bsl=(\lambda_1,\dots,\lambda_6)\in\cR_{\HV}$, and $\varphi$ descends to
a Hopf algebra map $\varphi\colon\cL(\bsl)\twoheadrightarrow L$.

\smallbreak
\noindent\emph{Step 4: $\varphi$ is an isomorphism.} By \ref{item:liftings-2}, $\cL(\bsl)$ is a
lifting of $\toba(\HV)$, so the first term of its coradical filtration is
$\cL(\bsl)_1=\Bbbk G\oplus\HV\#\Bbbk G$. By \eqref{eq:L1-coradical}, the
restriction of $\varphi$ to $\cL(\bsl)_1$ is injective. Hence $\varphi$ is
injective by \cite[Theorem 5.3.1]{Montgomery}, so it is an isomorphism.
\end{proof}

\begin{corollary}\label{cor:classification}
Let $H$ be a finite-dimensional pointed Hopf algebra with $G(H)\simeq G$ and infinitesimal braiding $\HV$. Then $H\simeq\cL(\bsl)$ for some $\bsl\in\cR_{\HV}$; in particular, $H$ is a cocycle deformation of $\toba(\HV)\#\Bbbk G$. Moreover:
	\begin{enumerate}[leftmargin=*,label=\rm{(\alph*)}]
		\item if $q_2\neq1$, then $H\simeq\toba(\HV)\#\Bbbk G$;
		\item if $q_1=-1$, then $H\simeq\cL(\lambda_1,\dots,\lambda_6)$;
		\item if $q_1=1$, then all the parameters may appear, with $\lambda_4=0$.\qed 
	\end{enumerate}
\end{corollary}

\section{Liftings of $\HVc$}\label{sec:liftings-HV4}

Finally we compute all finite-dimensional pointed Hopf algebras whose
infinitesimal braiding is $\HVc$ following the strategy of
\cite{A+}, as in \S\ref{sec:liftings}.

\subsection{Stratification}\label{subsec:strata-HV4}
The first task is to come up with a convenient stratification
$\cG'=\cG'_0\sqcup\cG'_1\sqcup\cdots\sqcup\cG'_7$ as in \S \ref{subsec:strata} of the minimal set of generators of the
ideal $\cJ(\HVc)$ found in Theorem \ref{thm:presentation-HV4}. We set
\begin{align*}
\cG'_0&=\{x_4^2,\ x_5^2\}, & \cG'_1&=\{s:=x_4x_5+x_5x_4\}, 
\\
\cG'_2&=\{x_i^2: i\in\I_3\}, &
\cG'_3&=\{r_2,\ r_3\}, 
\\
\cG'_4&=\{R_i:=x_{i4}+\qt_1x_{(i+2)5} : i\in\I_3\}, & \cG'_5&=\{x_{14}^2\},
\\
\cG'_6&=\{r'_2,\ r'_3\}, & \cG'_7&=\{u:=x_{134}x_{214}+x_{214}x_{134} \},
\end{align*}
where $r_i$, respectively $r_i'$, are the relations \eqref{eq:rel4-2}--\eqref{eq:rel4-3} and \eqref{eq:rel4-7}--\eqref{eq:rel4-8}.
\begin{align*}
r_i&:=x_1x_i+x_{5-i}x_1+x_ix_{5-i}, & r'_i&:=x_{14}x_{i4}+x_{(5-i)4}x_{14}+x_{i4}x_{(5-i)4}.
\end{align*}

For $r\in\cG'$, let $\gt_r$ be the element of $G$ such that $r\in T(\HVc)_{\gt_r}$, see Table \ref{table:HV4}.
As in \S \ref{subsec:strata} we set $\toba_0=T(\HVc)$, $\toba_k=T(\HVc)/\langle\cup_{j=0}^{k-1}\cG'_j\rangle$, $k\in\I_7$, $\toba_8=\toba(\HVc)$.

\smallbreak
To determine if a relation $r$ can be \emph{deformed} in \S\ref{subsec:cleft-objects-HV4}, we need to compute the $G$-action on $r$. We keep the notation of \S \ref{subsubsec:HV-rack} and \ref{subsubsec:HV4-rack}; recall that $\chi'_i=\chi$, $i\in\I_3$, and $\chi'_{45}=\chi_{45}$ by Lemma \ref{lem:characters-HV4}. To deal with
$\cG'_4$, $\cG'_5$ and $\cG'_6$, we need a technical result.

\begin{lemma}\label{lem:chi12-HV4}
\begin{enumerate}[leftmargin=*,label=\rm{(\alph*)}]
\item\label{item:chi12-HV4} The group $G$ acts on $\I_3$ by $h\star i$, where
$\gt_{h\star i}\gt_4=h\gt_i\gt_4h^{-1}$, $h\in G$, $i\in\I_3$. Moreover, in $\toba_5$,
\begin{align*}
h\cdot x_{i4}&=\chi_{12}(h)\,x_{(h\star i)4}, & h&\in G,\ i\in\I_3,
\end{align*}
where $\chi_{12}$ is the character of Lemma \ref{lem:chi12}~\ref{item:chi12}.
\item\label{item:G4-HV4} In $T(\HVc)$, $h\cdot R_i=\operatorname{sgn}(h)\chi_{12}(h)\,R_{h\star i}$
for all $h\in G$, $i\in\I_3$.
\end{enumerate}
\end{lemma}
\begin{proof}
\ref{item:chi12-HV4} The elements $\gt_i\gt_4$ are pairwise distinct since the $\gt_i$, $i\in\I_3$, are pairwise distinct. The set $\{\gt_{i4}\}_{i\in\I_3}$ is the support of $\runowc$, so it is stable under conjugation; hence $\star$ is an action.

As \eqref{eq:action-V12-HV4} holds in $\toba_5$, there is a function $\eta_i\colon G\to\Bbbk^\times$ such that $h\cdot x_{i4}=\eta_i(h)x_{(h\star i)4}$. Notice that $\eta_i(x)=\chi_{12}(x)$ for $x\in\{g,\epsilon,z\}$ and $\eta_i(hk)=\eta_{k\star i}(h)\eta_i(k)$ for all $h,k\in G$, so $\eta_i=\chi_{12}$.

\smallbreak
\noindent\ref{item:G4-HV4} By direct computation in $T(\HVc)$,
\begin{align*}
\epsilon\cdot R_i&=R_{i+1}, & z\cdot R_i&=-\qt_1R_i, & g\cdot R_i&=-\qt_1^{-1}R_{-i},
\end{align*}
and $\epsilon\star i=i+1$, $z\star i=i$, $g\star i=-i$. Then the proof follows as in \ref{item:chi12-HV4}.
\end{proof}

The previous information together with \eqref{eq:action-rack-HV4} allows us to give the $G$-action on each stratum:
\begin{itemize}[leftmargin=*,label=$\heartsuit$]
\item $\cG'_0$: $x_k^2\in T(\HVc)_{\gt_k^2}$ and $h\cdot x_k^2=\chi_k'^2(h)\,x_{h\cdot k}^2$,
for all $h\in G$, $k\in\I_{4,5}$.

\smallbreak
\item $\cG'_1$: $s\in T(\HVc)_{\gt_4\gt_5}$ and $h\cdot s=\chi_{45}(h)\,s$ for all $h\in G$.

\smallbreak
\item $\cG'_2$: $x_i^2\in T(\HVc)_{\gt_i^2}$ and $h\cdot x_i^2=\chi^2(h)\,x_{h\cdot i}^2$ for
all $h\in G$, $i\in\I_3$.

\smallbreak
\item $\cG'_3$: $r_i\in T(\HVc)_{\gt_1\gt_i}$ and $h\cdot r_i=\chi^2(h)\,r_{\operatorname{sgn}(h)i}$, where the subindex is taken modulo $5$, $h\in G$, $i\in\I_{2,3}$.

\smallbreak
\item $\cG'_4$: $R_i\in T(\HVc)_{\gt_i\gt_4}$ and
$h\cdot R_i=\operatorname{sgn}\chi_{12}(h)\,R_{h\star i}$ for all $h\in G$, $i\in\I_3$, by
Lemma \ref{lem:chi12-HV4}.

\smallbreak
\item $\cG'_5$: $x_{14}^2\in(\toba_5)_{(\gt_1\gt_4)^2}$. Using the defining relations, $x_{i4}^2=x_{14}^2$ in $\toba_5$ for all $i\in\I_3$. Hence, by
Lemma \ref{lem:chi12-HV4}, $h\cdot x_{14}^2=\chi_{12}^2(h)\,x_{14}^2$ for all $h\in G$.

\smallbreak
\item $\cG'_6$: $r'_i\in(\toba_6)_{\gt_1\gt_4\gt_i\gt_4}$ and $h\cdot r'_i=\chi_{12}^2(h)\,r'_{\operatorname{sgn}(h)i}$ for all $h\in G$, $i\in\I_{2,3}$, see Lemma \ref{lem:chi12-HV4}.

\smallbreak
\item $\cG'_7$: $u\in(\toba_7)_{(\gt_1\gt_3\gt_4)^2}$ and $h\cdot u=\chi^4\chi_{45}(h)\,u$ for all
$h\in G$. Indeed, using the computations in \S \ref{subsec:V112'} we
have $x_{134}^2=x_{214}^2=-u$, and
\begin{align*}
\epsilon\cdot u&=u, & z\cdot u&=\qt_1^4u, & g\cdot u&=\qt_2u.
\end{align*}
We set $\chi_u:=\chi^4\chi_{45}$.
\end{itemize}

\begin{lemma}\label{lem:gr-neq-gi-HV4}
If $r\in\cG'$, then $\gt_r\neq \gt_i$ for all $i\in\I_5$.
\end{lemma}
\begin{proof}
We use \eqref{eq:G-action-HV4}. The elements $\{\gt_i\}_{i\in\I_3}$ map $\Bbbk x_4$ onto
$\Bbbk x_5$. The elements $\gt_4$, $\gt_5$ fix $\Bbbk x_4$, act on $V_2'$ by $-1$, and act on
$V_1$ by $x_j\mapsto \qt_1x_{j+1}$, respectively $x_j\mapsto \qt_1x_{j+2}$. Hence the
permutation of the lines $\Bbbk x_j$, $j\in\I_3$, induced by $\gt_4$ (resp. $\gt_5$) is
$j\mapsto j+1$ (resp. $j\mapsto j+2$). 

\begin{itemize}[leftmargin=*]
\item All $\gt_r$ except $\gt_{i}\gt_4$ fix $\Bbbk x_4$, so they are different from
$\{\gt_i\}_{i\in\I_3}$. 
\begin{itemize}[leftmargin=*]
\item If the permutation of $\I_3$ by $\gt_r$ is trivial, then $\gt_r\neq \gt_4,\gt_5$.
\item $\gt_4^2$ and $\gt_5^2$ act on $x_4$ by $1$, while $\gt_4,\gt_5$ act by $-1$; hence they are
different from $\gt_4,\gt_5$.
\item $\gt_1\gt_2$ and $\gt_1\gt_4\gt_2\gt_4$ induce the same permutation as $\gt_4$. If
$\gt_1\gt_2=\gt_4$ or $\gt_1\gt_4\gt_2\gt_4=\gt_4$, then comparing the actions on $V_1$ and on $x_4$ we get
$\qt_1\in\{1,\qt_1^{-1}\}$ and $\qt_2=-1$. Hence $\qt_1^2=1$, which contradicts
$\qt_1^2\qt_2=1$. The same argument applies to $\gt_1\gt_3$, $\gt_1\gt_4\gt_3\gt_4$ and $\gt_5$.
\end{itemize}
\item Notice that $\gt_i\gt_4$ maps $\Bbbk x_4$ onto $\Bbbk x_5$, so $\gt_i\gt_4\neq \gt_4,\gt_5$. 
If $\gt_i\gt_4=\gt_k$, $k\in\I_3$, then comparing the permutations of $\I_3$ we get $k\equiv i+1$ and $\qt_1=1$. But then $\gt_i\gt_4\cdot x_4=-x_5\neq x_5=\gt_k\cdot x_4$, a contradiction. \qedhere
\end{itemize}
\end{proof}

\subsection{Computing Cleft Objects}\label{subsec:cleft-objects-HV4}
As in \S \ref{subsec:cleft-objects}, we introduce a family of cleft objects of 
$\cH:=\toba(\HVc)\#\Bbbk G$, given by bosonization of suitable $\Bbbk G$-module algebras with $\Bbbk G$.
Here we have a set $\cR_{\HVc}$ of deformation parameters consisting of $8$-tuples $\bsl=(\lambda_k)_{k\in\I_{0,7}}\in\Bbbk^8$
subject to the restrictions:
\begin{align}\label{eq:parameters-HV4}
\begin{aligned}
\lambda_0&=0 \text{ if } \chi_{45}^2\neq\varepsilon,\\
\lambda_1&=0 \text{ if either } \chi_{45}\neq\varepsilon \text{ or } \gt_4\gt_5=1,\\
\lambda_2&=0 \text{ if either } \chi^2\neq\varepsilon \text{ or } \gt_1^2=1,\\
\lambda_3&=0 \text{ if } \chi^2\neq\varepsilon,\\
\lambda_4&=0 \text{ if } \operatorname{sgn}\chi_{12}\neq\varepsilon,\\
\lambda_5&=0 \text{ if either } \chi_{12}^2\neq\varepsilon \text{ or } (\gt_1\gt_4)^2=1,\\
\lambda_6&=0 \text{ if } \chi_{12}^2\neq\varepsilon,\\
\lambda_7&=0 \text{ if either } \chi_u\neq\varepsilon \text{ or } (\gt_1\gt_3\gt_4)^2=1.
\end{aligned}
\end{align}
The parameter $\lambda_k$ corresponds to the stratum $\cG'_k$.
See Remark \ref{rem:chars-HV} to check when the involved characters are trivial.

\begin{remark}\label{rem:parameters-HV4}
As in Remark \ref{rem:parameters}, there is no second condition for $\lambda_0$, $\lambda_3$,
$\lambda_4$, $\lambda_6$, since $\gt_4^2$, $\gt_1\gt_2$, $\gt_i\gt_4$ and $\gt_1\gt_4\gt_2\gt_4$ act
non-trivially on $\HVc$, see the proof of Lemma \ref{lem:gr-neq-gi-HV4}.
\end{remark}

Let $\bsl\in\cR_{\HVc}$. Again, we label the generators of $T(\HVc)$ by $(y_i)_{i\in\I_5}$, but
still use the notation $s$, $r_i$, $R_i$, $r'_i$, $y_{i4}$, $y_{i5}$, $y_{ij4}$ for the
corresponding elements written in the $y_i$'s. Set
\begin{align*}
t'_2&:=r'_2-\lambda_4\,(y_{14}+y_{24}+y_{34}), & t'_3&:=\qt_2^{-1}\,g\cdot t'_2 .
\end{align*}
We define recursively $\cE_0(\bsl):=T(\HVc)$,
\begin{align*}
\cE_1(\bsl)&:=\cE_0(\bsl)/\langle y_j^2-\lambda_0: j\in\I_{4,5}\rangle, &
\cE_2(\bsl)&:=\cE_1(\bsl)/\langle s-\lambda_1\rangle,\\
\cE_3(\bsl)&:=\cE_2(\bsl)/\langle y_i^2-\lambda_2: i\in\I_3\rangle, &
\cE_4(\bsl)&:=\cE_3(\bsl)/\langle r_i-\lambda_3: i\in\I_{2,3}\rangle,\\
\cE_5(\bsl)&:=\cE_4(\bsl)/\langle R_i-\lambda_4: i\in\I_3\rangle, &
\cE_6(\bsl)&:=\cE_5(\bsl)/\langle y_{14}^2-\lambda_4\,y_{14}-\lambda_5\rangle,\\
\cE_7(\bsl)&:=\cE_6(\bsl)/\langle t'_i-\lambda_6: i\in\I_{2,3}\rangle .
\end{align*}

Each $\cE_k(\bsl)$ is a $\Bbbk G$-module algebra, since the ideal is stable under the
$G$-action by \eqref{eq:parameters-HV4} and the computations below. Thus we can introduce
\begin{align*}
\cA_k(\bsl)&:=\cE_k(\bsl)\#\Bbbk G, & \cH_k&:=\toba_k\#\Bbbk G.
\end{align*}

\begin{lemma}\label{lem:cleft-Ek-HV4}
Let $k\in\I_7$. Then $\cE_k(\bsl)\neq0$ and each $\cA_k(\bsl)$ is an $\cH_k$-cleft object.
There exists an $\cH_k$-colinear section $\gamma_k\colon\cH_k\to\cA_k$ which restricts to an
algebra map $(\gamma_k)_{|\Bbbk G}\in\Alg(\Bbbk G,\cA_k)$.
\end{lemma}

\begin{proof}
Fix $\bsl\in\cR_{\HVc}$; to ease the notation we write $\cE_k=\cE_k(\bsl)$,
$\cA_k=\cA_k(\bsl)$. We proceed recursively on $k$, starting from $\cA_0=\cH_0$,
$\gamma_0=\id$. All the steps follow the same pattern as in the proof of Lemma
\ref{lem:cleft-Ek}, since again $\gt_r\cdot r=r$ for every defining relation $r$. 
As in loc. cit., we need to check for each $k$: 
\begin{enumerate}[leftmargin=*,label=\rm{(\alph*)}]
	\item The ideal of $\cA_{k-1}$ defining $\cA_k$ is generated by $t_{(k-1)}-\lambda$, where $t_{(k-1)}$ is one of the relations defining $\cE_k$ as a quotient of $\cE_{k-1}$.
	
	\item The coaction of $t_{(k-1)}$ is given by
	\begin{align}\label{eq:delta-t-HV4}
		\delta(t_{(k-1)})=t_{(k-1)}\ot1+\gt_{(k-1)}\ot r_{(k-1)}, \text{ in }
		\cA_{k-1}\ot \cH_{k-1}.
	\end{align}
\item $\cE_k\neq0$.
\end{enumerate}

The first condition follows using the action accordingly, as in the proof of Lemma
\ref{lem:cleft-Ek}. For the second, the cases $k\in\I_5$ follow easily as $r_{k-1}$ is primitive in $\toba_{k-1}$.
For $k=6$ we check that the braided coaction satisfies
\begin{align*}
	\rho(y_{14}^2)&=y_{14}^2\ot1+R_1\ot x_{14}
	+\big(y_{14}y_1-\qt_1y_1y_{24}\big)\ot x_4\\
	&\quad+\qt_1\big(\qt_1y_3y_{34}-y_{14}y_3\big)\ot x_5+1\ot x_{14}^2.
\end{align*}
Now we use the relations $R_i=\lambda_4$, $(\qt_1^2-1)\lambda_2=0$, and $(\qt_1+1)\lambda_4=0$ to get
\begin{align*}
\rho(y_{14}^2)=y_{14}^2\ot1+\lambda_4\big(\rho(y_{14})-y_{14}\ot1\big)+1\ot x_{14}^2,
\end{align*}
so \eqref{eq:delta-t-HV4} holds in this case.

For $k=7$, a similar computation shows that
\begin{align*}
\rho(r'_2)=r'_2\ot1+\lambda_4\ot\textstyle\sum_ax_{a4}+S_4\ot x_4+S_5\ot x_5+1\ot r'_2,
\end{align*}
where
\begin{align*}
S_4&=\textstyle\sum_a\big(y_{a4}y_{a+1}-\qt_1y_ay_{(a+2)4}\big), &
S_5&=\qt_1\textstyle\sum_a\big(\qt_1y_{a+2}y_{a4}-y_{a4}y_a\big).
\end{align*}
Using the relations of $\cE_6$, as in the case $k=6$, we get
\begin{align*}
S_4&=-\qt_1\lambda_4\textstyle\sum_ay_a+(\qt_2^{-1}-1)\lambda_3\,y_5, &
S_5&=-\qt_1\lambda_4\textstyle\sum_ay_a+\qt_1^2(1-\qt_2)\lambda_3\,y_4 .
\end{align*}
As $\qt_2=1$ whenever $\lambda_3\neq0$ and $\qt_1=-1$ whenever $\lambda_4\neq0$,
\begin{align*}
\rho(r'_2)=r'_2\ot1+\lambda_4\big(\rho(\textstyle\sum_ay_{a4})-\sum_ay_{a4}\ot1\big)+1\ot r'_2,
\end{align*}
that is, $\rho(t'_2)=t'_2\ot1+1\ot r'_2$, and then \eqref{eq:delta-t-HV4} holds.

\smallbreak
\noindent Finally, we have to check that $\cE_k\neq0$. As before, it suffices to check that $\cE_7\neq0$.
If $\bsl=0$, then $\cE_7=\toba_7\neq0$. Next we assume $\bsl\neq0$, so $\qt_2=\pm1$ by Remark \ref{rem:chars-HV}. 
We compute with GAP \cite{GAP}, using the package GBNP, a non-commutative Gröbner basis $J$ of the ideal defining $\cE_7$ for
$\qt_1=\pm \sqrt{-1}$ (so $\qt_2=-1$), $\qt_1=1$ (so $\qt_2=1$), and $\qt_1=-1$ (so $\qt_2=1$). In all the cases, $1$ does not belong to the ideal defining $\cE_7$, so $\cE_7\neq0$, for all $\bsl\in\cR_{\HVc}$.
\end{proof}

\begin{definition}\label{def:E-lambda-HV4}
Let $\bsl\in\cR_{\HVc}$. We define
\begin{align*}
\cE(\bsl)&:=\cE_8(\bsl):=\cE_7(\bsl)/\langle\gamma_7(u)-\lambda_7\rangle, &
\cA(\bsl)&:=\cE(\bsl)\#\Bbbk G .
\end{align*}
By \eqref{eq:parameters-HV4}, $\cE(\bsl)$ is a $\Bbbk G$-module algebra, and $\cA(\bsl)$ is well-defined.
\end{definition}

\begin{lemma}\label{lem:u-normal-HV4}
In $\toba_7$, $(\ad_c x_k)(u)=0$ for all $k\in\I_5$.
\end{lemma}
\begin{proof}
We will use relations from Lemma \ref{lem:first-presentation-HV4} which hold in $\toba_7$. Indeed, all the relations of $\toba(\HVc)$ of degree $\not\ge(4,2)$ (the degree of $u$) hold in $\toba_7$.

For $k\in\I_3$ we use \eqref{eq:prelim4-6} to check that $(\ad_c x_k)(x_{j(j+2)4})=0$ for all
$j\in\I_3$. As $\ad_c x_k$ is a braided derivation, $(\ad_c x_k)(u)=0$.

Fix $k=4$. For $j\in\I_3$ set $L_j:=x_{(j+1)4}x_{(j+2)4}-x_{(j+2)4}x_{j4}$. By \eqref{eq:xij4-HV4},
\eqref{eq:prelim4-5} and \eqref{eq:rels-11-HV4},
\begin{align*}
x_{j(j+2)4}\,x_4&=x_j(-x_5x_{(j+2)4})-\qt_1^{-1}x_{(j+2)4}(x_{j4}+x_5x_j)\\
&=-\qt_2x_4\,x_{j(j+2)4}+\qt_1^{-1}L_j .
\end{align*}
Moreover, by \eqref{eq:prelim4-7}, $x_{j(j+2)4}L=\qt_1^{-2}Lx_{j(j+2)4}$ for every product
$L$ of two elements of $\runowc$. Hence
\begin{align*}
u\,x_4&=x_{134}x_{214}x_4+x_{214}x_{134}x_4\\
&=\qt_2^2\,x_4u+(\qt_1^{-3}-\qt_2\qt_1^{-1})\big(L_1x_{214}+L_2x_{134}\big)=\qt_2^2\,x_4u,
\end{align*}
since $\qt_2\qt_1^{-1}=\qt_1^{-3}$. As $\gt_4\cdot u=\chi_u(\gt_4)u=\qt_1^4u$ and $\qt_1^4\qt_2^2=1$, we get
$(\ad_c x_4)(u)=x_4u-\qt_1^4ux_4=0$.

Finally, for $k=5$ we use that $G$ acts on $\toba_7$ by automorphisms of braided Hopf algebras, so
$0=g\cdot(\ad_c x_4)(u)=\chi_u(g)(\ad_c x_5)(u)$.
\end{proof}

\begin{lemma}\label{lem:cleft-E-HV4}
Let $\bsl\in\cR_{\HVc}$, $\cH:=\cH_8=\toba(\HVc)\#\Bbbk G$. Then $\cA(\bsl)$ is an
$\cH$-cleft object. There exists an $\cH$-colinear section $\gamma\colon\cH\to\cA(\bsl)$
which restricts to an algebra map $\gamma_{|\Bbbk G}\in\Alg(\Bbbk G,\cA(\bsl))$.
\end{lemma}

\begin{proof}
If $\qt_2^2\neq1$, then $\bsl=0$ by Remark \ref{rem:chars-HV}, so
$\cE(\bsl)=\toba(\HVc)$ and $\cA(\bsl)=\cH$, which is an $\cH$-cleft object with section
$\id_\cH$. From now on we assume $\qt_2=\pm1$; hence $\qt_1^4=1$.

Set $\gt_u:=(\gt_1\gt_3\gt_4)^2$. As $\Bbbk u\subseteq\toba_7$ is $G$-stable and homogeneous of
degree $\gt_u$, $\gt_u$ is central in $G$. By the proof of Lemma \ref{lem:gr-neq-gi-HV4},
\begin{align*}
\gt_u\cdot x_k&=\theta_kx_k, & \theta_i&=\qt_1^2,\ i\in\I_3, & \theta_4&=\theta_5=\qt_2^2,
\end{align*}
and the same holds for the $y_k$'s. Notice that $\theta_k\chi_u(\gt_k)=1$ for all $k\in\I_5$. If $\lambda_7\neq0$, then $\qt_2=1$, so $\theta_k=1$ for all $k$. We write $\cE_7=\cE_7(\bsl)$, $\cA_7=\cA_7(\bsl)$, and we identify $\Bbbk G$ with its image in $\cA_7$ under the section of \cite[Proposition 5.8 (b)]{A+}.

We apply \cite[Theorem 4]{Gu} to $L=\cH_7$, $K=\cH_8$, the canonical projection
$\pi\colon\cH_7\twoheadrightarrow\cH_8$ and $A=\cA_7$. We can apply this result since
\begin{itemize}[leftmargin=*]
\item $\cH_7$ is left and right $\cH_8$-coflat by \cite[Corollary 3.7]{A+};
\item $\cA_7$ is an $\cH_7$-cleft object by Lemma \ref{lem:cleft-Ek-HV4}, hence an
$\cH_7$-Galois object by \cite[Remarks 2.2 (1)]{A+};
\item $\Bbbk G\subset\cH_7$ is mapped isomorphically onto the coradical $\Bbbk G$ of $\cH_8$,
so the correspondence restricts to cleft objects.
\end{itemize}
It remains to compute $X={}^{\co\cH_8}\cH_7$ and to find an algebra map
$\phi\colon X\to\cA_7$ which is $\cH_7$-colinear and $\cH_7$-linear.

\smallbreak
Recall that $\cG'_7=\{u\}$, with $u\in\cP(\toba_7)$ non-zero and $\gt_u\cdot u=u$. In $\cH_7$, $\Delta(u)=u\ot1+\gt_u\ot u$, so $\Ss(u)=-\gt_u^{-1}u=-u\gt_u^{-1}$. Let $Y:=\Bbbk\langle\Ss(u)\rangle$. As in the proof of Lemma \ref{lem:cleft-E}, 
$\cH_7Y^+\cH_7=\langle u\rangle$, so $\cH_7/\cH_7Y^+\cH_7\simeq\cH_8$, and $X=Y=\Bbbk[u\gt_u^{-1}]$.

\smallbreak
Now we check that $\phi$ is $\cH_7$-colinear. As $X$ is a polynomial algebra, there is a
unique algebra map $\phi\colon X\to\cA_7$ such that
\begin{align*}
\phi(u\gt_u^{-1})=(\gamma_7(u)-\lambda_7)\,\gt_u^{-1}.
\end{align*}
As in Lemma \ref{lem:cleft-E}, $\delta(\gamma_7(u))=\gamma_7(u)\ot1+\gt_u\ot u$, so $\delta\big((\gamma_7(u)-\lambda_7)\gt_u^{-1}\big)=(\phi\ot\id)\Delta(u\gt_u^{-1})$. Hence, $\phi$
is $\cH_7$-colinear.

\smallbreak
Finally we check that $\phi$ is $\cH_7$-linear for the right adjoint action on $X$ and the
Miyashita-Ulbrich action \eqref{eq:M-U-action} on $\cA_7$. As in Lemma \ref{lem:cleft-E}, it is enough to check it for $b=u\gt_u^{-1}$ and $h \in G\cup\{x_i\}_{i\in\I_5}$.
\begin{itemize}[leftmargin=*]
\item \emph{$h\in G$.} As $\gt_u$ is central,
$h^{-1}u\gt_u^{-1}h=\chi_u(h^{-1})\,u\gt_u^{-1}$, and
\begin{align*}
h^{-1}(\gamma_7(u)-\lambda_7)\gt_u^{-1}h=(\chi_u(h^{-1})\gamma_7(u)-\lambda_7)\gt_u^{-1}
=\chi_u(h^{-1})(\gamma_7(u)-\lambda_7)\gt_u^{-1},
\end{align*}
since $\lambda_7=0$ if $\chi_u\neq\varepsilon$.

\item \emph{$h=x_k$, $k\in\I_5$.} As $\Ss(x_k)=-\gt_k^{-1}x_k$, and since
$\gt_u^{-1}y_k=\theta_k^{-1}y_k\gt_u^{-1}$ in $\cA_7$,
\begin{align*}
\ad_r(x_k)(u\gt_u^{-1})&=-\gt_k^{-1}\big(x_ku-\theta_k^{-1}ux_k\big)\gt_u^{-1}=0,\\
\phi(u\gt_u^{-1})\leftharpoonup x_k&=-\gt_k^{-1}\big(\mu_k-\lambda_7(1-\theta_k^{-1})y_k\big)\gt_u^{-1}
=-\gt_k^{-1}\mu_k\,\gt_u^{-1},
\end{align*}
where $\mu_k:=y_k\gamma_7(u)-\theta_k^{-1}\gamma_7(u)y_k\in\cE_7$. Here we use Lemma
\ref{lem:u-normal-HV4}, and that $\theta_k=1$ if $\lambda_7\neq0$. Thus we have to show
that $\mu_k=0$, which follows as in the proof of Lemma \ref{lem:cleft-E}.
\end{itemize}

\smallbreak
Hence, $\cA(\bsl)$ is an $\cH$-cleft object. The existence of the section $\gamma$ follows
from \cite[Proposition 5.8 (b)]{A+}.
\end{proof}

\begin{remark}
In particular $\cE(\bsl)\neq0$, since a cleft object is non-zero.
\end{remark}

\subsection{Computing the liftings}\label{subsec:liftings-HV4}

We follow the same strategy, with analogous notation, as in \S \ref{subsec:liftings}. In particular, set $\cT:=T(\HVc)\#\Bbbk G$. We label the generators of $\cT$ coming from $\HVc$ by $(a_i)_{i\in\I_5}$, so that
\begin{align*}
\Delta(a_i)&=a_i\ot1+\gt_i\ot a_i, & ha_ih^{-1}&=h\cdot a_i=\chi'_i(h)\,a_{h\cdot i},
& i&\in\I_5,\ h\in G.
\end{align*}
As in \S\ref{subsec:cleft-objects-HV4}, for each element of $T(\HVc)$ defined by a formula in
the $x_i$'s we use the same subscripts, with $a$ instead of $x$, for the element of $\cT$
given by the same formula in the $a_i$'s.

Recall the elements $r_{(k)}$, $t_{(k)}$, $\gt_{(k)}$, $k\in\I_{0,7}$, from \S\ref{subsec:cleft-objects-HV4}. By \cite[Proposition 5.8]{A+} and Lemmas \ref{lem:cleft-Ek-HV4} and \ref{lem:cleft-E-HV4}, $t_{(k)}=\gamma_k(r_{(k)})$ up to an additive constant; we identify $\gamma_k(r_{(k)})$ with $t_{(k)}$, as any other choice only shifts the parameter $\lambda_k$.

By \cite[\S 2.3]{A+}, there exists a unique Hopf algebra $\cL_k(\bsl)$ (up to isomorphism)
such that $\cA_k(\bsl)$ is an $(\cL_k(\bsl),\cH_k)$-biGalois object, which we describe in
Lemma \ref{lem:biGalois-HV4}. We denote by $\delta_k\colon\cA_k(\bsl)\to\cL_k(\bsl)\ot\cA_k(\bsl)$
its left coaction. As $\cL_k(\bsl)$ is a quotient of $\cT$ \cite[Proposition 4.13]{A+},
$\delta_k$ is induced by the comultiplication of $\cT$, see \cite[(19)]{AG-tour}:
\begin{align}\label{eq:delta-left-HV4}
\delta_k(y_i)&=a_i\ot1+\gt_i\ot y_i, & \delta_k(h)&=h\ot h, & i&\in\I_5,\ h\in G.
\end{align}

\subsubsection{The Hopf algebras $\cL_k(\bsl)$}
Let $\bsl\in\cR_{\HVc}$. We define recursively a chain of Hopf algebra quotients of $\cT$
\begin{align*}
\cT=\cL_0\twoheadrightarrow\cL_1(\bsl)\twoheadrightarrow\cdots\twoheadrightarrow\cL_8(\bsl)=:\cL(\bsl)
\end{align*}
by
\begin{align*}
\cL_{k+1}(\bsl)&:=\cL_k(\bsl)/\langle\hat a_k-\lambda_k(1-\gt_{(k)})\rangle, & k&\in\I_{0,7},
\end{align*}
where $\hat a_k=r_{(k)}$ for $k\in\I_{0,4}$. For $k\in\I_{5,7}$, $\hat a_k\in\cL_k(\bsl)$ is
the element determined by
\begin{align*}
\hat a_k\ot1=\delta_k\big(t_{(k)}\big)-\gt_{(k)}\ot t_{(k)},
\end{align*}
which exists by Lemma \ref{lem:biGalois-HV4} below and \cite[Proposition 5.10]{A+}.

As observed in Remark \ref{rem:L-one-generator}, each ideal above is generated by a single element, but it contains the deformations of all
the elements of the corresponding stratum.

\begin{lemma}\label{lem:biGalois-HV4}
Let $\bsl\in\cR_{\HVc}$ and $k\in\I_{0,8}$. Then $\cA_k(\bsl)$ is an
$(\cL_k(\bsl),\cH_k)$-biGalois object; that is, $\cL_k(\bsl)\simeq L(\cA_k(\bsl),\cH_k)$.
Moreover, for $k\in\I_{0,7}$, the element $\hat a_k$ is $(\gt_{(k)},1)$-primitive in
$\cL_k(\bsl)$ and satisfies
\begin{align}\label{eq:delta-t-left-HV4}
\delta_k(t_{(k)})=\hat a_k\ot1+\gt_{(k)}\ot t_{(k)} .
\end{align}
\end{lemma}

\begin{proof}
We suppress $\bsl$ from the notation and proceed recursively on $k$.

The case $k=0$ is clear since $\cA_0=\cH_0=\cT$. For the inductive step, let $k\in\I_{0,7}$ and assume that $\cA_k$ is an
$(\cL_k,\cH_k)$-biGalois object, whose left coaction $\delta_k$ satisfies
\eqref{eq:delta-left-HV4}. Write $r=r_{(k)}$, $t=t_{(k)}$, $\gt_r=\gt_{(k)}$ and
$\lambda=\lambda_k$. As in the proof of Lemma \ref{lem:biGalois}, $t$ satisfies
$\delta(t)=t\ot1+\gt_r\ot r$ for the right $\cH_k$-coaction $\delta$ of $\cA_k$. Hence, by
\cite[Proposition 5.10]{A+}, there exists $\hat a_k\in\cL_k$ such that
\eqref{eq:delta-t-left-HV4} holds, and $\hat a_k$ is $(\gt_r,1)$-primitive.
By \eqref{eq:delta-t-left-HV4}, Lemmas \ref{lem:cleft-Ek-HV4} and \ref{lem:cleft-E-HV4}, and \cite[Corollary 5.12]{A+},
\begin{align*}
L(\cA_{k+1},\cH_{k+1})\simeq\cL_k/\langle\hat a_k-\lambda(1-\gt_r)\rangle=\cL_{k+1}.
\end{align*}
Hence $\cA_{k+1}$ is an $(\cL_{k+1},\cH_{k+1})$-biGalois object, and its left coaction is
induced by $\delta_k$, so it also satisfies \eqref{eq:delta-left-HV4}.
\end{proof}

\begin{remark}\label{rem:hat-a5-HV4}
By \eqref{eq:delta-left-HV4},
\begin{align*}
\delta_k(y_{a4})=a_{a4}\ot1+a_a\gt_4\ot y_4-\qt_1a_{a+2}\gt_5\ot y_5+\gt_a\gt_4\ot y_{a4}.
\end{align*}
Computing the component with right factor $1$, we
get
\begin{align*}
\hat a_5&=a_{14}^2-\lambda_4a_{14}+\lambda_0\,\qt_1\big(a_1a_2\,\gt_4^2+\qt_1^2\,a_3a_2\,\gt_5^2\big)
-\lambda_1\lambda_2\,\qt_1^2(1-\gt_1^2)\gt_4\gt_5,\\
\hat a_6&=r'_2-\lambda_4\textstyle\sum_aa_{a4}+\lambda_0\lambda_3\,\qt_1(1-\gt_1\gt_3)\gt_4^2
+3\lambda_0\lambda_2\,\qt_1^3(1-\gt_1^2)\gt_5^2 \\
& \quad -\lambda_1\lambda_3\,\qt_1^2(1-\gt_1\gt_2)\gt_4\gt_5 .
\end{align*}
Again, the last element $\hat a_7$ is hard to compute explicitly.
\end{remark}

Now we are ready to give all the liftings.

\begin{theorem}\label{thm:liftings-HV4}
Let $G$ be a finite group with a principal realization of $\HVc$ as in
\S\ref{subsec:HVcuatro}, and let $\bsl\in\cR_{\HVc}$. Then
\begin{enumerate}[leftmargin=*,label=\rm{(\alph*)}]
\item\label{item:liftings-1-HV4} $\cL(\bsl)\simeq L(\cA(\bsl),\toba(\HVc)\#\Bbbk G)$;
\item\label{item:liftings-2-HV4} $\cL(\bsl)$ is a lifting of $\toba(\HVc)$ over $\Bbbk G$;
\item\label{item:liftings-3-HV4} $\cL(\bsl)$ is a cocycle deformation of
$\toba(\HVc)\#\Bbbk G$.
\end{enumerate}
Conversely, if $L$ is a lifting of $\toba(\HVc)$ over $\Bbbk G$, then there exists
$\bsl\in\cR_{\HVc}$ such that $L\simeq\cL(\bsl)$.
\end{theorem}

\begin{proof}
\ref{item:liftings-1-HV4}, \ref{item:liftings-2-HV4}  and \ref{item:liftings-3-HV4} follow using
Lemma \ref{lem:biGalois-HV4}, Lemma \ref{lem:cleft-E-HV4} and \cite[Theorem 3.9]{Schauenburg}, mimicking the argument of Theorem \ref{thm:liftings}. The proof of the converse is also analogous, invoking \cite[Proposition 2.4]{AV}, Lemmas
\ref{lem:gr-neq-gi-HV4} and \ref{lem:biGalois-HV4}, and \cite[Theorem 5.3.1]{Montgomery}.
\end{proof}

\begin{corollary}\label{cor:classification-HV4}
Let $H$ be a finite-dimensional pointed Hopf algebra with $G(H)\simeq G$ and infinitesimal
braiding $\HVc$. Then $H\simeq\cL(\bsl)$ for some $\bsl\in\cR_{\HVc}$; in particular, $H$ is
a cocycle deformation of $\toba(\HVc)\#\Bbbk G$. Moreover:
\begin{enumerate}[leftmargin=*,label=\rm{(\alph*)}]
\item if $\qt_2^2\neq1$, then $H\simeq\toba(\HVc)\#\Bbbk G$;
\item if $\qt_1=-1$, then $H\simeq\cL(\lambda_0,\dots,\lambda_7)$;
\item if $\qt_1=1$, then all the parameters may appear, with $\lambda_4=0$;
\item if $\qt_1=\pm \sqrt{-1}$, then $H\simeq\cL(\lambda_0,0,\dots,0)$.
\end{enumerate}
\qed
\end{corollary}


\begin{thebibliography}{AG}

\bibitem{AAG} {\sc Andruskiewitsch, N.}, {\sc Angiono, I.}, {\sc Garc\'ia Iglesias, A.},
\emph{Liftings of Nichols algebras of diagonal type I. Cartan type A}.
Int. Math. Res. Not. IMRN {\bf 2017} (9), 2793--2884 (2017).

\bibitem{A+} {\sc Andruskiewitsch, N.}, {\sc Angiono, I.}, {\sc Garc\'ia Iglesias, A.},
{\sc Masuoka, A.}, {\sc Vay, C.},
\emph{Lifting via cocycle deformation}.
J. Pure Appl. Algebra {\bf 218} (4), 684--703 (2014).

\bibitem{AG} {\sc Andruskiewitsch, N.}, {\sc Gra\~na, M.},
\emph{Examples of liftings of Nichols algebras over racks}.
AMA Algebra Montp. Announc. {\bf 1} (2003).

\bibitem{AS-adv} {\sc Andruskiewitsch, N.}, {\sc Schneider, H.-J.},
\emph{Finite quantum groups and Cartan matrices}.
Adv. Math. {\bf 154}, 1--45 (2000).

\bibitem{AS-Annals} {\sc Andruskiewitsch, N.}, {\sc Schneider, H.-J.},
\emph{On the classification of finite-dimensional pointed Hopf algebras}.
Ann. of Math. {\bf 171} (1), 375--417 (2010).

\bibitem{AS-MSRI} {\sc Andruskiewitsch, N.}, {\sc Schneider, H.-J.},
\emph{Pointed Hopf algebras}. In: New directions in Hopf algebras,
MSRI Publ. {\bf 43}, Cambridge Univ. Press, 1--68 (2002).

\bibitem{AV} {\sc Andruskiewitsch, N.}, {\sc Vay, C.},
\emph{Finite dimensional Hopf algebras over the dual group algebra of the
symmetric group in three letters}.
Comm. Algebra {\bf 39}, 4507--4517 (2011).

\bibitem{An-diagonal} {\sc Angiono, I.},
\emph{On Nichols algebras of diagonal type}.
J. Reine Angew. Math. {\bf 683}, 189--251 (2013).

\bibitem{AnGI-II} {\sc Angiono, I.}, {\sc Garc\'ia Iglesias, A.},
\emph{Liftings of Nichols algebras of diagonal type II. All liftings are cocycle deformations}.
Selecta Math. (N.S.) {\bf 25}, Paper No.~5 (2019).


\bibitem{AG-tour} {\sc Angiono, I.}, {\sc Garc\'ia Iglesias, A.},
\emph{Pointed Hopf algebras: a guided tour to the liftings}.
Rev. Colombiana Mat. {\bf 53}, 1--44 (2019).

\bibitem{ALS} {\sc Angiono, I.}, {\sc Lentner, S.}, {\sc Sanmarco, G.},
\emph{Pointed Hopf algebras over nonabelian groups with nonsimple standard braidings}.
Proc. Lond. Math. Soc. (3) {\bf 127} (4), 1185--1245 (2023).

\bibitem{AnSa} {\sc Angiono, I.}, {\sc Sanmarco, G.},
\emph{Pointed Hopf algebras over non-abelian groups with decomposable braidings, I}.
J. Algebra {\bf 549}, 78--111 (2020).

\bibitem{FK} {\sc Fomin, S.}, {\sc Kirillov, A.~N.},
\emph{Quadratic algebras, Dunkl elements, and Schubert calculus}.
In: Advances in geometry, Progr. Math. {\bf 172}, Birkh\"auser, 147--182 (1999).


\bibitem{GAP} The GAP Group,
\emph{GAP -- Groups, Algorithms, and Programming}, Version 4.16.1, Package GBNP,
\texttt{https://www.gap-system.org}.



\bibitem{GV2} {\sc Garc\'ia Iglesias, A.}, {\sc Vay, C.},
\emph{Copointed Hopf algebras over $\mathbb S_4$}.
J. Pure Appl. Algebra {\bf 222} (9), 2784--2809 (2018).

\bibitem{Gu} {\sc G\"unther, R.},
\emph{Crossed products for pointed Hopf algebras}.
Comm. Algebra {\bf 27}, 4389--4410 (1999).

\bibitem{H-arith} {\sc Heckenberger, I.},
\emph{Classification of arithmetic root systems}.
Adv. Math. {\bf 220}, 59--124 (2009).

\bibitem{HS-JA} {\sc Heckenberger, I.}, {\sc Schneider, H.-J.},
\emph{Nichols algebras over groups with finite root system of rank two I}.
J. Algebra {\bf 324}, 3090--3114 (2010).


\bibitem{HS-adv} {\sc Heckenberger, I.}, {\sc Schneider, H.-J.},
\emph{Yetter-Drinfeld modules over bosonizations of dually paired Hopf algebras}.
Adv. Math. {\bf 244}, 354--394 (2013).

\bibitem{HV-rank2} {\sc Heckenberger, I.}, {\sc Vendramin, L.},
\emph{The classification of Nichols algebras over groups with finite root system of rank two}.
J. Eur. Math. Soc. {\bf 19} (7), 1977--2017 (2017).

\bibitem{HV-rank>2} {\sc Heckenberger, I.}, {\sc Vendramin, L.},
\emph{A classification of Nichols algebras of semi-simple Yetter-Drinfeld modules over non-abelian groups}.
J. Eur. Math. Soc. {\bf 19} (2), 299--356 (2017).

\bibitem{MS} {\sc Milinski, A.}, {\sc Schneider, H.-J.},
\emph{Pointed indecomposable Hopf algebras over Coxeter groups}.
Contemp. Math. {\bf 267}, 215--236 (2000).

\bibitem{Montgomery} {\sc Montgomery, S.},
\emph{Hopf algebras and their actions on rings}.
CBMS Regional Conference Series in Mathematics {\bf 82}, Amer. Math. Soc.,
Providence, RI (1993).

\bibitem{Radford} {\sc Radford, D.}, \emph{Hopf algebras}. Hackensack, NJ: World Scientific (2012).

\bibitem{Schauenburg} {\sc Schauenburg, P.},
\emph{Hopf bi-Galois extensions}.
Comm. Algebra {\bf 24}, 3797--3825 (1996).

\end{thebibliography}
\end{document}